\documentclass[11pt,twoside,reqno,centertags]{amsart}

\usepackage{amsmath,amsthm,amsfonts,amssymb,mathtools,enumerate,color,graphicx,url}

\allowdisplaybreaks

\numberwithin{equation}{section}

\theoremstyle{plain}
\newtheorem{thm}{Theorem}[section]
\newtheorem{lem}[thm]{Lemma}
\newtheorem{cor}[thm]{Corollary}
\newtheorem{prop}[thm]{Proposition}
\theoremstyle{definition}
\newtheorem{defi}[thm]{Definition}
\newtheorem{rem}[thm]{Remark}

\newcommand{\R}{\mathbb{R}}

\newcommand{\Sph}{\mathbb{S}}
\newcommand{\eps}{\varepsilon}
\newcommand{\vb}[1]{\boldsymbol{#1}}

\newcommand{\calZ}{\mathcal{Z}}

\title[Asymptotic stability for the Malthusian Toner--Tu model]{Global existence and asymptotic stability of the ordered state for the Malthusian Toner--Tu model}
\date{}

\author[K. Adachi, N. Chikami, M. Ikeda and K. Taniguchi]{Kyosuke Adachi, Noboru Chikami, Masahiro Ikeda and Koichi Taniguchi}
\address[K. Adachi]
{RIKEN Center for Interdisciplinary Theoretical and Mathematical Sciences, 2-1 Hirosawa, Wako 351-0198, Japan; RIKEN Pioneering Research Institute, 2-1 Hirosawa, Wako 351-0198, Japan; RIKEN Center for Biosystems Dynamics Research, 2-2-3 Minatojima-minamimachi, Chuo-ku, Kobe 650-0047, Japan}
\email{kyosuke.adachi@riken.jp}
\address[N. Chikami]
{Graduate School of Engineering,
Nagoya Institute of Technology,
Gokiso-cho, Showa-ku, Nagoya
466-8555, Japan.}
\email{chikami.noboru@nitech.ac.jp}
\address[M. Ikeda]
{Graduate School of Information Science and Technology, The University of Osaka, 1-5, Yamadaoka, Suita-shi, Osaka
565-0871, Japan; Center for Advanced Intelligence Project RIKEN, 1-4-1,
Nihonbashi, Chuo-ku, Tokyo 103-0027, Japan.}
\email{ikeda@ist.osaka-u.ac.jp}
\email{masahiro.ikeda@a.riken.jp}
\address[K. Taniguchi]
{Department of Mathematical and Systems Engineering,
Faculty of Engineering,
Shizuoka University,
3-5-1 Johoku, Chuo-ku, Hamamatsu, 432-8561 Japan.}
\email{taniguchi.koichi@shizuoka.ac.jp}
\thanks{Corresponding author: Koichi Taniguchi.
Email: \texttt{taniguchi.koichi@shizuoka.ac.jp}.}


\begin{document}

\maketitle

\begin{abstract}
We consider the Cauchy problem for the Malthusian Toner--Tu model on $\mathbb{R}^d$ with $d\ge 2$, and study the asymptotic stability of uniformly ordered states. By a suitable change of variables, the problem is reduced to the study of small-data global existence and the long-time behavior of solutions to a perturbed system around the ordered state. In this paper, we prove small-data global existence in the Lebesgue spaces
$(L^p\cap L^d)(\mathbb{R}^d)$ for $p\in[1,d/2]$,  
in $d\ge 3$, and
$(L^1\cap L^q)(\mathbb{R}^2)$ for $q>2$ in $d=2$. The two-dimensional case requires special care because the quadratic nonlinearity is Fujita critical in $L^1(\mathbb{R}^2)$.
We also show that the perturbation has anisotropic decay in time: The components orthogonal to the ordered direction decay in time at the same rate as the linear solution, while the parallel component decays faster.
Furthermore, we identify the first-order asymptotic profile of the perturbation: The orthogonal components are asymptotically governed by the heat flow with (modified) initial data, while the parallel component is determined by them through a quadratic forcing term.
Finally, numerical experiments in two dimensions show anisotropic decay rates consistent with our theorems for initial data in $(L^1\cap L^q)(\mathbb{R}^2)$, and slower decay for initial data with $|x|^{-1/2}$ at infinity, which belong to neither $L^1$ nor $L^2$.
\end{abstract}

\section{Introduction}\label{sec:1}

Active matter refers to systems whose constituents consume free energy to generate autonomous motion, as exemplified by bird flocks, bacterial colonies, cytoskeletal filaments driven by molecular motors, and synthetic self-propelled colloids~\cite{marchetti2013hydrodynamics,Gompper2025,Vrugt2026}.
Driven out of equilibrium at the level of each constituent, these systems display collective phenomena without equilibrium counterparts.
A paradigmatic example is flocking, the spontaneous breaking of rotational symmetry into collective directed motion~\cite{Vicsek2012}.

Two complementary classes of models have been studied to capture the physical properties of flocking.
One approach treats each constituent as a self-propelled agent with alignment interactions~\cite{Chate2020}; the Vicsek model~\cite{vicsek1995novel} is a representative example.
The other approach uses continuum hydrodynamic equations for the coarse-grained density and velocity fields, which can be constructed from symmetry considerations alone, as done by Toner and Tu~\cite{toner1995long,toner1998flocks}.
Such hydrodynamic equations resemble the Navier--Stokes equation augmented by terms of Ginzburg--Landau type, though the coefficient of the advective nonlinearity is a free parameter reflecting the lack of Galilean invariance~\cite{marchetti2013hydrodynamics}.
Long-range orientational order and the associated anomalous scaling of fluctuations have been investigated as generic features of flocking, using hydrodynamic models~\cite{toner1995long,toner1998flocks,Toner2012Reanalysis} and agent-based models~\cite{vicsek1995novel,Mahault2019,Chate2020}.

A minimal hydrodynamic model that retains the essential feature of flocking is the Malthusian Toner--Tu model~\cite{Toner2012}; when the self-propelled agents reproduce and die, the number density is not conserved but relaxes to a preferred value, and eliminating the density as a fast variable yields a closed equation for the velocity field.
Similar equations have also been derived as the continuum description of nonreciprocal XY spin models, in which nonreciprocity plays the role of an effective self-propulsion~\cite{DoChShSo2025,PoMaRa2025}.
In the stochastic dynamics, the phase transition properties~\cite{CaSc2022} and correlation properties in the ordered phase~\cite{Toner2012,Chen2020,Chen2020PRL} have been investigated, while the fate of the long-range order itself remains debated; large-scale simulations have suggested that the ordered state is metastable against the nucleation of topological defects~\cite{BeChSo2022}, and an analogous defect-mediated loss of order has been reported for the spin models mentioned above~\cite{DoChShSo2025,PoMaRa2025}.
In contrast, in the deterministic dynamics, coarsening of such defects is expected to proceed toward the uniformly ordered state~\cite{BeChSo2022}, though this is yet to be rigorously established.

In contrast to these developments in the physics literature, the rigorous mathematical theory of Toner--Tu-type models remains relatively undeveloped. This motivates the rigorous mathematical study of the long-time behavior of the Malthusian Toner--Tu model.\\

In this work, we study a simplified version of the Malthusian Toner--Tu model used in \cite{BeChSo2022}:
\begin{equation}\label{MTT}
\partial_t \vb{v}
+\lambda(\vb{v}\cdot\nabla)\vb{v}
=
\alpha \vb{v}
-\beta |\vb{v}|^2\vb{v}
+D\Delta \vb{v},
\quad
(t,x)\in (0,\infty)\times\R^d,
\end{equation}
where $d\ge2$ is the spatial dimension, $\lambda\in\R$ is the
self-advection coefficient, $\alpha>0$ is the linear growth coefficient,
$\beta>0$ is the nonlinear saturation coefficient, and $D>0$ is the
diffusion coefficient.
In what follows, we simply call \eqref{MTT} the Malthusian Toner--Tu model.
The equation admits a family of uniformly ordered states $\vb{v}_S$,
given in \eqref{ordered_state} below.
Our purpose is to establish the asymptotic stability of these
ordered states under small perturbations and to describe the long-time
behavior of the perturbation in detail.
For this purpose, by a scaling and a rotation of coordinates, we may
assume without loss of generality that
\[
\alpha=\beta=D=1
\quad\text{and}\quad
\vb{v}_S=\vb{e}_d=(0,\cdots,0,1)^\top,
\]
and 
by applying a Galilean transformation, we reduce the stability problem
to the following system for the perturbation
$\vb{u}=(\vb{u}_h,u_d)^\top$ around $\vb{v}_S$:
\begin{equation}\label{P_intro}
\begin{cases}
    \partial_t\vb{u}_h-\Delta\vb{u}_h
=
-\lambda(\vb{u}\cdot\nabla)\vb{u}_h
-(2u_d+|\vb{u}|^2)\vb{u}_h,\\
\partial_t u_d-\Delta u_d+2u_d
=
-\lambda(\vb{u}\cdot\nabla)u_d
-|\vb{u}|^2
-(2u_d+|\vb{u}|^2)u_d.
\end{cases}
\end{equation}
Here, $\vb{u}_h=(u_1,\cdots,u_{d-1})^\top$ denotes the component
orthogonal to the ordered direction, while $u_d$ denotes the parallel
component.
Thus, the asymptotic stability problem for the ordered state is reduced
to the small-data global existence and long-time behavior of solutions
to \eqref{P_intro}.

Our main results are summarized as follows.
We prove small-data global existence, decay estimates, and first-order asymptotic profiles of global solutions for \eqref{P_intro} (see Theorems \ref{thm:SDGE_3d} and \ref{thm:SDGE_2d} below). 
Here, the perturbation $\vb{u}$
decays to zero as $t\to\infty$; equivalently, the corresponding solution $\vb{v}$
of \eqref{MTT} converges to the ordered state.
As a corollary, we establish the asymptotic stability of the uniformly
ordered states under small perturbations
(see Corollary~\ref{cor:stability_MTT} below). 
Moreover, the decay is anisotropic with respect to the ordered direction:
the component orthogonal to the ordered direction decays at the standard rate of linear heat flow, whereas the parallel component decays faster.
We further identify the first-order asymptotic profile of the perturbation.
The orthogonal component is asymptotically described by a linear heat flow
with modified initial data incorporating the accumulated nonlinear
interaction, while the leading behavior of the parallel component is
generated by a quadratic forcing determined by the orthogonal component.
We also quantify how the coefficient $\lambda$ affects the
rate of convergence toward this asymptotic profile (see Remark~\ref{rem:anisotropic} below).

We review related mathematical studies.
The well-posedness theory for nonlinear parabolic equations
has been extensively studied.
In particular, $L^p$ theories have been developed for
the Navier--Stokes and semilinear heat equations
(see, e.g., 
\cite{FuKa1964,Kato1984,Giga1986,We1980,BrCa1996,SnTaWe2001,ChIkTa2022}).
The large-time behavior of solutions to semilinear heat
equations has also been extensively studied (see, e.g., 
\cite{GmVe1984,IsKa2009}).
Asymptotically self-similar solutions were investigated in
\cite{CaWe1998,SnTaWe2001,ChIkTaTa2026}, while refined asymptotic profiles
and higher-order asymptotic expansions were developed in
\cite{IsKa2012,IsKa2013}.
 
Weighted estimates and the large-time behavior of solutions
with small initial data were studied in~\cite{KuOz2023}.
The large-time behavior and asymptotic profiles of solutions to the
incompressible Navier--Stokes equations were studied
in~\cite{Carpio1996,FuMi2001}.

We now turn to mathematical and computational studies
more directly related to Toner--Tu-type equations.
Numerical studies of the incompressible Toner--Tu equation
have revealed coarsening dynamics, topological defects,
and their interaction with turbulence in both two and three
spatial dimensions~\cite{RaPe2020,RaPe2022}.
For the incompressible Toner--Tu model, Gibbon, Kiran, Padhan, and
Pandit~\cite{GiKiPaPa2023} proved global regularity in two dimensions
and the existence of Leray-type weak solutions in three dimensions.
For a related incompressible system, Fan and Ozawa~\cite{FaOz2026}
established a regularity criterion for the Navier--Stokes equations
with a cubic source term $+|u|^2u$, whose sign is opposite to that
of the cubic damping term in the Toner--Tu model.
Generalized Toner--Tu equations have also been studied in connection
with active turbulence.
For example, vortex-crystal formation and related dynamics have been
investigated numerically in~\cite{james2021emergence}.
For the Toner--Tu--Swift--Hohenberg equations,
Boutros, Kiran, Gibbon, and Pandit~\cite{BoKiGiPa2026} recently proved
the existence of a finite-dimensional compact global attractor on
$\mathbb{T}^d$, $d=2,3$, together with explicit estimates of its
Lyapunov dimension.

Two studies are particularly relevant to the stability problem
considered here.
Bae, Choi, and Kang~\cite{BaChKa2025} established global existence
of regular solutions near uniformly ordered states and asymptotic
stability of these states for the incompressible
Toner--Tu model.
For the Toner--Tu system coupling the velocity and number density,
Choi, Kang, and Lee~\cite{ChKaLe2025} proved global-in-time stability
of ordered states under small perturbations in Sobolev spaces.
Both works use energy methods and obtain algebraic
decay rates for regular solutions in $d=2,3$.

In this paper, we study the same stability problem for the
Malthusian Toner--Tu model. 
Our approach is based on fixed-point arguments in Lebesgue spaces,
which allow us to construct global mild solutions without assuming
spatial differentiability of the initial perturbation.
Our choice of function spaces is guided by the scaling of the
nonlinear terms in the spirit of the Fujita--Kato principle.
More precisely, for $d\ge3$, we establish small-data global existence
and stability in $L^p\cap L^d$, $1\le p\le d/2$,
with the endpoint space $L^{d/2}\cap L^d$ reflecting
the two different critical scaling structures of the nonlinear terms.
In $d=2$, we study the same problem in
$(L^1\cap L^q)(\R^2;\R^2)$ with $q>2$.
In this case, the quadratic nonlinearities are
at the Fujita critical exponent.
We address this difficulty by combining a subcritical local theory
with a large-time fixed-point argument, using the particular
structure of the system.

We further obtain anisotropic decay estimates and identify
the first-order asymptotic profiles. 
The orthogonal component is described by a linear heat flow with
modified initial data, while the parallel component is driven,
to leading order, by the quadratic interaction of this heat profile.
We also quantify the convergence rate toward these profiles
and its dependence on the coefficient $\lambda$.
To the best of our knowledge, this combination of asymptotic stability,
anisotropic decay estimates, and asymptotic profiles with quantitative
remainder estimates has not previously been obtained for the
Malthusian Toner--Tu model.
Finally, numerical experiments in two dimensions illustrate
the anisotropic decay and explore the behavior of solutions
for initial data outside the scope of our theorems
(see Section~\ref{sec:7}).

\section{Statement of the results}\label{sec:2}

In this paper, we consider the Cauchy problem for the Malthusian Toner--Tu model
\begin{equation}\label{CP_MTT}
\begin{cases}
\partial_t \vb{v}+\lambda(\vb{v}\cdot\nabla)\vb{v}
=\alpha \vb{v}-\beta |\vb{v}|^2\vb{v}+D\Delta \vb{v},
& (t,x)\in (0,\infty)\times\R^d,\\[0.2em]
\vb{v}|_{t=0}=\vb{v}_0,& x\in\R^d,
\end{cases}
\end{equation}
where $d\ge2$, $\lambda\in\R$ and $\alpha,\beta,D>0$.
The uniformly ordered states are non-zero constants
\begin{equation}\label{ordered_state}
\vb{v}_S=\sqrt{\frac{\alpha}{\beta}}\,\vb{e},\quad \vb{e}\in\Sph^{d-1}.
\end{equation}
The purpose of this paper is to study the asymptotic stability of the ordered states $\vb{v}_S$. To this end, we reformulate the stability problem as the global existence and asymptotic behavior of small solutions to the perturbation equation around $\vb{v}_S$.

Throughout this paper, we may assume that 
\[
\alpha=\beta=D=1\quad \text{and}\quad \vb{v}_S=\vb{e}_d=(0,\cdots,0,1)^\top
\]
without loss of generality. Indeed, 
after the scaling
\begin{equation}\label{scaling}
\vb{v}(t,x)=\sqrt{\frac{\alpha}{\beta}}\,\tilde{\vb{ v}}\left(\alpha t,\sqrt{\frac{\alpha}{D}}x\right),
\end{equation}
we may assume $\alpha=\beta=D=1$ by replacing $\lambda$ by $\lambda/\sqrt{\beta D}$, and also assume
$\vb{v}_S=\vb{e}_d=(0,\cdots,0,1)^\top$ by rotation.

Set $\vb{w}:=\vb{v}-\vb{e}_d$. 
Then $\vb{w}$ satisfies 
\[
\partial_t\vb{w}-\Delta\vb{w}+\lambda(\vb{e}_d\cdot\nabla)\vb{w}+2w_d\vb{e}_d
= -\lambda(\vb{w}\cdot\nabla)\vb{w}-|\vb{w}|^2\vb{e}_d-(2w_d+|\vb{w}|^2)\vb{w}.
\]
The Galilean transform
\begin{equation}\label{galilean}
\vb{u}(t,x):=\vb{w}(t,x+\lambda t\vb{e}_d)
\end{equation}
removes the constant convection $\lambda(\vb{e}_d\cdot\nabla)\vb{w}$ and yields the perturbed problem
\begin{equation}\label{P}
\begin{cases}
\partial_t\vb{u}_h-\Delta\vb{u}_h
=\vb{F}_h(\vb{u})
:=-\lambda(\vb{u}\cdot\nabla)\vb{u}_h-(2u_d+|\vb{u}|^2)\vb{u}_h,\\[0.2em]
\partial_t u_d-\Delta u_d+2u_d
=F_d(\vb{u})
:=-\lambda(\vb{u}\cdot\nabla)u_d-|\vb{u}|^2-(2u_d+|\vb{u}|^2)u_d,\\[0.2em]
\vb{u}|_{t=0}=\vb{\varphi}:=\vb{v}_0-\vb{e}_d.
\end{cases}
\end{equation}
Here, $\vb{u}_h=(u_1,\cdots,u_{d-1})^\top$ and $u_d$ denote the horizontal and vertical components of $\vb{u}$, respectively. We write
\[
\mathcal A = 
\begin{pmatrix}
    -\Delta I_{d-1} & 0 \\
    0 & -\Delta + 2
\end{pmatrix},\quad 
\vb{\varphi}=(\vb{\varphi}_h, \varphi_d)^\top,\quad
\vb{F}(\vb{u})=(\vb{F}_h(\vb{u}),F_d(\vb{u}))^\top,
\]
where $I_{d-1}$ denotes the $(d-1) \times (d-1)$ identity matrix. Therefore, the problem \eqref{P} can be  written as 
\begin{equation}\label{P'}
\begin{cases}
        \partial_t \vb{u} + \mathcal A \vb{u} = \vb{F}(\vb{u}),\\
    \vb{u}|_{t=0} = \vb{\varphi}.
\end{cases}
\end{equation}

Let $\{e^{t\Delta}\}_{t\ge 0}$ be the heat semigroup generated by $-\Delta$ and its element is defined by 
\[
e^{t\Delta} f := G_t * f
\]
with the Gaussian kernel $G_t(x):=(4\pi t)^{-d/2}e^{-|x|^2/(4t)}$. 
Similarly, $\{e^{t(\Delta-2)}\}_{t\ge 0}$ is defined as the semigroup generated by $-\Delta +2$, and the identity $e^{t(\Delta-2)} = e^{-2t}e^{t\Delta}$ holds for any $t\ge 0$ by the straightforward calculation with the Fourier transform.
Let 
$\{\mathcal S(t)\}_{t\ge 0}$ be the semigroup generated by $\mathcal A$, i.e.,
\[
\mathcal S(t) = 
\begin{pmatrix}
    e^{t\Delta} I_{d-1} & 0 \\
    0 & e^{t(\Delta-2)}
\end{pmatrix}.
\]
For any $r\in[1,\infty)$, this is an analytic $C_0$-semigroup
on $L^r(\mathbb R^d;\mathbb R^d)$.
By the Duhamel principle, the problem \eqref{P'} is formally equivalent to the integral equation
\begin{equation}\label{integral_eq}
\vb{u}(t)=\mathcal S(t)\vb{\varphi}+\int_0^t \mathcal S(t-\tau)\vb{F}(\vb{u}(\tau))\,d\tau.
\end{equation}
Thus, the stability problem for the original system
\eqref{CP_MTT} reduces to the small-data global existence
and long-time behavior of solutions to the perturbed system
\eqref{P'} (or \eqref{integral_eq}).\\

Now, we define the notion of solution used in this paper. 

\begin{defi}[Mild solution]\label{def:mild_solution}
Let $X$ be a Banach space of measurable functions from $\R^d$ to $\R^d$ and let $T>0$.  A function
$\vb{u}\in C([0,T];X)$ is called a {\it mild solution} to \eqref{P'} on $[0,T]$ with initial data $\vb{\varphi}\in X$ if it satisfies the integral equation \eqref{integral_eq} in $C([0,T];X)$.  A  solution is called {\it global} if it is a mild solution on any finite time interval.
\end{defi}

\begin{rem}
The mild solutions constructed in this paper are smooth
on $(0,\infty)\times\R^d$ and satisfy \eqref{P'} pointwise
for $t>0$ (see Theorems \ref{thm:SDGE_3d}
and \ref{thm:SDGE_2d} below).
Thus, they are classical solutions for $t>0$,
while the initial condition is attained in the topology of $X$.
\end{rem}

To state the results, 
for $d\ge 2$ and 
$p, r \in [1,\infty]$ with $p\le r$, we define the exponents
\begin{equation}\label{alphabeta}
\alpha(p,r) := \frac{d}{2} \left(\frac{1}{p} - \frac{1}{r}\right),
\quad 
\beta(p,r) := 2 \alpha (p, 2r)
= d\left(\frac{1}{p} - \frac{1}{2r}\right),
\end{equation}
and the number
\begin{equation}\label{deltastar}
\delta^*=\delta^*(d,p,\lambda):=
\begin{cases}
\displaystyle \min\Big\{\frac{d}{2p}-\frac{1}{2},\ 1\Big\} & \text{if }\lambda\neq0,\\[0.4em]
1 & \text{if }\lambda=0.
\end{cases}
\end{equation}
 For any $p\in[1,d/2]$, we have $1/2\le\delta^*\le1$.
Moreover, $\delta^*<1$ if and only if $\lambda\neq0$ and $p>d/3$.
We define 
\begin{equation}\label{ell_star}
    \ell^*(t):=
\begin{cases}
1 & \text{if }\delta^*<1,\\
\log(2+t) & \text{if }\delta^*=1.
\end{cases}
\end{equation}

First, let us state the main result for $d\ge3$. 
We determine the space $X$ from the scaling structure of the nonlinearities $\vb{F}(\vb{u})$ in \eqref{P'}. The nonlinearities 
have two different scaling structures: The quadratic term $|\vb{u}|^2$ is critical in $L^{d/2}$, while the convective term $(\vb{u}\cdot\nabla)\vb{u}$ and the cubic term $|\vb{u}|^2\vb{u}$ are critical in $L^d$. Hence, $L^{d/2}\cap L^d$ is the natural scale-critical space for $d\ge3$.
Our first main result concerns 
small data global existence and asymptotic behavior of global mild solutions for \eqref{P'} in 
the case $d\ge3$.

\begin{thm}\label{thm:SDGE_3d}
Let $d\ge 3$, $\lambda \in \R$ and $p \in [1,d/2]$.  Then there exists $\eps_0=\eps_0(d,p,\lambda)>0$ such that for any initial data $\vb{\varphi}\in (L^{p}\cap L^d)(\R^d;\R^d)$ with 
$\|\vb{\varphi}\|_{L^{d/2}}+\|\vb{\varphi}\|_{L^d}
\le \eps_0$, 
the following statements hold:
\begin{enumerate}[\rm (i)]
\item {\rm (Existence and smoothing)}
The problem \eqref{P} admits a unique global solution
\[
\vb{u}\in C([0,\infty);(L^{p}\cap L^d)(\R^d;\R^d)) \cap \mathcal Z
\]
where  $\calZ$ is
the auxiliary space defined in \eqref{Zsp}.
Moreover, $\vb{u}(t)\in L^\infty(\R^d;\R^d)$ for any $t>0$ and $\vb{u}\in C^\infty((0,\infty)\times\R^d;\R^d)$.

\item {\rm (Decay estimates)}
 Assume in addition that
$\|\vb{\varphi}\|_{L^p}+\|\vb{\varphi}\|_{L^d}$
is sufficiently small. Then,  
for any $r\in[p,\infty]$, the solution $\vb{u}$ given in (i) satisfies 
\begin{equation}\label{ATDE_3d}
\sup_{t\ge 1} t^{\alpha(p,r)}\|\vb{u}_h (t) \|_{L^{r}} + \sup_{t\ge 1} t^{\beta(p,r)}\|u_d (t) \|_{L^{r}} < \infty.
\end{equation}

\item {\rm (Asymptotic profiles)}
 Under the additional smallness assumption in (ii), define 
\begin{equation}\label{modi_initial}
\vb{\psi}_h:=\vb{\varphi}_h+\int_0^\infty \vb{F}_h(\vb{u}(\tau))\,d\tau.
\end{equation}
Let $\vb{z}=(\vb{z}_h,z_d)$ be the solution to the  system
\begin{equation}\label{profile_system}
\left\{
\begin{aligned}
	&\partial_t \vb{z}_h - \Delta \vb{z}_h
	=0, \\
	&\partial_t z_d - \Delta z_d + 2z_d
	=  - |\vb{z}_h|^2 , \\
	&(\vb{z}_h, z_d)|_{t=0} = (\vb{\psi}_h, 0).
\end{aligned}
\right.
\end{equation}
Then, for any $r\in[p,\infty]$, the solution $\vb{u}$ given in (i) satisfies 
\begin{equation}\label{ATDE_3d_profile}
\sup_{t\ge1}
\frac{t^{\alpha(p,r)+\delta^*}}{\ell^*(t)}
\|\vb{u}_h(t)-\vb{z}_h(t)\|_{L^r}
+
\sup_{t\ge1}
\frac{t^{\beta(p,r)+\delta^*}}{\ell^*(t)}
\|u_d(t)-z_d(t)\|_{L^r}
<\infty,
\end{equation}
where $\delta^*$ and $\ell^*(t)$
are defined by \eqref{deltastar} and \eqref{ell_star}, respectively.
\end{enumerate}
\end{thm}

Second, let us state the main result for $d=2$. 
In this case, the quadratic nonlinearity is critical in $L^1$ (which corresponds to the so-called Fujita critical case \cite{fujita1966}), while the convective and cubic nonlinearities are critical in $L^2$. 
The former endpoint is critical for the global theory, 
whereas 
the latter endpoint is delicate for the local theory.
Therefore, 
we give the local theory in the slightly stronger space $L^1\cap L^q$ for $q>2$, and we exploit the particular structure of the system \eqref{P'} to establish the global theory. 
The second main result concerns the two-dimensional case, where we write $\vb{u}=(u_1,u_2)$ and $\vb{\varphi}=(\varphi_1,\varphi_2)$.

\begin{thm}\label{thm:SDGE_2d}
Let $d=2$, $\lambda \in \R$ and $q>2$.  Then there exists $\eps_0=\eps_0(q,\lambda)>0$ such that for any initial data $\vb{\varphi}\in (L^{1}\cap L^q)(\R^2;\R^2)$ with $\|\vb{\varphi}\|_{L^1}+\|\vb{\varphi}\|_{L^q}
\le \eps_0$, 
the following statements hold:
\begin{enumerate}[\rm (i)]
\item {\rm (Existence and smoothing)}
The problem \eqref{P'} admits  a unique global solution
\[
\vb{u}\in C([0,\infty);(L^{1}\cap L^q)(\R^2;\R^2)),\quad
\vb{u}|_{[0,1]}\in Y_1,\quad
\vb{u}|_{[1,\infty)}\in\mathcal Z_2.
\]
where $Y_1$ and $\calZ_2$ are the 
auxiliary spaces defined 
in \eqref{def:Y_T} and \eqref{Zsp_2}, respectively. 
Moreover, $\vb{u}(t)\in L^\infty(\R^2;\R^2)$ for any $t>0$ and $\vb{u}\in C^\infty((0,\infty)\times\R^2;\R^2)$.

\item {\rm (Decay estimates)}
For any $r\in[1,\infty]$, the solution $\vb{u}$ given in (i) satisfies 
\begin{equation}\label{ATDE_2d}
\sup_{t\ge 1} t^{1-\frac{1}{r}}\|u_1 (t) \|_{L^{r}} + \sup_{t\ge 1} t^{2-\frac{1}{r}}\|u_2 (t) \|_{L^{r}} < \infty,
\end{equation}
where $\alpha(1,r) = 1- 1/r$ and $\beta(1,r)= 2- 1/r$ in $d=2$. 

\item {\rm (Asymptotic profiles)}
Let 
\[
\psi_1:=\varphi_1+\int_0^\infty F_1(\vb{u}(s))\,ds.
\]
Let $\vb{z}=(z_1,z_2)$ be the solution to the system
\begin{equation}\label{profile_system_2d}
\left\{
\begin{aligned}
	&\partial_t z_1 - \Delta z_1
	=0, \\
	&\partial_t z_2 - \Delta z_2 + 2z_2
	=  - |z_1|^2 , \\
	&(z_1, z_2)|_{t=0} = (\psi_1, 0).
\end{aligned}
\right.
\end{equation}
Then, for any $r\in[1,\infty]$, the solution $\vb{u}$ given in (i) satisfies 
\begin{equation}\label{ATDE_2d_profile}
\sup_{t\ge 1} \frac{t^{1-\frac{1}{r} + \delta^*}}{\ell^*(t)}\|u_1 (t) - z_1(t)\|_{L^{r}} + \sup_{t\ge 1} \frac{t^{2-\frac{1}{r} + \delta^*}}{\ell^*(t)}\|u_2 (t) - z_2(t) \|_{L^{r}} < \infty,
\end{equation}
where $\ell^*(t)$ is defined by \eqref{ell_star}. 
In this case,  $\delta^*(2,1,\lambda)=1/2$ if $\lambda\neq0$ and $\delta^*(2,1,0)=1$.
\end{enumerate}
\end{thm}

\begin{rem}[Modified initial data and asymptotic profiles]
\label{rem:profile_definition}
The modified initial data and asymptotic profiles in
Theorems \ref{thm:SDGE_3d} and \ref{thm:SDGE_2d}
are well defined as follows.
\begin{enumerate}[(a)]
\item
The integrals defining $\vb{\psi}_h$ and $\psi_1$
converge absolutely in $L^p$ and $L^1$, respectively 
(see Lemmas \ref{lem:modified_initial}
and \ref{lem:modified_initial_2d}).
These modified initial data are uniquely determined
by the initial data $\vb{\varphi}$.

\item
The Cauchy problems \eqref{profile_system}
and \eqref{profile_system_2d} admit solutions given by
\begin{equation}\label{profile_formula}
\vb{z}_h(t)=e^{t\Delta}\vb{\psi}_h,
\quad
z_d(t)=-\int_0^t e^{-2(t-\tau)}
e^{(t-\tau)\Delta}|\vb{z}_h(\tau)|^2\,d\tau,
\end{equation}
where $(\vb{z}_h,z_d)=(z_1,z_2)$ and
$\vb{\psi}_h=\psi_1$ when $d=2$.
The second integral in \eqref{profile_formula}
converges absolutely in $L^r$ for any $t>0$
and any $r\in[p,\infty]$, with $p=1$ when $d=2$ (see Lemmas \ref{lem:profile_welldefined}
and \ref{lem:modified_initial_2d}).
\end{enumerate}
\end{rem}

\begin{rem}[Interpretation of the main results]
\label{rem:3d}
 Theorems \ref{thm:SDGE_3d} and 
\ref{thm:SDGE_2d} describe the same anisotropic
long-time behavior, with $p=1$ in the two-dimensional case.
\begin{enumerate}[(a)]
\item
The decay estimates in  (ii) of each theorem show anisotropic relaxation
with respect to the ordered direction.
The horizontal component satisfies the standard heat
decay estimate $t^{-\alpha(p,r)}$, whereas the vertical
component has the faster decay estimate
$t^{-\beta(p,r)}$, since
\[
\beta(p,r)=\alpha(p,r)+\frac{d}{2p}.
\]
The profiles in  (iii) of each theorem describe this behavior more precisely:
the horizontal component is governed by the heat flow
with modified initial data, while the leading vertical
profile is generated by the quadratic forcing
$-|\vb{z}_h|^2$.
The corresponding statements for the original
Malthusian Toner--Tu model are given in
Corollary \ref{cor:stability_MTT} below.

\item
The role of the modified initial data differs between
$p>1$ and $p=1$.
When $p>1$, the heat flow
$e^{t\Delta}\vb{\varphi}_h$ with the original initial data
is also a valid horizontal asymptotic profile.
However, replacing $\vb{\psi}_h$ by $\vb{\varphi}_h$
may reduce the gain in the decay rate of the remainder.

When $p=1$, the modified initial data cannot in general
be replaced by the original initial data
as in the case $p>1$.
In this case, 
\[
\lim_{t\to\infty}
t^{\alpha(1,r)}
\|\vb{u}_h(t)-\vb{M}G_t\|_{L^r}=0,
\quad
\vb{M}:=\int_{\R^d}\vb{\psi}_h(x)\,dx
\]
holds 
for any $r\in[1,\infty]$, where
$\vb{\psi}_h=\psi_1$ when $d=2$.
The modified mass $\vb{M}$ need not equal
$\int_{\R^d}\vb{\varphi}_h(x)\,dx$, and hence, 
the accumulated nonlinear contribution may change
the coefficient of the leading Gaussian profile.
See Proposition \ref{prop:alternative_horizontal_profile}
for the precise statements and proofs.

\item
The coefficient $\lambda$ affects the gain $\delta^*$
in the remainder estimates of (iii).
When $\lambda\neq0$, our estimates for the convection
term give
\[
\delta^*=\min\left\{\frac{d}{2p}-\frac{1}{2},1\right\}.
\]
The resulting gain is less than $1$ precisely when
$p>d/3$.
When $\lambda=0$, the convection term is absent,
and our argument gives $\delta^*=1$.
In particular, in two dimensions,
$\delta^*=1/2$ when $\lambda\neq0$
and $\delta^*=1$ when $\lambda=0$.
\end{enumerate}
\end{rem}

\begin{rem}[Sharpness of the decay exponents]
\label{rem:sharp_decay}
The decay exponents  $\alpha(p,r)$ and $\beta(p,r)$
in (ii) are sharp in the following senses.
\begin{enumerate}[(a)]
\item
When $p>1$, both decay exponents are optimal for the class of initial data. There are initial data for which neither exponent can be increased. 

\item
When $p=1$, including the two-dimensional case, we suppose $\vb{M}\not =0$. Then 
\[
\|\vb{u}_h(t)\|_{L^r}\sim  t^{-\alpha(1,r)},
\quad
\|u_d(t)\|_{L^r}\sim  t^{-\beta(1,r)}
\]
hold 
for any $r\in[1,\infty]$ and for sufficiently large  $t \ge 1$.
If $\vb{M}=0$, these lower bounds need not hold.

\end{enumerate}
See Proposition \ref{prop:sharp_decay}
for the precise statements and proofs.
\end{rem}

Third, let us state the asymptotic stability of
the ordered state $\vb{v}_S$ of the Malthusian Toner--Tu model \eqref{CP_MTT} as a corollary of 
Theorems \ref{thm:SDGE_3d} and \ref{thm:SDGE_2d}. 
To state the result, we introduce the notation
\[
P_{\vb{e}}
:=\vb{e}\otimes \vb{e},\quad
P_{\vb{e}^\perp} := I_d - P_{\vb{e}},
\]
where $\vb{e}$ is the unit vector in \eqref{ordered_state}.

\begin{cor}\label{cor:stability_MTT}
Let $d\ge 2$, $\lambda\in\R$ and $\alpha=\beta=D=1$. Let $p, q$ and $X$ be
given by
\[
X :=
\begin{cases}
(L^{p}\cap L^{d})(\R^d;\R^d), \quad p \in [1, \frac{d}{2}] & \text{if }d \ge 3,\\[0.2em]
(L^{1}\cap L^{q})(\R^2;\R^2), \quad q > 2, \ p = 1 & \text{if }d = 2,
\end{cases}
\]
with $\|\cdot\|_X$ the sum of the two Lebesgue norms.  Then there exists $\eps_0>0$ such that
for any initial data $\vb{v}_0$ with
$\|\vb{v}_0-\vb{v}_S\|_X\le \eps_0$, 
the problem \eqref{CP_MTT} admits a global solution $\vb{v}$ with
\[
\vb{v}-\vb{v}_S\in C([0,\infty);X)
\]
satisfying the following properties:
\begin{enumerate}[\rm (i)]
\item {\rm (Smoothing)}
For any $t>0$, $\vb{v}(t)\in L^\infty(\R^d;\R^d)$, and $\vb{v}\in C^\infty((0,\infty)\times\R^d;\R^d)$.

\item {\rm (Asymptotic stability)}
For any $r\in[p,\infty]$,
\[
\sup_{t\ge1} t^{\alpha(p,r)}
\|P_{\vb{e}^\perp}(\vb{v}(t)-\vb{v}_S)\|_{L^r}
+
\sup_{t\ge1} t^{\beta(p,r)}
\|P_{\vb{e}}(\vb{v}(t)-\vb{v}_S)\|_{L^r}
<\infty.
\]

\item {\rm (Asymptotic profiles)}
Let $R\in SO(d)$ be a rotation with $R\vb{v}_S=\vb{e}_d$, and let
\[
\vb{\Psi}_\perp(x):=R^\top\big(\vb{\psi}_h(Rx),0\big)^\top,
\]
where $\vb{\psi}_h$ is defined by \eqref{modi_initial}.  
Let $\vb{z} = \vb{z}_{\perp} + \vb{z}_{\parallel}$ be the solution to the system
\[
\left\{
\begin{aligned}
	&\partial_t \vb{z}_{\perp} - \Delta \vb{z}_{\perp}
	=0, \\
	&\partial_t  \vb{z}_{\parallel} - \Delta  \vb{z}_{\parallel} + 2 \vb{z}_{\parallel}
	=  - |\vb{z}_{\perp} |^2\vb{e} , \\
	&(\vb{z}_{\perp},  \vb{z}_{\parallel}) |_{t=0} = (\vb{\Psi}_\perp,\vb{0}).
\end{aligned}
\right.
\]
Then, for any $r\in[p,\infty]$,
\[
\begin{split}
&\sup_{t\ge1} \frac{t^{\alpha(p,r)+\delta^*}}{\ell^*(t)}
\Big\|
P_{\vb{e}^\perp}(\vb{v}(t)-\vb{v}_S)
-
\vb{z}_{\perp}
(t, \,\cdot-\lambda t \vb{v}_S)
\Big\|_{L^r}
\\
&\quad 
+
\sup_{t\ge1} \frac{t^{\beta(p,r)+\delta^*}}{\ell^*(t)}
\Big\|
P_{\vb{e}}(\vb{v}(t)-\vb{v}_S)
-
\vb{z}_{\parallel}
(t, \,\cdot-\lambda t \vb{v}_S)
\Big\|_{L^r}
<\infty,
\end{split}
\]
where $\delta^*$ and $\ell^*(t)$
are defined by \eqref{deltastar} and \eqref{ell_star}, respectively.
\end{enumerate}
\end{cor}

This corollary corresponds to the case $\alpha=\beta=D=1$ in \eqref{CP_MTT}. The general case follows from the scaling \eqref{scaling}.

\begin{rem}[Anisotropic relaxation]\label{rem:anisotropic}
Corollary \ref{cor:stability_MTT} provides a detailed description of the long-time behavior of solutions to the Malthusian Toner--Tu model \eqref{CP_MTT}
near the ordered state $\vb{v}_S$.
The perturbation decomposes into components parallel and orthogonal to the ordered direction $\vb{e}$,
and these components exhibit different decay mechanisms.
The orthogonal components behave like a linear heat flow with the modified data $\vb{\Psi}_\perp$, while the parallel component undergoes an additional damping effect and is driven by the quadratic interaction $-|\vb{z}_{\perp}|^2\vb{e}$.
This reveals an anisotropic relaxation structure of the ordered state.
Moreover, according to the definition \eqref{deltastar} of $\delta^*$, 
we quantify the influence of the coefficient $\lambda$ on the convergence rate toward the profile (see (c) in Remark \ref{rem:3d}). 
\end{rem}

Finally, Section \ref{sec:7} presents numerical experiments
for the two-dimensional system.
For Gaussian initial data and power-law initial data
decaying like $|x|^{-3}$, the simulations show anisotropic
relaxation and decay rates consistent with
Theorem \ref{thm:SDGE_2d} over the time interval studied.
We also consider initial data decaying like $|x|^{-1/2}$,
which lie outside the assumptions of the theorem.
For these data, the observed $L^\infty$ decay rates
suggest $t^{-1/4}$ for the horizontal component
and $t^{-1/2}$ for the vertical component,
pointing to a possible extension of the present theory.

\section{Preliminaries}\label{sec:3}

We first introduce some notation used in the paper.
Throughout the paper, $C$ denotes a positive constant that may change
from line to line.
For nonnegative quantities $A$ and $B$, we write
$A\lesssim B$ if $A\le CB$, and $A\gtrsim B$ if $B\lesssim A$.
We write $A\sim  B$ if both $A\lesssim B$ and $A\gtrsim B$ hold.
For $p\in[1,\infty]$, we use $L^p$ to denote
$L^p(\R^d;\R^m)$, with the target dimension $m$
understood from the context.
For a vector-valued function $\vb{f}$, we set
\[
\|\vb{f}\|_{L^p}:=\|\,|\vb{f}|\,\|_{L^p},
\]
where $|\cdot|$ denotes the Euclidean norm.
We also set
\[
\|f\|_{L^p\cap L^q}:=\|f\|_{L^p}+\|f\|_{L^q}.
\]
The conjugate exponent of $p$ is denoted by $p'$, so that
$1/p+1/p'=1$, with the convention $1/\infty=0$.
We use the standard Sobolev spaces $W^{1,r}$ and
$H^1=W^{1,2}$, with the same convention for
scalar- and vector-valued functions.
The symbol $\nabla$ denotes the spatial gradient,
and we set $\nabla^0f=f$.


\subsection{Basic inequalities}

In this subsection, let us give some basic inequalities used in this paper. First, we have smoothing and time decay estimates for heat semigroups. 

\begin{lem}\label{lem:heat}
Let $1\le p\le r\le\infty$ and $k\in\{0,1\}$. Then there exists $C=C(d,p,r,k)>0$ such that
\[
\|\nabla^k e^{t\Delta}f\|_{L^r}
\le C t^{-\alpha(p,r)-\frac{k}{2}}\|f\|_{L^p},
\]
\[
\|\nabla^k e^{t(\Delta-2)}f\|_{L^r}
\le Ce^{-2t} t^{-\alpha(p,r)-\frac{k}{2}}\|f\|_{L^p},
\]
for any $t>0$ and any $f\in L^p(\R^d)$, where $\alpha(p,r)$ is defined by \eqref{alphabeta}. 
In particular,
\[
\|\nabla^k \mathcal S(t)\vb{\varphi}\|_{L^r}\le Ct^{-\alpha(p,r)-\frac{k}{2}}\|\vb{\varphi}\|_{L^p}\
\]
for any $t>0$ and any $\vb{\varphi}\in L^p(\mathbb R^d; \mathbb R^d)$.
\end{lem}

Next, we give the special case of Gagliardo--Nirenberg inequality (see \cite{niren1959}). 

\begin{lem}\label{lem:GN}
\begin{enumerate}[\rm (i)]
\item For $d\ge 3$ and $r\in(d,\infty)$, there exists a constant $C>0$ such that
\[
 \|f\|_{L^\infty}\le C\|f\|_{L^{r}}^{1-\frac{d}{r}}\|\nabla f\|_{L^{r}}^{\frac{d}{r}},
\quad  f\in W^{1,r}(\R^d).
\]
\item For $d=2$ and $r\in[2,\infty)$, there exists a constant $C>0$ such that
\[
\|f\|_{L^r}\le C\|f\|_{L^2}^{\frac{2}{r}}\|\nabla f\|_{L^2}^{1-\frac{2}{r}},
\quad  f\in H^1(\R^2).
\]
\end{enumerate}
\end{lem}

In the last of this subsection, we give some inequalities on Euler’s beta integral.

\begin{lem}\label{lem:time}
\begin{enumerate}[\rm (i)]
\item If $a,b\in[0,1)$, then 
\[
\int_0^t (t-\tau)^{-a}\tau^{-b}\,d\tau=B(1-a,1-b)\,t^{1-a-b}
\]
for any $t>0$, 
where $B(\cdot,\cdot)$ is the Beta function.
\item If $a\in[0,1)$ and $b\ge0$, then 
\[
\int_1^t (t-\tau)^{-a}\tau^{-b}\,d\tau
\lesssim
\begin{cases}
 t^{-a}& \text{if }b>1,\\
 t^{-a}\log(2+t)& \text{if }b=1,\\
 t^{1-a-b}& \text{if }b<1
\end{cases}
\]
for any $t\ge2$. 
\item If $a\in[0,1)$ and $\mu>0$, then 
\[
\int_1^t e^{-2(t-\tau)}(t-\tau)^{-a}\tau^{-\mu}\,d\tau\lesssim t^{-\mu}
\]
for any $t\ge2$. 
\end{enumerate}
\end{lem}

\subsection{Local well-posedness in scale-subcritical spaces}\label{sub:LWP}

In this subsection, we state the local well-posedness of \eqref{P'} in the subcritical Lebesgue spaces $L^q$ with $q>d$.  Recall that the Fujita-type exponent of a power nonlinearity $|u|^{m-1}u$ in $L^q(\R^d)$ is $m=1+2q/d$; the quadratic terms are subcritical for $q>d/2$, while the cubic terms and the convective term are subcritical for $q>d$.

\begin{prop}[Subcritical local well-posedness]\label{prop:LWP_Lq}
Let $d\ge2$, $\lambda\in\R$ and $q>d$. 
Then, for any initial data  $\vb{\varphi}\in L^q(\R^d;\R^d)$ there exist a time $T=T(\|\vb{\varphi}\|_{L^q},q,d,\lambda)>0$ and a unique mild solution $\vb{u}\in C([0,T];L^q)$ to \eqref{P'} satisfying
\begin{equation}\label{XTq}
\|\vb{u}\|_{X_T}:=
\sup_{0<t\le T}\|\vb{u}(t)\|_{L^q}
+\sup_{0<t\le T}t^{\frac{1}{2}}\|\nabla\vb{u}(t)\|_{L^q}
+
\sup_{0<t\le T}t^{\frac{d}{2q}}\|\vb{u}(t)\|_{L^\infty}<\infty.
\end{equation}
Moreover, 
the existence time $T$ can be chosen so that $T\to\infty$ as $\|\vb{\varphi}\|_{L^q}\to0$, and the solution is smooth on $(0,T]\times\R^d$.
\end{prop}

\begin{proof}[Proof sketch]
We use a standard fixed-point argument
(see \cite{We1980,We1981,BrCa1996,SnTaWe2001}).
Let $X_T$ be the space of functions
$\vb{u}\in C([0,T];L^q)\cap C((0,T];W^{1,q})$ 
with finite norm \eqref{XTq}, and define
\[
\Phi(\vb{u})(t)
:=
\mathcal S(t)\vb{\varphi}
+\int_0^t
\mathcal S(t-\tau)\vb{F}(\vb{u}(\tau))\,d\tau.
\]
By Lemma \ref{lem:heat}, H\"older's inequality,
and Lemma \ref{lem:time}, we obtain
\[
\begin{aligned}
\|\Phi(\vb{u})\|_{X_T}
\le {}&
C\|\vb{\varphi}\|_{L^q}+C\left(
T^{1-\frac{d}{2q}}
+|\lambda|T^{\frac{1}{2}-\frac{d}{2q}}
\right)\|\vb{u}\|_{X_T}^{2}
+CT^{1-\frac{d}{q}}\|\vb{u}\|_{X_T}^{3}.
\end{aligned}
\]
Similarly, we have
\[
\begin{aligned}
\|\Phi(\vb{u})-\Phi(\tilde{\vb{u}})\|_{X_T}
\le C\bigg[
&\left(
T^{1-\frac{d}{2q}}
+|\lambda|T^{\frac{1}{2}-\frac{d}{2q}}
\right)M
+T^{1-\frac{d}{q}}M^2
\bigg]
\|\vb{u}-\tilde{\vb{u}}\|_{X_T},
\end{aligned}
\]
where $M:=\|\vb{u}\|_{X_T}+\|\tilde{\vb{u}}\|_{X_T}$.

Since $q>d$, all powers of $T$ are positive.
Thus, for sufficiently small $T>0$, $\Phi$ is a contraction
on a closed ball in $X_T$ of radius
$2C\|\vb{\varphi}\|_{L^q}$.
Banach's fixed-point theorem gives the unique local mild solution.
The estimates also show that, for any fixed $T>0$,
the contraction condition holds when
$\|\vb{\varphi}\|_{L^q}$ is sufficiently small.
Hence, the existence time can be chosen to tend to infinity
as $\|\vb{\varphi}\|_{L^q}\to0$.
Finally, standard parabolic regularity and bootstrapping
yield smoothness on $(0,T]\times\R^d$.
\end{proof}

Moreover, we prepare the following proposition for the proof of Theorem \ref{thm:SDGE_2d}. 

\begin{prop}[Two-dimensional local theory in $L^1\cap L^q$]\label{prop:LWP_2d}
Let $d=2$, $\lambda\in\R$ and $q>2$. 
Then, for any $\vb{\varphi}\in (L^1\cap L^q)(\R^2;\R^2)$ there exist $T=T(\|\vb{\varphi}\|_{L^1\cap L^q})>0$ and a unique mild solution $\vb{u}\in C([0,T];L^1\cap L^q)$
to \eqref{P'} satisfying
\begin{equation}\label{def:Y_T}
    \|\vb{u}\|_{Y_T}
:=
\sup_{0\le t\le T}\|\vb{u}(t)\|_{L^1}
+\|\vb{u}\|_{X_T} < \infty. 
\end{equation}

Moreover, there exist $\eps_{\rm loc}>0$ and $C>0$ such that if $\|\vb{\varphi}\|_{L^1\cap L^q}\le\eps_{\rm loc}$, then $T$ can be taken with $T\ge1$ and
\begin{equation}\label{local_at_one}
\|\vb{u}(1)\|_{L^1}+
\|\vb{u}(1)\|_{H^1}+\|\nabla\vb{u}(1)\|_{L^q}\le C\|\vb{\varphi}\|_{L^1\cap L^q}.
\end{equation}
\end{prop}

\begin{proof}
We apply the fixed-point argument used in the proof of Proposition \ref{prop:LWP_Lq} in the Banach space $Y_T$ with the norm $\|\cdot\|_{Y_T}$.
It suffices to estimate the nonlinearity in $L^1$, since the $L^q$ part is as before. 
By H\"older's inequality and the interpolation $L^1\cap L^q\hookrightarrow L^{r}$ for $r\in[1,q]$, we have
\begin{align*}
\|(\vb{u}(\tau)\cdot\nabla)\vb{u}(\tau)\|_{L^1}
&\le \|\vb{u}(\tau)\|_{L^{q'}}\|\nabla\vb{u}(\tau)\|_{L^q}
\lesssim \|\vb{u}\|_{Y_T}^2\, \tau^{-\frac{1}{2}},\\
\||\vb{u}(\tau)|^2\|_{L^1}
&=\|\vb{u}(\tau)\|_{L^2}^2
\lesssim \|\vb{u}\|_{Y_T}^2,\\
\||\vb{u}(\tau)|^2\vb{u}(\tau)\|_{L^1}
&\le\|\vb{u}(\tau)\|_{L^\infty}^2\|\vb{u}(\tau)\|_{L^1}
\lesssim\|\vb{u}\|_{Y_T}^3\,\tau^{-\frac{2}{q}}
\end{align*}
for any $0<\tau\le T$. 
Since $\mathcal S(t)$ is bounded on $L^1$, it follows that
\[
\sup_{0<t\le T}
\left\|
\int_0^t
\mathcal S(t-\tau)\vb{F}(\vb{u}(\tau))\,d\tau
\right\|_{L^1} \le
C(1+|\lambda|)
\left\{
(T^{\frac{1}{2}}+T)\|\vb{u}\|_{Y_T}^2
+
T^{1-\frac{2}{q}}\|\vb{u}\|_{Y_T}^3
\right\}.
\]
Similarly, for $\vb{u},\tilde{\vb{u}}\in Y_T$,
\begin{align*}
&\sup_{0<t\le T}
\left\|
\int_0^t
\mathcal S(t-\tau)
\left\{
\vb{F}(\vb{u}(\tau))
-
\vb{F}(\tilde{\vb{u}}(\tau))
\right\}
\,d\tau
\right\|_{L^1}
\nonumber\\
&\quad\le
C(1+|\lambda|)
\left\{
(T^{\frac{1}{2}}+T)M
+
T^{1-\frac{2}{q}}M^2
\right\}
\|\vb{u}-\tilde{\vb{u}}\|_{Y_T},
\end{align*}
where $M:=\|\vb{u}\|_{Y_T}
+\|\tilde{\vb{u}}\|_{Y_T}$.
Since $q>2$, all powers of $T$ are 
positive. The remainder of the proof is the same as that of
Proposition \ref{prop:LWP_Lq}, and the first assertion follows from
Banach's fixed point theorem.

We next prove the second assertion. If
$\|\vb{\varphi}\|_{L^1\cap L^q}$ is sufficiently small, then we can take $T=1$, and we have 
\begin{equation}\label{aaa}
\|\vb{u}\|_{Y_1}
\le C\|\vb{\varphi}\|_{L^1\cap L^q}.
\end{equation}
This immediately gives
\[
    \|\vb{u}(1)\|_{L^1}
+\|\vb{u}(1)\|_{L^2}
+\|\nabla\vb{u}(1)\|_{L^q}
\le C\|\vb{\varphi}\|_{L^1\cap L^q}.
\]
Therefore, it remains to estimate $\|\nabla\vb{u}(1)\|_{L^2}$. Set
\[
\rho:=\frac{2q}{q+2},
\quad
\frac{1}{\rho}=\frac{1}{2}+\frac{1}{q}.
\]
By H\"older's inequality and \eqref{aaa}, we estimate 
\begin{align*}
\|\vb{F}(\vb{u}(\tau))\|_{L^\rho}
&\lesssim
\|\vb{u}(\tau)\|_{L^2}
\|\nabla\vb{u}(\tau)\|_{L^q}
+
\|\vb{u}(\tau)\|_{L^2}
\|\vb{u}(\tau)\|_{L^q}+
\|\vb{u}(\tau)\|_{L^\infty}
\|\vb{u}(\tau)\|_{L^2}
\|\vb{u}(\tau)\|_{L^q}\\
&\lesssim
\|\vb{\varphi}\|_{L^1\cap L^q}^2
\bigl(\tau^{-\frac{1}{2}}+1\bigr)
+
\|\vb{\varphi}\|_{L^1\cap L^q}^3\tau^{-\frac{1}{q}}.
\end{align*}
Therefore, by Lemmas \ref{lem:heat} and
\ref{lem:time}, we obtain 
\begin{align*}
\|\nabla\vb{u}(1)\|_{L^2}
&\lesssim
\|\vb{\varphi}\|_{L^1\cap L^q}
+
\int_0^1
(1-\tau)^{-\frac{1}{2}-\frac{1}{q}}
\|\vb{F}(\vb{u}(\tau))\|_{L^\rho}\,d\tau\\
&\lesssim
\|\vb{\varphi}\|_{L^1\cap L^q}
+
\|\vb{\varphi}\|_{L^1\cap L^q}^2
+
\|\vb{\varphi}\|_{L^1\cap L^q}^3.
\end{align*}
Thus, \eqref{local_at_one} follows if
$\|\vb{\varphi}\|_{L^1\cap L^q}$ is sufficiently small.
This completes the proof.
\end{proof}

\section{The case $d\ge3$: proof of Theorem
\ref{thm:SDGE_3d}}\label{sec:3d}

Throughout this section, let $d\ge3$, $\lambda\in\R$, and
$p\in[1,d/2]$. We prove Theorem \ref{thm:SDGE_3d} in three steps.
First, we construct a global solution for small initial data by a
fixed-point argument in an auxiliary space associated with the
critical spaces $L^{d/2}\cap L^d$, and then show that the solution
preserves the additional $L^p$ integrability of the initial data.
Next, we prove the decay estimates in
Theorem \ref{thm:SDGE_3d} (ii). Finally, we establish the
asymptotic profiles in (iii).

\subsection{The auxiliary space}\label{sub:4.1}

We begin by introducing the auxiliary space used in the 
fixed-point argument. Set
\begin{equation}\label{choice_p12}
p_1:=\frac{3d}{4},
\quad
p_2:=\frac{6d}{5}.
\end{equation}
These exponents satisfy
\begin{equation}\label{p12_properties}
\frac{d}{2}<p_1<d<p_2,
\quad
\frac{1}{p_1}+\frac{2}{p_2}=\frac{3}{d}.
\end{equation}
Moreover,
\[
\alpha\left(\frac{d}{2},p_1\right)=\frac{1}{3},
\quad
\alpha(d,p_2)=\frac{1}{12},
\quad
\alpha(d,p_2)+\frac{1}{2}=\frac{7}{12}.
\]
We define $\mathcal Z$ by 
\begin{equation}\label{Zsp}
    \mathcal Z := \{
\vb{u}\in
C((0,\infty);L^{p_1}\cap W^{1,p_2}) : \|\vb{u}\|_{\mathcal Z} < \infty
    \}
\end{equation}
with the norm 
\[
\|\vb{u}\|_{\mathcal Z}
:=
\sup_{t>0}t^{\frac{1}{3}}\|\vb{u}(t)\|_{L^{p_1}}
+
\sup_{t>0}t^{\frac{1}{12}}\|\vb{u}(t)\|_{L^{p_2}}
+
\sup_{t>0}t^{\frac{7}{12}}\|\nabla\vb{u}(t)\|_{L^{p_2}}.
\]
Then $\mathcal Z$ is a Banach space.
For $\vb{\varphi}\in L^{d/2}\cap L^d$, define a map $\Phi = \Phi_{\vb{\varphi}}$ by 
\begin{equation}\label{Duhamel_map_3d}
\Phi(\vb{u})(t)
:=
\mathcal S(t)\vb{\varphi}
+
\int_0^t
\mathcal S(t-\tau)\vb{F}(\vb{u}(\tau))\,d\tau.
\end{equation}

The following estimates are fundamental to the fixed-point
argument.

\begin{lem}\label{lem:auxiliary}
There exists a constant $C>0$ such that the following statements hold.
\begin{enumerate}[\rm (i)]
\item For any $\vb{\varphi}\in L^{d/2}\cap L^d$,
\begin{equation}\label{linear_Z}
\|\mathcal S(\cdot)\vb{\varphi}\|_{\mathcal Z}
\le
C\|\vb{\varphi}\|_{L^{\frac{d}{2}}\cap L^d}.
\end{equation}

\item The map $\Phi$ defined by \eqref{Duhamel_map_3d} maps
$\mathcal Z$ into itself, and  it satisfies
\begin{align}
\|\Phi(\vb{u})\|_{\mathcal Z}
&\le
C\|\vb{\varphi}\|_{L^{\frac{d}{2}}\cap L^d}
+
C(1+|\lambda|)
\left(
\|\vb{u}\|_{\mathcal Z}^2
+
\|\vb{u}\|_{\mathcal Z}^3
\right),
\label{Phi_Z_bound}\\
\|\Phi(\vb{u})
-\Phi(\tilde{\vb{u}})\|_{\mathcal Z}
&\le
C(1+|\lambda|)
\left(
M+M^2
\right)
\|\vb{u}-\tilde{\vb{u}}\|_{\mathcal Z},
\label{Phi_Z_diff}
\end{align}
for any $\vb{u},\tilde{\vb{u}}\in\mathcal Z$, where $M:=
\|\vb{u}\|_{\mathcal Z}
+
\|\tilde{\vb{u}}\|_{\mathcal Z}$. 
\end{enumerate}
\end{lem}

\begin{proof}
By 
Lemma \ref{lem:heat}, we have 
\[
t^{\frac{1}{3}}
\|\mathcal S(t)\vb{\varphi}\|_{L^{p_1}}
+
t^{\frac{1}{12}}
\|\mathcal S(t)\vb{\varphi}\|_{L^{p_2}}
+
t^{\frac{7}{12}}
\|\nabla\mathcal S(t)\vb{\varphi}\|_{L^{p_2}}
\le
C (\|\vb{\varphi}\|_{L^{\frac{d}{2}}}
+
\|\vb{\varphi}\|_{L^d}).
\]
Taking the supremum over $t>0$, we obtain (i).

Next, we prove (ii). We repeatedly use Lemma \ref{lem:time} (i): 
\[
\int_0^t
(t-\tau)^{-a}\tau^{-b}\,d\tau
=
Ct^{1-a-b},
\quad
0\le a,b<1.
\]
Every component of $\vb{F}(\vb{u})$ is a linear combination of
convective terms $(\vb{u}\cdot\nabla)u_j$, quadratic terms
$u_i u_j$, and cubic terms $u_i u_j u_k$. We estimate these three
types of terms separately.

For the convective terms, 
it follows from Lemma \ref{lem:heat} and 
H\"older's inequality that 
\begin{align}
\left\|
\int_0^t
\mathcal S(t-\tau)
(\vb{u}\cdot\nabla)\vb{u}(\tau)\,d\tau
\right\|_{L^{p_1}}
&\le
C\int_0^t
(t-\tau)^{-\frac{5}{12}}
\|\vb{u}(\tau)\|_{L^{p_1}}
\|\nabla\vb{u}(\tau)\|_{L^{p_2}}
\,d\tau\notag\\
&\le
C\|\vb{u}\|_{\mathcal Z}^2
\int_0^t
(t-\tau)^{-\frac{5}{12}}
\tau^{-\frac{11}{12}}\,d\tau\notag\\
&\le
Ct^{-\frac{1}{3}}\|\vb{u}\|_{\mathcal Z}^2,\notag\\
\left\|
\int_0^t
\mathcal S(t-\tau)
(\vb{u}\cdot\nabla)\vb{u}(\tau)\,d\tau
\right\|_{L^{p_2}}
&\le
C\int_0^t
(t-\tau)^{-\frac{5}{12}}
\|\vb{u}(\tau)\|_{L^{p_2}}
\|\nabla\vb{u}(\tau)\|_{L^{p_2}}
\,d\tau\notag\\
&\le
C\|\vb{u}\|_{\mathcal Z}^2
\int_0^t
(t-\tau)^{-\frac{5}{12}}
\tau^{-\frac{2}{3}}\,d\tau\notag\\
&\le
Ct^{-\frac{1}{12}}\|\vb{u}\|_{\mathcal Z}^2,\notag\\
\left\|
\nabla
\int_0^t
\mathcal S(t-\tau)
(\vb{u}\cdot\nabla)\vb{u}(\tau)\,d\tau
\right\|_{L^{p_2}}
&\le
C\int_0^t
(t-\tau)^{-\frac{11}{12}}
\|\vb{u}(\tau)\|_{L^{p_2}}
\|\nabla\vb{u}(\tau)\|_{L^{p_2}}
\,d\tau\notag\\
&\le
C\|\vb{u}\|_{\mathcal Z}^2
\int_0^t
(t-\tau)^{-\frac{11}{12}}
\tau^{-\frac{2}{3}}\,d\tau\label{grad_conv_3d}\\
&\le
Ct^{-\frac{7}{12}}\|\vb{u}\|_{\mathcal Z}^2.\notag
\end{align}
For the quadratic terms, we have
\begin{align*}
\left\|
\int_0^t
\mathcal S(t-\tau)
\{u_i u_j\}(\tau)\,d\tau
\right\|_{L^{p_1}}
&\le
C\int_0^t
(t-\tau)^{-\frac{2}{3}}
\|\vb{u}(\tau)\|_{L^{p_1}}^2
\,d\tau\\
&\le
C\|\vb{u}\|_{\mathcal Z}^2
\int_0^t
(t-\tau)^{-\frac{2}{3}}
\tau^{-\frac{2}{3}}\,d\tau\\
&\le
Ct^{-\frac{1}{3}}\|\vb{u}\|_{\mathcal Z}^2,\\
\left\|
\int_0^t
\mathcal S(t-\tau)
\{u_i u_j\}(\tau)\,d\tau
\right\|_{L^{p_2}}
&\le
C\int_0^t
(t-\tau)^{-\frac{2}{3}}
\|\vb{u}(\tau)\|_{L^{p_1}}
\|\vb{u}(\tau)\|_{L^{p_2}}
\,d\tau\\
&\le
C\|\vb{u}\|_{\mathcal Z}^2
\int_0^t
(t-\tau)^{-\frac{2}{3}}
\tau^{-\frac{5}{12}}\,d\tau\\
&\le
Ct^{-\frac{1}{12}}\|\vb{u}\|_{\mathcal Z}^2.
\end{align*}
Moreover, using
$\nabla(u_i u_j)=u_i\nabla u_j+u_j\nabla u_i$, we obtain
\begin{equation}\label{grad_quad_3d}
\begin{split}
\left\|
\nabla
\int_0^t
\mathcal S(t-\tau)
\{u_i u_j\}(\tau)\,d\tau
\right\|_{L^{p_2}}
&\le
C\int_0^t
(t-\tau)^{-\frac{2}{3}}
\|\vb{u}(\tau)\|_{L^{p_1}}
\|\nabla\vb{u}(\tau)\|_{L^{p_2}}
\,d\tau\\
&\le
C\|\vb{u}\|_{\mathcal Z}^2
\int_0^t
(t-\tau)^{-\frac{2}{3}}
\tau^{-\frac{11}{12}}\,d\tau\\
&\le
Ct^{-\frac{7}{12}}\|\vb{u}\|_{\mathcal Z}^2.
\end{split}
\end{equation}

Finally, for the cubic terms, we use the relation \eqref{p12_properties} to obtain
\begin{align*}
\left\|
\int_0^t
\mathcal S(t-\tau)
\{u_i u_j u_k\}(\tau)\,d\tau
\right\|_{L^{p_1}}
&\le
C\int_0^t
(t-\tau)^{-\frac{5}{6}}
\|\vb{u}(\tau)\|_{L^{p_1}}
\|\vb{u}(\tau)\|_{L^{p_2}}^2
\,d\tau\\
&\le
C\|\vb{u}\|_{\mathcal Z}^3
\int_0^t
(t-\tau)^{-\frac{5}{6}}
\tau^{-\frac{1}{2}}\,d\tau\\
&\le
Ct^{-\frac{1}{3}}\|\vb{u}\|_{\mathcal Z}^3,\\
\left\|
\int_0^t
\mathcal S(t-\tau)
\{u_i u_j u_k\}(\tau)\,d\tau
\right\|_{L^{p_2}}
&\le
C\int_0^t
(t-\tau)^{-\frac{5}{6}}
\|\vb{u}(\tau)\|_{L^{p_2}}^3
\,d\tau\\
&\le
C\|\vb{u}\|_{\mathcal Z}^3
\int_0^t
(t-\tau)^{-\frac{5}{6}}
\tau^{-\frac{1}{4}}\,d\tau\\
&\le
Ct^{-\frac{1}{12}}\|\vb{u}\|_{\mathcal Z}^3.
\end{align*}
Similarly, commuting the gradient with the semigroup and
differentiating the product, we obtain
\begin{equation}\label{grad_cub_3d}
\begin{split}
\left\|
\nabla
\int_0^t
\mathcal S(t-\tau)
\{u_i u_j u_k\}(\tau)\,d\tau
\right\|_{L^{p_2}}
&\le
C\int_0^t
(t-\tau)^{-\frac{5}{6}}
\|\vb{u}(\tau)\|_{L^{p_2}}^2
\|\nabla\vb{u}(\tau)\|_{L^{p_2}}
\,d\tau\\
&\le
C\|\vb{u}\|_{\mathcal Z}^3
\int_0^t
(t-\tau)^{-\frac{5}{6}}
\tau^{-\frac{3}{4}}\,d\tau\\
&\le
Ct^{-\frac{7}{12}}\|\vb{u}\|_{\mathcal Z}^3.
\end{split}
\end{equation}
Combining these estimates with \eqref{linear_Z} proves
\eqref{Phi_Z_bound}.

For the difference estimate, we use
\[
\begin{split}
(\vb{u}\cdot\nabla)\vb{u}
-
(\tilde{\vb{u}}\cdot\nabla)\tilde{\vb{u}}
&=
\big((\vb{u}-\tilde{\vb{u}})\cdot\nabla\big)\vb{u}
+
(\tilde{\vb{u}}\cdot\nabla)
(\vb{u}-\tilde{\vb{u}}),\\
u_i u_j-\tilde u_i\tilde u_j
&=
(u_i-\tilde u_i)u_j
+
\tilde u_i(u_j-\tilde u_j),\\
|\vb{u}|^2\vb{u}
-
|\tilde{\vb{u}}|^2\tilde{\vb{u}}
&=
|\vb{u}|^2
(\vb{u}-\tilde{\vb{u}})+
\bigl\{
(\vb{u}+\tilde{\vb{u}})
\cdot
(\vb{u}-\tilde{\vb{u}})
\bigr\}
\tilde{\vb{u}}.
\end{split}
\]
Repeating
the preceding estimates, we obtain
\[
\|\Phi(\vb{u})-\Phi(\tilde{\vb{u}})\|_{\mathcal Z}
\le
C(1+|\lambda|)
\left(
M+M^2
\right)
\|\vb{u}-\tilde{\vb{u}}\|_{\mathcal Z}.
\]
This proves \eqref{Phi_Z_diff}. The same estimates, together with the
strong continuity of the semigroup, show that the Duhamel terms belong
to $C((0,\infty);L^{p_1}\cap W^{1,p_2})$. Thus, $\Phi$ maps
$\mathcal Z$ into itself.
\end{proof}

\subsection{Small data global existence in $d\ge 3$}\label{sub:4.2}

In this subsection, we prove Theorem \ref{thm:SDGE_3d} (i), i.e., the small data global existence for \eqref{P'} in $d\ge 3$. 

\begin{proof}[Proof of Theorem \ref{thm:SDGE_3d} (i)]
We divide the proof into five steps.

\smallskip
\noindent
\emph{Step 1: Fixed-point argument.}
For $R>0$, define
\[
\mathcal Z_R
:=
\left\{
\vb{u}\in\mathcal Z:
\|\vb{u}\|_{\mathcal Z}\le R
\right\}.
\]
Since $\mathcal Z$ is a Banach space, $\mathcal Z_R$ is a complete
metric space with respect to the metric induced by
$\|\cdot\|_{\mathcal Z}$.

Let $C>0$ be the constant in Lemma \ref{lem:auxiliary}. We 
choose $R>0$ and assume $\|\vb{\varphi}\|_{L^{d/2}\cap L^d}$ sufficiently small so that
\[
C\|\vb{\varphi}\|_{L^{\frac{d}{2}}\cap L^d}
+
C(1+|\lambda|)
\left(
R^2+R^3
\right)
\le R
\]
and
\begin{equation}\label{choice_R}
C(1+|\lambda|)
\left(
2R+4R^2
\right)
\le\frac{1}{2}.
\end{equation}
Then it follows from \eqref{Phi_Z_bound} that
$\Phi(\mathcal Z_R)\subset\mathcal Z_R$. Moreover, if
$\vb{u},\tilde{\vb{u}}\in\mathcal Z_R$, then
\eqref{Phi_Z_diff} and \eqref{choice_R} give
\[
\|\Phi(\vb{u})-\Phi(\tilde{\vb{u}})\|_{\mathcal Z}
\le
\frac{1}{2}
\|\vb{u}-\tilde{\vb{u}}\|_{\mathcal Z}.
\]
Therefore, Banach's fixed point theorem yields a unique
$\vb{u}\in\mathcal Z_R$ satisfying $\vb{u}=\Phi(\vb{u})$.
Thus, $\vb{u}$ is a global mild solution to \eqref{P'} in
$\mathcal Z_R$. Since $\|\vb{u}\|_{\mathcal Z}\le R$, we may
further decrease $R$, if necessary, and use
\eqref{Phi_Z_bound} to obtain
\begin{equation}\label{Z_global_bound}
\|\vb{u}\|_{\mathcal Z}
\le
C\|\vb{\varphi}\|_{L^{\frac{d}{2}}\cap L^d}.
\end{equation}

\smallskip
\noindent
\emph{Step 2: Continuity in the critical spaces.}
Repeating the estimates in the proof of Lemma~\ref{lem:auxiliary}, with the spaces $L^{d/2}$ and $L^d$,
we obtain
\[
\sup_{t>0}
\left\|
\int_0^t
\mathcal S(t-\tau)\vb{F}(\vb{u}(\tau))\,d\tau
\right\|_{L^{\frac{d}{2}}\cap L^d}\le
C(1+|\lambda|)
\left(
\|\vb{u}\|_{\mathcal Z}^2
+
\|\vb{u}\|_{\mathcal Z}^3
\right)
\]
for any $\vb{u}\in\mathcal Z$.
Indeed, the estimates for the convective, quadratic, and cubic
terms give
\[
\begin{split}
&\left\|
\int_0^t
\mathcal S(t-\tau)\vb{F}(\vb{u}(\tau))\,d\tau
\right\|_{L^{\frac{d}{2}}}\\
&\quad\le
C(1+|\lambda|)\|\vb{u}\|_{\mathcal Z}^2
\left\{
\int_0^t
(t-\tau)^{-\frac{1}{12}}
\tau^{-\frac{11}{12}}\,d\tau
+
\int_0^t
(t-\tau)^{-\frac{1}{3}}
\tau^{-\frac{2}{3}}\,d\tau
\right\}\\
&\quad+
C\|\vb{u}\|_{\mathcal Z}^3
\int_0^t
(t-\tau)^{-\frac{1}{2}}
\tau^{-\frac{1}{2}}\,d\tau\\
&\quad\le
C(1+|\lambda|)
\left(
\|\vb{u}\|_{\mathcal Z}^2
+
\|\vb{u}\|_{\mathcal Z}^3
\right),
\end{split}
\]
and
\[
\begin{split}
&\left\|
\int_0^t
\mathcal S(t-\tau)\vb{F}(\vb{u}(\tau))\,d\tau
\right\|_{L^d}\\
&\quad\le
C(1+|\lambda|)\|\vb{u}\|_{\mathcal Z}^2
\left\{
\int_0^t
(t-\tau)^{-\frac{1}{3}}
\tau^{-\frac{2}{3}}\,d\tau
+
\int_0^t
(t-\tau)^{-\frac{7}{12}}
\tau^{-\frac{5}{12}}\,d\tau
\right\}\\
&\quad+
C\|\vb{u}\|_{\mathcal Z}^3
\int_0^t
(t-\tau)^{-\frac{3}{4}}
\tau^{-\frac{1}{4}}\,d\tau\\
&\quad\le
C(1+|\lambda|)
\left(
\|\vb{u}\|_{\mathcal Z}^2
+
\|\vb{u}\|_{\mathcal Z}^3
\right).
\end{split}
\]
The corresponding difference estimate is
\[
\sup_{t>0}
\left\|
\int_0^t
\mathcal S(t-\tau)
\left\{
\vb{F}(\vb{u}(\tau))
-
\vb{F}(\tilde{\vb{u}}(\tau))
\right\}
\,d\tau
\right\|_{L^{\frac{d}{2}}\cap L^d}
\le
C(1+|\lambda|)
\left(
M+M^2
\right)
\|\vb{u}-\tilde{\vb{u}}\|_{\mathcal Z},
\]
where $M
:=
\|\vb{u}\|_{\mathcal Z}
+
\|\tilde{\vb{u}}\|_{\mathcal Z}.$

Consider the Picard sequence
\[
\vb{u}^{(0)}:=0,
\quad
\vb{u}^{(n+1)}:=\Phi(\vb{u}^{(n)}),\quad n=0,1,\cdots.
\]
By Step 1, $\vb{u}^{(n)}$ converges to $\vb{u}$ in
$\mathcal Z$. Moreover, a density argument gives
\begin{equation}\label{t_zero_lim}
\lim_{t\to 0}
\bigg(
t^{\frac{1}{3}}
\|\mathcal S(t)\vb{\varphi}\|_{L^{p_1}}
+
t^{\frac{1}{12}}
\|\mathcal S(t)\vb{\varphi}\|_{L^{p_2}}+
t^{\frac{7}{12}}
\|\nabla\mathcal S(t)\vb{\varphi}\|_{L^{p_2}}
\bigg)
=0.
\end{equation}
The estimates in Lemma \ref{lem:auxiliary}, restricted to
$0<\tau<t$, show inductively that the same property holds for
any $\vb{u}^{(n)}$. Consequently,
$\vb{u}^{(n)}
\in
C([0,\infty);L^{d/2}\cap L^d)$. 
The difference estimate above and the convergence of
$\vb{u}^{(n)}$ in $\mathcal Z$ imply that
$\vb{u}^{(n)}$ converges to $\vb{u}$ uniformly in
$L^{d/2}\cap L^d$. Therefore, the solution $\vb{u}$ given in Step 1 satisfies 
\begin{equation}\label{critical_continuity}
\vb{u}
\in
C([0,\infty);L^{\frac{d}{2}}\cap L^d).
\end{equation}

\smallskip
\noindent
\emph{Step 3: Upgrade of regularity.}
Let $\vb{u}$ be the solution to \eqref{P'} with initial data $\vb{\varphi}$, 
given in Step 1. 
It follows from Lemma \ref{lem:GN} (i)  that 
\[
\|\vb{u}(t)\|_{L^\infty}
\le
C
\|\vb{u}(t)\|_{L^{p_2}}^{1-\frac{d}{p_2}}
\|\nabla\vb{u}(t)\|_{L^{p_2}}^{\frac{d}{p_2}}
\le
Ct^{-\frac{1}{2}}\|\vb{u}\|_{\mathcal Z}
\]
for any $t>0$. Hence, $\vb{u}(t)\in L^\infty$ for any $t>0$.
Moreover, let $0<t_0<T<\infty$. Since $p_2>d$ and $\vb{u}\in\mathcal Z$, we have 
$\vb{u}\in L^\infty((t_0,T);W^{1,p_2}\cap L^\infty)$. 
The Duhamel formula and the standard parabolic regularity then give higher spatial and time regularity on $(t_0,T)$. Iterating this argument, we obtain 
$\vb{u}\in C^\infty((0,\infty)\times\R^d;\R^d)$. 

\smallskip
\noindent
\emph{Step 4: Persistence of the $L^p$ integrability.}
Suppose additionally that $\vb{\varphi}\in L^p$. Let $\vb{u}$ be the solution to \eqref{P'} with initial data $\vb{\varphi}$, 
given in Step 1. 
We first prove
that
\begin{equation}\label{3.1:final_step_1}
    \vb{u}\in C([0,1];L^p).
\end{equation}
By the definition of $\mathcal Z$ and the $L^\infty$ estimate in
Step 3, interpolation gives
\begin{equation}\label{weighted_Lq_from_Z}
\|\vb{u}(t)\|_{L^q}
\le
Ct^{-\frac{1}{2}+\frac{d}{2q}}
\|\vb{u}\|_{\mathcal Z},
\quad
p_2\le q\le\infty.
\end{equation}
Let $1\le s<r\le d/2$ satisfy
\begin{equation}\label{bootstrap_exponents}
\frac{1}{s}-\frac{1}{r}
\le
\frac{1}{p_2},
\quad
\frac{1}{r}+\frac{1}{p_2}\le1,
\end{equation}
and suppose that $\vb{u}\in C([0,1];L^r)$. 
By H\"older's inequality, Lemma \ref{lem:heat}, and
\eqref{weighted_Lq_from_Z}, we estimate
\begin{align*}
\left\|
\int_0^t
\mathcal S(t-\tau)
(\vb{u}\cdot\nabla)\vb{u}(\tau)\,d\tau
\right\|_{L^s}
&\le
C\|\vb{u}\|_{L^\infty((0,1);L^r)}
\|\vb{u}\|_{\mathcal Z}
\int_0^t
(t-\tau)^{-\frac{5}{12}
+\frac{d}{2}\left(\frac{1}{s}-\frac{1}{r}\right)}
\tau^{-\frac{7}{12}}\,d\tau\\
&\le
Ct^{\frac{d}{2}\left(\frac{1}{s}-\frac{1}{r}\right)}
\|\vb{u}\|_{L^\infty((0,1);L^r)}
\|\vb{u}\|_{\mathcal Z},\\
\left\|
\int_0^t
\mathcal S(t-\tau)
\{u_i u_j\}(\tau)\,d\tau
\right\|_{L^s}
&\le
C\|\vb{u}\|_{L^\infty((0,1);L^r)}
\|\vb{u}\|_{\mathcal Z}
\int_0^t
(t-\tau)^{-\frac{5}{12}
+\frac{d}{2}\left(\frac{1}{s}-\frac{1}{r}\right)}
\tau^{-\frac{1}{12}}\,d\tau\\
&\le
Ct^{\frac{1}{2}
+\frac{d}{2}\left(\frac{1}{s}-\frac{1}{r}\right)}
\|\vb{u}\|_{L^\infty((0,1);L^r)}
\|\vb{u}\|_{\mathcal Z}.
\end{align*}
For the cubic terms, we choose $q\ge2p_2$ so that
$2/q = 1/s -1/r$, and we obtain 
\[
\begin{split}
\left\|
\int_0^t
\mathcal S(t-\tau)
\{u_i u_j u_k\}(\tau)\,d\tau
\right\|_{L^s}
&\le
C\|\vb{u}\|_{L^\infty((0,1);L^r)}
\int_0^t
\|\vb{u}(\tau)\|_{L^q}^2\,d\tau\\
&\le
C\|\vb{u}\|_{L^\infty((0,1);L^r)}
\|\vb{u}\|_{\mathcal Z}^2
\int_0^t
\tau^{-1+\frac{d}{q}}\,d\tau\\
&\le
Ct^{\frac{d}{2}\left(\frac{1}{s}-\frac{1}{r}\right)}
\|\vb{u}\|_{L^\infty((0,1);L^r)}
\|\vb{u}\|_{\mathcal Z}^2.
\end{split}
\]
Hence, 
if $\vb{\varphi}\in L^s$, then $\vb{u}\in C([0,1];L^s)$. 
Starting from $r_0=d/2$, we choose a finite sequence
\[
\frac{d}{2}=r_0>r_1>\cdots>r_N=p
\]
such that every pair $(r_j,r_{j+1})$ satisfies
\eqref{bootstrap_exponents}. Applying the preceding argument
successively, we obtain \eqref{3.1:final_step_1}.

Moreover, we extend this property inductively by repeating the same
bootstrap argument, and we conclude that
\begin{equation}\label{Lp_persistence}
\vb{u}\in C([0,\infty);L^p).
\end{equation}
Combining \eqref{Z_global_bound}, \eqref{critical_continuity}, and
\eqref{Lp_persistence}, we obtain
$\vb{u}\in
C([0,\infty);L^p\cap L^d)\cap\mathcal Z$.

\smallskip
\noindent
\emph{Final step: Uniqueness in
$C([0,\infty);L^p\cap L^d)\cap\mathcal Z$.}
We write $\mathcal Z(T)$ for the norm in \eqref{Zsp}
with the suprema restricted to $0<t\le T$.
Let $\vb{v}\in C([0,\infty);L^p\cap L^d)\cap\mathcal Z$
be any mild solution with initial data $\vb{\varphi}$.
We first show that
\begin{equation}\label{key_unique}
   \lim_{T\to0}\|\vb{v}\|_{\mathcal Z(T)}=0. 
\end{equation}
Since $p<p_1<d$ and $\vb{v}\in C([0,1];L^p\cap L^d)$,
we have $\sup_{0<t\le1}\|\vb{v}(t)\|_{L^{p_1}}<\infty$ by interpolation.
Hence, 
\[
\sup_{0<t\le T}t^{\frac13}\|\vb{v}(t)\|_{L^{p_1}}
\le T^{\frac13}\sup_{0<t\le1}\|\vb{v}(t)\|_{L^{p_1}},\quad 0<T\le1,
\]
which implies 
\[
\sup_{0<t\le T}t^{\frac13}\|\vb{v}(t)\|_{L^{p_1}} \to 0  \quad \text{as }T\to 0.
\]
To treat the $L^{p_2}$ term, note that
$\vb{v}-\mathcal S(\cdot)\vb{\varphi}\in\mathcal Z$
by \eqref{linear_Z}.
Hence Lemma~\ref{lem:GN}~(i) gives
\[
\sup_{0<t\le1} t^{\frac{1}{2}}
\|\vb{v}(t)-\mathcal S(t)\vb{\varphi}\|_{L^\infty}
<\infty.
\]
Since $p_2=6d/5$, the triangle inequality and interpolation give
\[
t^{\frac{1}{12}}\|\vb{v}(t)\|_{L^{p_2}}
\le
t^{\frac{1}{12}}\|\mathcal S(t)\vb{\varphi}\|_{L^{p_2}}
+C\|\vb{v}(t)-\mathcal S(t)\vb{\varphi}\|_{L^d}^{\frac{5}{6}},
\quad 0<t\le1.
\]
The first term tends to zero by \eqref{t_zero_lim} in Step 2.
The second term also tends to zero since both $\vb{v}(t)$ and
$\mathcal S(t)\vb{\varphi}$ converge to $\vb{\varphi}$ in $L^d$
as $t\to0$.
Together with the estimate for the $L^{p_1}$ term, this gives
\[
A(T):=
\sup_{0<t\le T}t^{\frac{1}{3}}\|\vb{v}(t)\|_{L^{p_1}}
+\sup_{0<t\le T}t^{\frac{1}{12}}\|\vb{v}(t)\|_{L^{p_2}}
\to0
\quad\text{as }T\to0.
\]

For the gradient term, set
\[
B(T):=\sup_{0<t\le T}t^{\frac{7}{12}}
\|\nabla\vb{v}(t)\|_{L^{p_2}}.
\]
Applying the gradient estimates \eqref{grad_conv_3d},
\eqref{grad_quad_3d}, and \eqref{grad_cub_3d} from the proof of
Lemma~\ref{lem:auxiliary} to the Duhamel formula, we obtain
\[
B(T)
\le
\sup_{0<t\le T}t^{\frac{7}{12}}
\|\nabla\mathcal S(t)\vb{\varphi}\|_{L^{p_2}}
+C(1+|\lambda|)\bigl(A(T)+A(T)^2\bigr)B(T).
\]
The first term tends to zero by \eqref{t_zero_lim} in Step 2.
Since $B(T)\le\|\vb{v}\|_{\mathcal Z}$ and $A(T)\to0$,
the second term also tends to zero.
Thus, $B(T)\to0$, which proves \eqref{key_unique}.

Now, 
let
$\vb{u},\vb{v}\in C([0,\infty);L^p\cap L^d)\cap\mathcal Z$
be two mild solutions to \eqref{P'} with
$\vb{u}(0)=\vb{v}(0)=\vb{\varphi}$.
Set
\[
M(T):=\|\vb{u}\|_{\mathcal Z(T)}+\|\vb{v}\|_{\mathcal Z(T)}.
\]
Applying \eqref{Phi_Z_diff} on $(0,T]$, we obtain
\[
\|\vb{u}-\vb{v}\|_{\mathcal Z(T)}
\le
C(1+|\lambda|)\bigl(M(T)+M(T)^2\bigr)
\|\vb{u}-\vb{v}\|_{\mathcal Z(T)}.
\]
Since 
$M(T)\to0$ as $T\to0$ by \eqref{key_unique}, 
we have $\vb{u}=\vb{v}$ on $[0,T]$
for some $T>0$.

We now extend the equality from $[0,T]$ to $[0,\infty)$.
Let $0<h\le T\le t_0$. Since $s/(t_0+s)\le h/T$ for $0<s\le h$
and the smallest time exponent in the norm defined after \eqref{Zsp}
is $1/12$, we obtain
\[
\|\vb{u}(t_0+\cdot)\|_{\mathcal Z(h)}
+\|\vb{v}(t_0+\cdot)\|_{\mathcal Z(h)}
\le
\left(\frac{h}{T}\right)^{\frac{1}{12}}
\bigl(\|\vb{u}\|_{\mathcal Z}+\|\vb{v}\|_{\mathcal Z}\bigr)
=:m(h).
\]
Since $m(h)\to0$ as $h\to0$, we can fix $h\in(0,T]$ such that
\[
C(1+|\lambda|)\bigl(m(h)+m(h)^2\bigr)\le\frac{1}{2}.
\]
This choice of $h$ is independent of $t_0\ge T$.
If $\vb{u}(t_0)=\vb{v}(t_0)$, then it follows from the Duhamel formula starting at $t_0$
and \eqref{Phi_Z_diff} on $(0,h]$ that 
\[
\|\vb{u}(t_0+\cdot)-\vb{v}(t_0+\cdot)\|_{\mathcal Z(h)}
\le
\frac{1}{2}
\|\vb{u}(t_0+\cdot)-\vb{v}(t_0+\cdot)\|_{\mathcal Z(h)}.
\]
Hence, $\vb{u}=\vb{v}$ on $[t_0,t_0+h]$.
Starting at $t_0=T$ and iterating with the same $h$, we conclude
that $\vb{u}=\vb{v}$ on $[0,\infty)$.
This completes the proof of Theorem~\ref{thm:SDGE_3d}~(i).
\end{proof}

\subsection{Decay estimates in $d\ge 3$}\label{sub:4.3}
In this subsection, we prove Theorem \ref{thm:SDGE_3d} (ii).

\begin{proof}[Proof of Theorem \ref{thm:SDGE_3d} (ii)]
 Assume in addition that
$\|\vb{\varphi}\|_{L^p}+\|\vb{\varphi}\|_{L^d}$
is sufficiently small. 
Let $\vb{u}$ be the global solution obtained in
Theorem \ref{thm:SDGE_3d} (i).
By interpolation, it is enough to prove the endpoint estimates
\begin{equation}\label{endpoint_decay}
\begin{split}
&\sup_{t\ge1}\|\vb{u}_h(t)\|_{L^p}
+
\sup_{t\ge1}t^{\frac{d}{2p}}
\|\vb{u}_h(t)\|_{L^\infty}\\
&\quad+
\sup_{t\ge1}t^{\frac{d}{2p}}
\|u_d(t)\|_{L^p}
+
\sup_{t\ge1}t^{\frac{d}{p}}
\|u_d(t)\|_{L^\infty}
<\infty.
\end{split}
\end{equation}
Indeed, for $1\le p\le r\le\infty$, the interpolation inequality gives
\[
\begin{split}
\|\vb{u}_h(t)\|_{L^r}
&\le
\|\vb{u}_h(t)\|_{L^p}^{\frac{p}{r}}
\|\vb{u}_h(t)\|_{L^\infty}^{1-\frac{p}{r}}
\le
Ct^{-\alpha(p,r)},\\
\|u_d(t)\|_{L^r}
&\le
\|u_d(t)\|_{L^p}^{\frac{p}{r}}
\|u_d(t)\|_{L^\infty}^{1-\frac{p}{r}}
\le
Ct^{-\beta(p,r)}.
\end{split}
\]
Thus, \eqref{endpoint_decay} implies \eqref{ATDE_3d}.

In the following, we prove
\eqref{endpoint_decay} together with the auxiliary gradient estimates
\begin{equation}\label{aux_gradient_decay}
\sup_{t\ge1}
t^{\frac{1}{2}}\|\nabla\vb{u}(t)\|_{L^p}
+
\sup_{t\ge1}
t^{\frac{d}{2p}+\frac{1}{2}}
\|\nabla\vb{u}(t)\|_{L^\infty}
<\infty.
\end{equation}
The estimates in \eqref{aux_gradient_decay} are needed only to
control the convective terms.

The estimates for $1\le t < 2$ immediately follow from Theorem \ref{thm:SDGE_3d} (i), and so we consider only for $t\ge 2$. 
For $T\ge 2$, set
\[
\begin{split}
D(T):=
\sup_{1\le t\le T}\bigg\{
&
\|\vb{u}_h(t)\|_{L^p}
+
t^{\frac{d}{2p}}\|\vb{u}_h(t)\|_{L^\infty}
+
t^{\frac{d}{2p}}\|u_d(t)\|_{L^p}
+
t^{\frac{d}{p}}\|u_d(t)\|_{L^\infty}\\
&\quad+
t^{\frac{1}{2}}\|\nabla\vb{u}(t)\|_{L^p}
+
t^{\frac{d}{2p}+\frac{1}{2}}
\|\nabla\vb{u}(t)\|_{L^\infty}
\bigg\}.
\end{split}
\]
For $1\le t\le T$, the definition of $D(T)$ gives
\[
\|\vb{u}(t)\|_{L^\infty}
\lesssim
D(T)t^{-\frac{d}{2p}},
\quad
\|\nabla\vb{u}(t)\|_{L^p}
\le
D(T)t^{-\frac{1}{2}},
\quad \|\nabla\vb{u}(t)\|_{L^\infty}
\le
D(T)t^{-\frac{d}{2p}-\frac{1}{2}}.
\]
We also have
\begin{align*}
    \|\vb{u}_h(t)\|_{L^{2p}}^2
&\le
\|\vb{u}_h(t)\|_{L^p}
\|\vb{u}_h(t)\|_{L^\infty}
\lesssim
D(T)^2t^{-\frac{d}{2p}},\\
\|u_d(t)\|_{L^{2p}}^2
&\le
\|u_d(t)\|_{L^p}
\|u_d(t)\|_{L^\infty}
\lesssim
D(T)^2t^{-\frac{3d}{2p}}.
\end{align*}
For the horizontal nonlinearity
\[
\vb{F}_h(\vb{u})
=
-\lambda(\vb{u}\cdot\nabla)\vb{u}_h
-2u_d\vb{u}_h
-|\vb{u}|^2\vb{u}_h, 
\]
it follows from H\"older's inequality that 
\[
\begin{split}
\|\vb{F}_h(\vb{u}(t))\|_{L^p}
&\lesssim
|\lambda|
\|\vb{u}(t)\|_{L^\infty}
\|\nabla\vb{u}_h(t)\|_{L^p}
+
\|u_d(t)\|_{L^\infty}
\|\vb{u}_h(t)\|_{L^p}+
\|\vb{u}(t)\|_{L^\infty}^2
\|\vb{u}_h(t)\|_{L^p}\\
&\lesssim
(1+|\lambda|)
\bigl(D(T)^2+D(T)^3\bigr)
t^{-\frac{d}{2p}-\frac{1}{2}}
\end{split}
\]
and
\[
\begin{split}
\|\vb{F}_h(\vb{u}(t))\|_{L^\infty}
&\lesssim
|\lambda|
\|\vb{u}(t)\|_{L^\infty}
\|\nabla\vb{u}_h(t)\|_{L^\infty}
+
\|u_d(t)\|_{L^\infty}
\|\vb{u}_h(t)\|_{L^\infty}
+
\|\vb{u}(t)\|_{L^\infty}^2
\|\vb{u}_h(t)\|_{L^\infty}\\
&\lesssim
(1+|\lambda|)
\bigl(D(T)^2+D(T)^3\bigr)
t^{-\frac{d}{p}-\frac{1}{2}}.
\end{split}
\]
For 
the vertical nonlinearity
\[
F_d(\vb{u})
=
-|\vb{u}_h|^2
-\lambda(\vb{u}\cdot\nabla)u_d
-3u_d^2
-|\vb{u}|^2u_d, 
\]
the first term is the leading one: 
\[
\||\vb{u}_h(t)|^2\|_{L^p}
\lesssim
D(T)^2t^{-\frac{d}{2p}},
\quad
\||\vb{u}_h(t)|^2\|_{L^\infty}
\lesssim
D(T)^2t^{-\frac{d}{p}}.
\]
Indeed, the other terms can be estimated as 
\[
\begin{split}
\|(\vb{u}(t)\cdot\nabla)u_d(t)\|_{L^p}
&\lesssim
\|\vb{u}(t)\|_{L^\infty}
\|\nabla u_d(t)\|_{L^p}
\lesssim
D(T)^2
t^{-\frac{d}{2p}-\frac{1}{2}},\\
\|u_d(t)^2\|_{L^p}
&\le
\|u_d(t)\|_{L^p}
\|u_d(t)\|_{L^\infty}
\lesssim
D(T)^2t^{-\frac{3d}{2p}},\\
\||\vb{u}(t)|^2u_d(t)\|_{L^p}
&\le
\|\vb{u}(t)\|_{L^\infty}^2
\|u_d(t)\|_{L^p}
\lesssim
D(T)^3t^{-\frac{3d}{2p}}.
\end{split}
\]
and
\[
\begin{split}
\|(\vb{u}\cdot\nabla)u_d(t)\|_{L^\infty}
&\lesssim
\|\vb{u}(t)\|_{L^\infty}
\|\nabla u_d(t)\|_{L^\infty}
\lesssim
D(T)^2
t^{-\frac{d}{p}-\frac{1}{2}},\\
\|u_d(t)^2\|_{L^\infty}
+
\||\vb{u}(t)|^2u_d(t)\|_{L^\infty}
&\le
\|u_d(t)\|_{L^\infty}^2
+
\|\vb{u}(t)\|_{L^\infty}^2
\|u_d(t)\|_{L^\infty}\\
&\lesssim
\bigl(D(T)^2+D(T)^3\bigr)
t^{-\frac{2d}{p}}.
\end{split}
\]
Thus, among the nonlinear terms in $F_d(\vb{u})$, the term
$|\vb{u}_h|^2$ has the slowest time decay, and therefore, it determines
the decay rate of the vertical component:
\begin{align}
\|F_d(\vb{u}(t))\|_{L^p}
& \lesssim
(1+|\lambda|)
\bigl(D(T)^2+D(T)^3\bigr)
t^{-\frac{d}{2p}},\label{Fd_endpoint_decay}\\
\|F_d(\vb{u}(t))\|_{L^\infty}
&\lesssim
(1+|\lambda|)
\bigl(D(T)^2+D(T)^3\bigr)
t^{-\frac{d}{p}}.\label{Fd_endpoint_decay_inf}
\end{align}

By the Duhamel formula, we write $\vb{u}_h(t)$ as 
\[
\vb{u}_h(t)
=
e^{(t-1)\Delta}\vb{u}_h(1)
+
\int_1^t
e^{(t-\tau)\Delta}
\vb{F}_h(\vb{u}(\tau))\,d\tau.
\]
By Lemma \ref{lem:heat}, we have 
\[
\|\nabla^k e^{(t-1)\Delta}\vb{u}_h(1)\|_{L^p}
\lesssim
t^{-\frac{k}{2}}
\|\vb{u}_h(1)\|_{L^p},
\]
\[
\|\nabla^k e^{(t-1)\Delta}\vb{u}_h(1)\|_{L^\infty}
\lesssim
t^{-\frac{d}{2p}-\frac{k}{2}}
\|\vb{u}_h(1)\|_{L^p}
\]
for $t\ge 2$ and $k=0,1$. 
Since $d/(2p)+1/2>1$, Lemma \ref{lem:time} (ii) yields
\begin{align*}
\left\|
\nabla^k
\int_1^t
e^{(t-\tau)\Delta}
\vb{F}_h(\vb{u}(\tau))\,d\tau
\right\|_{L^p}
&\lesssim
(1+|\lambda|)
\bigl(D(T)^2+D(T)^3\bigr)
\int_1^t
(t-\tau)^{-\frac{k}{2}}
\tau^{-\frac{d}{2p}-\frac{1}{2}}\,d\tau\\
&\lesssim
(1+|\lambda|)
\bigl(D(T)^2+D(T)^3\bigr)
t^{-\frac{k}{2}}.
\end{align*}
for $t\ge 2$ and $k=0,1$.
For the $L^\infty$ estimates, we split the time integral at
$\tau=t/2$ and obtain 
\[
\begin{split}
&\left\|
\nabla^k
\int_2^t
e^{(t-\tau)\Delta}
\vb{F}_h(\vb{u}(\tau))\,d\tau
\right\|_{L^\infty}\\
&\quad\lesssim
(1+|\lambda|)
\bigl(D(T)^2+D(T)^3\bigr)
\bigg\{
\int_2^{\frac{t}{2}}
(t-\tau)^{-\frac{d}{2p}-\frac{k}{2}}
\tau^{-\frac{d}{2p}-\frac{1}{2}}\,d\tau\\
&\hspace{6.7cm}
+
\int_{\frac{t}{2}}^t
(t-\tau)^{-\frac{k}{2}}
\tau^{-\frac{d}{p}-\frac{1}{2}}\,d\tau
\bigg\}\\
&\quad\lesssim
(1+|\lambda|)
\bigl(D(T)^2+D(T)^3\bigr)
t^{-\frac{d}{2p}-\frac{k}{2}}
\end{split}
\]
for $t\ge 2$ and $k=0,1$.

For the vertical component, we write
\[
u_d(t)
=
e^{-2(t-1)}e^{(t-1)\Delta}u_d(1)
+
\int_1^t
e^{-2(t-\tau)}e^{(t-\tau)\Delta}
F_d(\vb{u}(\tau))\,d\tau.
\]
The linear term decays exponentially, and therefore, it satisfies all
the required estimates. Using
\eqref{Fd_endpoint_decay}, Lemma \ref{lem:heat}, and
Lemma \ref{lem:time} (iii), we obtain
\[
\begin{split}
&\left\|
\nabla^k
\int_2^t
e^{-2(t-\tau)}e^{(t-\tau)\Delta}
F_d(\vb{u}(\tau))\,d\tau
\right\|_{L^p}\\
&\quad\lesssim
(1+|\lambda|)
\bigl(D(T)^2+D(T)^3\bigr)
\int_2^t
e^{-2(t-\tau)}
(t-\tau)^{-\frac{k}{2}}
\tau^{-\frac{d}{2p}}\,d\tau\\
&\quad\lesssim
(1+|\lambda|)
\bigl(D(T)^2+D(T)^3\bigr)
t^{-\frac{d}{2p}}
\end{split}
\]
for $t\ge 2$ and $k=0,1$. 
In particular, since $d/(2p)\ge1$,
the case $k=1$ also implies the weaker estimate
\[
\|\nabla u_d(t)\|_{L^p}
\lesssim
t^{-\frac{1}{2}}.
\]
Similarly, by \eqref{Fd_endpoint_decay_inf},
\[
\left\|
\nabla^k
\int_1^t
e^{-2(t-\tau)}e^{(t-\tau)\Delta}
F_d(\vb{u}(\tau))\,d\tau
\right\|_{L^\infty}
\lesssim
(1+|\lambda|)
\bigl(D(T)^2+D(T)^3\bigr)
t^{-\frac{d}{p}}
\]
for $t\ge 2$ and 
for $k=0,1$. 
Since
\[
\frac{d}{p}
\ge
\frac{d}{2p}+\frac{1}{2},
\]
the estimate with $k=1$ also gives
\[
\|\nabla u_d(t)\|_{L^\infty}
\lesssim
t^{-\frac{d}{2p}-\frac{1}{2}}.
\]
Combining the horizontal and vertical estimates obtained above, we have
\begin{equation}\label{bbb}
    D(T)
\le
C_0\|\vb{\varphi}\|_{L^p\cap L^d}
+
C_1(1+|\lambda|)
\left(
D(T)^2+D(T)^3
\right),
\end{equation}
where $C_0,C_1>0$ are independent of $T$.

Finally, we prove that \eqref{bbb} implies 
\begin{equation}\label{ccc}
\sup_{T>2}D(T)
\lesssim
\|\vb{\varphi}\|_{L^p\cap L^d}, 
\end{equation}
which implies \eqref{endpoint_decay} and
\eqref{aux_gradient_decay}.
By enlarging $C_0$ if necessary, we may also assume that $D(2)
\le
C_0\|\vb{\varphi}\|_{L^p\cap L^d}$. 
Set
$K:=2C_0\|\vb{\varphi}\|_{L^p\cap L^d}$. 
Then $D(2)<K$. Moreover, by taking $\eps_0$ sufficiently small,
we may assume that
\[
C_1(1+|\lambda|)
\left(
K^2+K^3
\right)
\le
\frac{K}{4}.
\]
Since $\vb{u}$ is smooth for $t>0$, the function $D(T)$ is continuous
in $T$. Suppose that there exists $T_*>2$ such that
$D(T_*)=K$ and $D(T)<K$ for $2\le T<T_*$. Then the preceding
estimate gives
\[
K
=
D(T_*)
\le
\frac{K}{2}
+
\frac{K}{4}
=
\frac{3K}{4},
\]
which is a contradiction. Therefore,
$D(T)<K$
for any $T>2$. Consequently, \eqref{ccc} holds. 
Thus, the proof of Theorem \ref{thm:SDGE_3d}
(ii) is finished.
\end{proof}

\subsection{Asymptotic profiles in $d\ge3$}\label{sub:4.4}

In this subsection, we prove Theorem \ref{thm:SDGE_3d} (iii).
We prepare two lemmas. 

\begin{lem}\label{lem:modified_initial}
Let $\vb{u}$ be the global solution to 
\eqref{P'} with initial data $\vb{\varphi}\in (L^{p}\cap L^d)(\R^d;\R^d)$, 
obtained in
Theorem \ref{thm:SDGE_3d} (i). Then, for any 
$r\in[p,\infty]$,
\begin{equation}\label{Fh_refined_decay}
\|\vb{F}_h(\vb{u}(t))\|_{L^r}
\lesssim
t^{-\alpha(p,r)-1-\delta^*},
\quad t\ge1,
\end{equation}
where $\delta^*$ is defined by 
\eqref{deltastar}. 
Moreover,
\[
\int_0^\infty
\|\vb{F}_h(\vb{u}(\tau))\|_{L^p}\,d\tau
<\infty,
\]
and the modified initial data
\[
\vb{\psi}_h
:=
\vb{\varphi}_h
+
\int_0^\infty
\vb{F}_h(\vb{u}(\tau))\,d\tau
\]
is well-defined in $L^p$. In addition, 
if $p<2$, then
\[
\int_0^\infty
\|\vb{F}_h(\vb{u}(\tau))\|_{L^2}\,d\tau
<\infty \quad \text{and}\quad  \vb{\psi}_h\in L^2.
\]
\end{lem}

\begin{proof}
By the estimates obtained in Subsection \ref{sub:4.3}, we have
\[
\|\vb{u}(t)\|_{L^\infty}
\lesssim
t^{-\frac{d}{2p}},
\quad
\|u_d(t)\|_{L^\infty}
\lesssim
t^{-\frac{d}{p}}
\]
for $t\ge1$. Moreover, interpolation of the gradient estimates
in \eqref{aux_gradient_decay} gives
\[
\|\nabla\vb{u}(t)\|_{L^r}
\lesssim
t^{-\alpha(p,r)-\frac{1}{2}},
\quad
r\in[p,\infty].
\]
Hence,
\[
\begin{split}
\|(\vb{u}(t)\cdot\nabla)\vb{u}_h(t)\|_{L^r}
&\lesssim
\|\vb{u}(t)\|_{L^\infty}
\|\nabla\vb{u}_h(t)\|_{L^r}
\lesssim
t^{-\alpha(p,r)-\frac{d}{2p}-\frac{1}{2}},\\
\|u_d(t)\vb{u}_h(t)\|_{L^r}
&\le
\|u_d(t)\|_{L^\infty}
\|\vb{u}_h(t)\|_{L^r}
\lesssim
t^{-\alpha(p,r)-\frac{d}{p}},\\
\||\vb{u}(t)|^2\vb{u}_h(t)\|_{L^r}
&\le
\|\vb{u}(t)\|_{L^\infty}^2
\|\vb{u}_h(t)\|_{L^r}
\lesssim
t^{-\alpha(p,r)-\frac{d}{p}}.
\end{split}
\]
If $\lambda=0$, the convective term is absent, $\delta^*=1$, and $1+\delta^* \le d/p$.
Therefore, in both cases,
\[
\|\vb{F}_h(\vb{u}(t))\|_{L^r}
\lesssim
t^{-\alpha(p,r)-1-\delta^*},
\quad
t\ge1,
\]
which proves \eqref{Fh_refined_decay}.

In particular, taking $r=p$, we obtain
\[
\int_1^\infty
\|\vb{F}_h(\vb{u}(\tau))\|_{L^p}\,d\tau
<\infty.
\]
Thus, it remains to consider $0<\tau<1$.
By Theorem \ref{thm:SDGE_3d} (i),
\[
\sup_{0\le\tau\le1}
\|\vb{u}(\tau)\|_{L^p\cap L^d}
<\infty,
\]
while the estimates in Subsection \ref{sub:4.2} give
\[
\|\vb{u}(\tau)\|_{L^\infty}
\lesssim
\tau^{-\frac{1}{2}},
\quad
\|\nabla\vb{u}(\tau)\|_{L^{p_2}}
\lesssim
\tau^{-\frac{7}{12}},
\]
where $p_2 = 6d/5$ (see 
\eqref{choice_p12}).

Choose $a\in(p,\infty)$ so that
\[
\frac{1}{p}=\frac{1}{a}+\frac{1}{p_2}.
\]
Interpolation between $L^p$ and $L^\infty$ gives
\[
\begin{split}
\|\vb{u}(\tau)\|_{L^a}
&\le
\|\vb{u}(\tau)\|_{L^p}^{\frac{p}{a}}
\|\vb{u}(\tau)\|_{L^\infty}^{1-\frac{p}{a}}
\lesssim
\tau^{-\frac{p}{2p_2}}.
\end{split}
\]
Hence,
\[
\begin{split}
\|(\vb{u}\cdot\nabla)\vb{u}_h(\tau)\|_{L^p}
&\lesssim
\|\vb{u}(\tau)\|_{L^a}
\|\nabla\vb{u}_h(\tau)\|_{L^{p_2}}
\lesssim
\tau^{-\frac{7}{12}-\frac{p}{2p_2}}
\lesssim
\tau^{-\frac{19}{24}}.
\end{split}
\]
For the quadratic term,
\[
\|u_d(\tau)\vb{u}_h(\tau)\|_{L^p}
\lesssim
\|\vb{u}(\tau)\|_{L^\infty}
\|\vb{u}(\tau)\|_{L^p}
\lesssim
\tau^{-\frac{1}{2}}.
\]
For the cubic term, choose $b\in[p,\infty]$ so that
\[
\frac{1}{p}=\frac{1}{b}+\frac{2}{d}.
\]
Then interpolation between $L^p$ and $L^\infty$ gives
\[
\begin{split}
\|\vb{u}(\tau)\|_{L^b}
&\le
\|\vb{u}(\tau)\|_{L^p}^{\frac{p}{b}}
\|\vb{u}(\tau)\|_{L^\infty}^{1-\frac{p}{b}}\lesssim
\tau^{-\frac{1}{2}(1-\frac{p}{b})}
=\tau^{-\frac{p}{d}},
\end{split}
\]
and hence
\[
\begin{split}
\||\vb{u}(\tau)|^2\vb{u}_h(\tau)\|_{L^p}
&\lesssim
\|\vb{u}(\tau)\|_{L^d}^2
\|\vb{u}_h(\tau)\|_{L^b}
\lesssim
\|\vb{u}\|_{L^\infty((0,1);L^d)}^2
\tau^{-\frac{p}{d}}
\lesssim
\tau^{-\frac{p}{d}}.
\end{split}
\]
Since $p/d\le1/2$, all these time singularities are integrable.
Thus,
\[
\int_0^1
\|\vb{F}_h(\vb{u}(\tau))\|_{L^p}\,d\tau
<\infty.
\]
Combining this with the estimate on $(1,\infty)$, we obtain
\[
\int_0^\infty
\|\vb{F}_h(\vb{u}(\tau))\|_{L^p}\,d\tau
<\infty,
\]
and hence $\vb{\psi}_h$ is well defined in $L^p$.

Finally, suppose that $p<2$. Since $p<2<d$, interpolation gives
\[
\vb{u}\in C([0,1];L^2).
\]
Choose $a\in(2,\infty)$ so that
\[
\frac{1}{2}=\frac{1}{a}+\frac{1}{p_2}.
\]
Interpolation between $L^2$ and $L^\infty$ gives
\[
\begin{split}
\|\vb{u}(\tau)\|_{L^a}
&\le
\|\vb{u}(\tau)\|_{L^2}^{\frac{2}{a}}
\|\vb{u}(\tau)\|_{L^\infty}^{1-\frac{2}{a}}
\lesssim
\tau^{-\frac{1}{2}(1-\frac{2}{a})}
=\tau^{-\frac{1}{p_2}},
\end{split}
\]
and therefore,
\[
\begin{split}
\|(\vb{u}\cdot\nabla)\vb{u}_h(\tau)\|_{L^2}
&\lesssim
\|\vb{u}(\tau)\|_{L^a}
\|\nabla\vb{u}_h(\tau)\|_{L^{p_2}}
\lesssim
\tau^{-\frac{7}{12}-\frac{1}{p_2}}.
\end{split}
\]
Since
\[
\frac{7}{12}+\frac{1}{p_2}
=
\frac{7}{12}+\frac{5}{6d}
<1,
\]
this term is integrable on $(0,1)$.
The quadratic term satisfies
\[
\|u_d(\tau)\vb{u}_h(\tau)\|_{L^2}
\le
\|u_d(\tau)\|_{L^\infty}
\|\vb{u}_h(\tau)\|_{L^2}
\lesssim
\tau^{-\frac{1}{2}}.
\]
For the cubic term, 
choose $b\in[1,\infty]$ so that
\[
\frac{1}{2}=\frac{1}{d}+\frac{2}{b}.
\]
Then 
\[
\|\vb{u}(\tau)\|_{L^b}^2
\lesssim
\tau^{-1+\frac{2}{b}}
=
\tau^{-\frac{d+2}{2d}}.
\]
Hence,
\[
\||\vb{u}(\tau)|^2\vb{u}_h(\tau)\|_{L^2}
\lesssim
\|\vb{u}(\tau)\|_{L^d}
\|\vb{u}(\tau)\|_{L^b}^2\lesssim \tau^{-\frac{d+2}{2d}},
\]
where 
$(d+2)/(2d)<1$. Therefore,
\[
\int_0^1
\|\vb{F}_h(\vb{u}(\tau))\|_{L^2}\,d\tau
<\infty.
\]
By combining this with \eqref{Fh_refined_decay} for $r=2$, we obtain 
\[
\int_0^\infty
\|\vb{F}_h(\vb{u}(\tau))\|_{L^2}\,d\tau
<\infty.
\]
Since $\vb{\varphi}_h\in L^2$ by interpolation between $L^p$
and $L^d$, we conclude that $\vb{\psi}_h\in L^2$.
\end{proof}

\begin{lem}\label{lem:profile_welldefined}
Let $\vb{\psi}_h$ be defined in
Lemma \ref{lem:modified_initial}, and define
$\vb{z}_h(t):=e^{t\Delta}\vb{\psi}_h$.
Then, for any $t>0$ and any $r\in[p,\infty]$, the integral
\[
z_d(t)
:=
-\int_0^t
e^{-2(t-\tau)}
e^{(t-\tau)\Delta}
|\vb{z}_h(\tau)|^2\,d\tau
\]
converges absolutely in $L^r$. 
\end{lem}

\begin{proof}
Fix $t>0$ and $r\in[p,\infty]$. We divide the integral into
$[0,t/2]$ and $[t/2,t]$.
Set $q_0:=\max\{1,p/2\}$. 
If $p<2$, then 
$\vb{\psi}_h\in L^2$ by Lemma \ref{lem:modified_initial}, while if $p\ge2$, we have
$\vb{\psi}_h\in L^p$. Hence,
\[
\sup_{0\le\tau\le \frac{t}{2}}
\|\vb{z}_h(\tau)\|_{L^{2q_0}}
<\infty.
\]
Since $q_0\le r$ and $t-\tau\ge t/2$ on $[0,t/2]$,
Lemma \ref{lem:heat} yields
\[
\begin{split}
\int_0^{\frac{t}{2}}
\left\|
e^{-2(t-\tau)}
e^{(t-\tau)\Delta}
|\vb{z}_h(\tau)|^2
\right\|_{L^r}\,d\tau
&\lesssim
\int_0^{\frac{t}{2}}
(t-\tau)^{-\alpha(q_0,r)}
\||\vb{z}_h(\tau)|^2\|_{L^{q_0}}\,d\tau\\
&\lesssim
t^{1-\alpha(q_0,r)}
\sup_{0\le\tau\le \frac{t}{2}}
\|\vb{z}_h(\tau)\|_{L^{2q_0}}^2
<\infty.
\end{split}
\]
Next, for $\tau\in[t/2,t]$, Lemma \ref{lem:heat} gives
\[
\|\vb{z}_h(\tau)\|_{L^{2r}}
=
\|e^{\tau\Delta}\vb{\psi}_h\|_{L^{2r}}
\lesssim
\tau^{-\alpha(p,2r)}
\|\vb{\psi}_h\|_{L^p}.
\]
Thus,
\[
\sup_{\frac{t}{2}\le\tau\le t}
\|\vb{z}_h(\tau)\|_{L^{2r}}
<\infty.
\]
Using Lemma \ref{lem:heat}, we obtain
\[
\begin{split}
\int_{\frac{t}{2}}^t
\left\|
e^{-2(t-\tau)}
e^{(t-\tau)\Delta}
|\vb{z}_h(\tau)|^2
\right\|_{L^r}\,d\tau
&\le
\int_{\frac{t}{2}}^t
\||\vb{z}_h(\tau)|^2\|_{L^r}\,d\tau
=
\int_{\frac{t}{2}}^t
\|\vb{z}_h(\tau)\|_{L^{2r}}^2\,d\tau\\
&\le
\frac{t}{2}
\sup_{\frac{t}{2}\le\tau\le t}
\|\vb{z}_h(\tau)\|_{L^{2r}}^2
<\infty.
\end{split}
\]
Therefore, the integral in $z_d(t)$ converges absolutely in
$L^r$ for any $t>0$ and $r\in[p,\infty]$.
\end{proof}
\begin{proof}[Proof of Theorem \ref{thm:SDGE_3d} (iii)]
By Lemmas \ref{lem:modified_initial} and
\ref{lem:profile_welldefined}, the functions
$\vb{z}_h$ and $z_d$ in \eqref{profile_formula} are well defined. Recall the definition of $\ell^*(t)$ in \eqref{ell_star}, i.e.,
\[
\ell^*(t):=
\begin{cases}
1 & \text{if }\delta^*<1,\\
\log(2+t) & \text{if }\delta^*=1.
\end{cases}
\]
Fix $r\in[p,\infty]$. It is enough to consider $t\ge2$, since
the required estimates on $1\le t<2$ follow from the regularity
of $\vb{u}$ and $\vb{z}$.

We first estimate the horizontal component.
By the definition of $\vb{\psi}_h$ and the Duhamel formula,
\[
\vb{u}_h(t)-\vb{z}_h(t)
=
\int_0^t
\left(
e^{(t-\tau)\Delta}-e^{t\Delta}
\right)
\vb{F}_h(\vb{u}(\tau))\,d\tau
-
e^{t\Delta}
\int_t^\infty
\vb{F}_h(\vb{u}(\tau))\,d\tau.
\]
We divide the first integral into $[0,t/2]$ and $[t/2,t]$.
For $0<\tau\le t/2$, we have
\[
e^{(t-\tau)\Delta}-e^{t\Delta}
=
-\int_{t-\tau}^t
\Delta e^{s\Delta}\,ds.
\]
Using the standard heat semigroup estimate
\[
\|\Delta e^{s\Delta}f\|_{L^r}
\lesssim
s^{-\alpha(p,r)-1}\|f\|_{L^p},
\]
we obtain
\[
\begin{split}
\left\|
\int_0^{\frac{t}{2}}
\left(
e^{(t-\tau)\Delta}-e^{t\Delta}
\right)
\vb{F}_h(\vb{u}(\tau))\,d\tau
\right\|_{L^r}
&\lesssim
\int_0^{\frac{t}{2}}
\int_{t-\tau}^t
\|\Delta e^{s\Delta}
\vb{F}_h(\vb{u}(\tau))\|_{L^r}
\,ds\,d\tau\\
&\lesssim
\int_0^{\frac{t}{2}}
\int_{t-\tau}^t
s^{-\alpha(p,r)-1}
\|\vb{F}_h(\vb{u}(\tau))\|_{L^p}
\,ds\,d\tau\\
&\lesssim
t^{-\alpha(p,r)-1}
\int_0^{\frac{t}{2}}
\tau
\|\vb{F}_h(\vb{u}(\tau))\|_{L^p}\,d\tau.
\end{split}
\]
By Lemma \ref{lem:modified_initial},
\[
\begin{split}
\int_0^{\frac{t}{2}}
\tau
\|\vb{F}_h(\vb{u}(\tau))\|_{L^p}\,d\tau
&=
\int_0^1
\tau
\|\vb{F}_h(\vb{u}(\tau))\|_{L^p}\,d\tau
+
\int_1^{\frac{t}{2}}
\tau
\|\vb{F}_h(\vb{u}(\tau))\|_{L^p}\,d\tau\\
&\quad\lesssim
1+
\int_1^{\frac{t}{2}}
\tau\cdot\tau^{-1-\delta^*}\,d\tau\\
&\quad\lesssim
1+
\int_1^{\frac{t}{2}}
\tau^{-\delta^*}\,d\tau\\
&\quad\lesssim
\begin{cases}
t^{1-\delta^*} & \text{if }\delta^*<1,\\
\log(2+t) & \text{if }\delta^*=1.
\end{cases}
\end{split}
\]
Therefore,
\[
\left\|
\int_0^{\frac{t}{2}}
\left(
e^{(t-\tau)\Delta}-e^{t\Delta}
\right)
\vb{F}_h(\vb{u}(\tau))\,d\tau
\right\|_{L^r}
\lesssim
t^{-\alpha(p,r)-\delta^*}\ell^*(t).
\]

On the other hand, by Lemma \ref{lem:heat} and
\eqref{Fh_refined_decay},
\[
\left\|
\int_{\frac{t}{2}}^t
\left(
e^{(t-\tau)\Delta}-e^{t\Delta}
\right)
\vb{F}_h(\vb{u}(\tau))\,d\tau
\right\|_{L^r}
\lesssim
\int_{\frac{t}{2}}^t
\|\vb{F}_h(\vb{u}(\tau))\|_{L^r}\,d\tau\lesssim
t^{-\alpha(p,r)-\delta^*}.
\]
Moreover, Lemmas \ref{lem:modified_initial} and
\ref{lem:heat} give
\[
\begin{split}
\left\|
e^{t\Delta}
\int_t^\infty
\vb{F}_h(\vb{u}(\tau))\,d\tau
\right\|_{L^r}
&\lesssim
t^{-\alpha(p,r)}
\int_t^\infty
\|\vb{F}_h(\vb{u}(\tau))\|_{L^p}\,d\tau\\
&\lesssim
t^{-\alpha(p,r)}
\int_t^\infty
\tau^{-1-\delta^*}\,d\tau\\
&\lesssim
t^{-\alpha(p,r)-\delta^*}.
\end{split}
\]
Combining these estimates, we obtain
\begin{equation}\label{profile_h_decay}
\|\vb{u}_h(t)-\vb{z}_h(t)\|_{L^r}
\lesssim
t^{-\alpha(p,r)-\delta^*}\ell^*(t),
\quad t\ge2.
\end{equation}

We next estimate the vertical component.
By the equations for $u_d$ and $z_d$, we have, for $t\ge1$,
\begin{equation}\label{ddd}
\begin{split}
u_d(t)-z_d(t)
&=
e^{(t-1)(\Delta-2)}
\{u_d(1)-z_d(1)\}\\
&\quad-
\int_1^t
e^{(t-\tau)(\Delta-2)}
\left(
|\vb{u}_h(\tau)|^2-|\vb{z}_h(\tau)|^2
\right)\,d\tau\\
&\quad-
\lambda
\int_1^t
e^{(t-\tau)(\Delta-2)}
(\vb{u}\cdot\nabla)u_d(\tau)\,d\tau\\
&\quad-
3
\int_1^t
e^{(t-\tau)(\Delta-2)}
u_d(\tau)^2\,d\tau\\
&\quad-
\int_1^t
e^{(t-\tau)(\Delta-2)}
|\vb{u}(\tau)|^2u_d(\tau)\,d\tau.
\end{split}
\end{equation}
By using 
\[
\|\vb{z}_h(t)\|_{L^r}
\lesssim
t^{-\alpha(p,r)}
\|\vb{\psi}_h\|_{L^p}
\]
from Lemma \ref{lem:heat}, and 
applying \eqref{profile_h_decay} with $2r$ in place
of $r$, we obtain
\[
\begin{split}
\big\|
|\vb{u}_h(t)|^2-|\vb{z}_h(t)|^2
\big\|_{L^r}
&\le
\|\vb{u}_h(t)-\vb{z}_h(t)\|_{L^{2r}}
\left(
\|\vb{u}_h(t)\|_{L^{2r}}
+
\|\vb{z}_h(t)\|_{L^{2r}}
\right)\\
&\lesssim
t^{-\alpha(p,2r)-\delta^*}\ell^*(t)
\left(
t^{-\alpha(p,2r)}
+
t^{-\alpha(p,2r)}
\right)\\
&\lesssim
t^{-2\alpha(p,2r)-\delta^*}\ell^*(t)
=
t^{-\beta(p,r)-\delta^*}\ell^*(t).
\end{split}
\]

We also recall that the estimates obtained in the proof of
Theorem \ref{thm:SDGE_3d} (ii) give
\[
\|\nabla u_d(t)\|_{L^p}
\lesssim
t^{-\frac{d}{2p}},
\quad
\|\nabla u_d(t)\|_{L^\infty}
\lesssim
t^{-\frac{d}{p}}.
\]
Hence, by interpolation,
\[
\|\nabla u_d(t)\|_{L^r}
\lesssim
t^{-\beta(p,r)}.
\]
Together with \eqref{ATDE_3d}, this yields
\[
\begin{split}
\|(\vb{u}(t)\cdot\nabla)u_d(t)\|_{L^r}
&\lesssim
\|\vb{u}(t)\|_{L^\infty}
\|\nabla u_d(t)\|_{L^r}
\lesssim
t^{-\beta(p,r)-\frac{d}{2p}},\\
\|u_d(t)^2\|_{L^r}
&\le
\|u_d(t)\|_{L^\infty}
\|u_d(t)\|_{L^r}
\lesssim
t^{-\beta(p,r)-\frac{d}{p}},\\
\||\vb{u}(t)|^2u_d(t)\|_{L^r}
&\le
\|\vb{u}(t)\|_{L^\infty}^2
\|u_d(t)\|_{L^r}
\lesssim
t^{-\beta(p,r)-\frac{d}{p}}.
\end{split}
\]
Since $\delta^*\le 1\le d/(2p)$
and $\ell^*(t)\ge1$, all the nonlinear terms in \eqref{ddd} 
are bounded in $L^r$ by
$Ct^{-\beta(p,r)-\delta^*}\ell^*(t)$. 

The linear term decays exponentially, and hence,
\[
\left\|
e^{(t-1)(\Delta-2)}
\{u_d(1)-z_d(1)\}
\right\|_{L^r}
\lesssim
t^{-\beta(p,r)-\delta^*}\ell^*(t).
\]
If $\delta^*<1$, Lemma \ref{lem:time} (iii) gives
\[
\int_1^t
e^{-2(t-\tau)}
\tau^{-\beta(p,r)-\delta^*}\,d\tau
\lesssim
t^{-\beta(p,r)-\delta^*}.
\]
If $\delta^*=1$, then
$\log(2+\tau)\le\log(2+t)$ for $1\le\tau\le t$, and
Lemma \ref{lem:time} (iii) gives
\[
\begin{split}
\int_1^t
e^{-2(t-\tau)}
\tau^{-\beta(p,r)-1}
\log(2+\tau)\,d\tau
&\lesssim
\log(2+t)
\int_1^t
e^{-2(t-\tau)}
\tau^{-\beta(p,r)-1}\,d\tau\\
&\lesssim
t^{-\beta(p,r)-1}\log(2+t).
\end{split}
\]
Thus, in both cases,
\begin{equation}\label{profile_d_decay}
\|u_d(t)-z_d(t)\|_{L^r}
\lesssim
t^{-\beta(p,r)-\delta^*}\ell^*(t),
\quad t\ge2.
\end{equation}

Combining \eqref{profile_h_decay} and
\eqref{profile_d_decay}, we obtain \eqref{ATDE_3d_profile}. 
The proof of Theorem~\ref{thm:SDGE_3d} (iii) is complete.
\end{proof}

\section{The case $d=2$: proof of Theorem
\ref{thm:SDGE_2d}}\label{sec:2d}

Throughout this section, let $d=2$, $\lambda\in\R$, and $q>2$.
We write $\vb{u}=(u_1,u_2)$.
Since the quadratic nonlinearity is Fujita critical in
$L^1(\R^2)$, the global fixed-point argument from $t=0$
used in Section \ref{sec:3d} is not directly applicable.
Instead, we first construct a solution on $[0,1]$ by
Proposition \ref{prop:LWP_2d}, and then perform a large-time
fixed-point argument starting from $t=1$.

\subsection{The auxiliary space}\label{sub:5.1}

We begin by introducing an auxiliary space for the large-time
fixed-point argument. For a function
$\vb{u}=(u_1,u_2)$ on $[1,\infty)\times\R^2$, we define
\[
\begin{split}
\|\vb{u}\|_{\mathcal Z_2}
:={}&
\sup_{t\ge1}t^{\frac{1}{2}}\|u_1(t)\|_{L^2}
+
\sup_{t\ge1}t\|\nabla u_1(t)\|_{L^2}\\
&+
\sup_{t\ge1}t^{\frac{3}{2}}\|u_2(t)\|_{L^2}
+
\sup_{t\ge1}t^{\frac{3}{2}}\|\nabla u_2(t)\|_{L^2}.
\end{split}
\]
We set
\begin{equation}\label{Zsp_2}
   \mathcal Z_2
:=
\left\{
\vb{u}\in C([1,\infty);H^1(\R^2;\R^2)):
\|\vb{u}\|_{\mathcal Z_2}<\infty
\right\}. 
\end{equation}
Then $\mathcal Z_2$ is a Banach space.
For $\vb{f}\in (L^1\cap H^1)(\R^2;\R^2)$, define
\[
\Phi_2(\vb{u})(t)
:=
\mathcal S(t-1)\vb{f}
+
\int_1^t
\mathcal S(t-\tau)\vb{F}(\vb{u}(\tau))\,d\tau,
\quad t\ge1.
\]
The following estimates will be used in the proof of
Theorem \ref{thm:SDGE_2d} (i).

\begin{lem}\label{lem:auxiliary_2d}
There exists a constant $C>0$ such that the following statements hold.
\begin{enumerate}[\rm (i)]
\item For any $\vb{f}\in L^1\cap H^1$,
\[
\|\mathcal S(\cdot-1)\vb{f}\|_{\mathcal Z_2}
\le
C
\left(
\|\vb{f}\|_{L^1}
+
\|\vb{f}\|_{H^1}
\right).
\]

\item The map $\Phi_2$ maps $\mathcal Z_2$ into itself and satisfies
\[
\|\Phi_2(\vb{u})\|_{\mathcal Z_2}
\le
C
\left(
\|\vb{f}\|_{L^1}
+
\|\vb{f}\|_{H^1}
\right)
+
C(1+|\lambda|)
\left(
\|\vb{u}\|_{\mathcal Z_2}^2
+
\|\vb{u}\|_{\mathcal Z_2}^3
\right)
\]
for any $\vb{f}\in L^1\cap H^1$ and any $\vb{u}\in\mathcal Z_2$. Moreover,
\[
\|\Phi_2(\vb{u})-\Phi_2(\tilde{\vb{u}})\|_{\mathcal Z_2}
\le
C(1+|\lambda|)
\left(
M+M^2
\right)
\|\vb{u}-\tilde{\vb{u}}\|_{\mathcal Z_2}
\]
for any $\vb{u}, \tilde{\vb{u}}\in\mathcal Z_2$, 
where $M:=
\|\vb{u}\|_{\mathcal Z_2}
+
\|\tilde{\vb{u}}\|_{\mathcal Z_2}$.
\end{enumerate}
\end{lem}

\begin{proof}
We first prove (i). For the horizontal component, 
by
Lemma
\ref{lem:heat}, we have
\[
\|\nabla^k e^{(t-1)\Delta}f_1\|_{L^2}
\lesssim
(t-1)^{-\frac{k+1}{2}}\|f_1\|_{L^1}
\]
for $t\ge2$ and $k=0,1$. On the other hand, for $1\le t\le2$, we also have 
\[
\|e^{(t-1)\Delta}f_1\|_{L^2}
+
\|\nabla e^{(t-1)\Delta}f_1\|_{L^2}
\lesssim
\|f_1\|_{H^1}.
\]
Hence,
\[
\sup_{t\ge1}
t^{\frac{1}{2}}
\|e^{(t-1)\Delta}f_1\|_{L^2}
+
\sup_{t\ge1}
t
\|\nabla e^{(t-1)\Delta}f_1\|_{L^2}
\lesssim
\|f_1\|_{L^1}
+
\|f_1\|_{H^1}.
\]
For the vertical component, we have the exponential time decay estimates:
\[
\sup_{t\ge1}
t^{\frac{3}{2}}
e^{-2(t-1)}
\|e^{(t-1)\Delta}f_2\|_{L^2}
+
\sup_{t\ge1}
t^{\frac{3}{2}}
e^{-2(t-1)}
\|\nabla e^{(t-1)\Delta}f_2\|_{L^2}
\lesssim
\|f_2\|_{H^1}.
\]
Therefore,
\[
\|\mathcal S(\cdot-1)\vb{f}\|_{\mathcal Z_2}
\lesssim
\|\vb{f}\|_{L^1}
+
\|\vb{f}\|_{H^1}.
\]

We next prove (ii). By the definition of $\mathcal Z_2$, we have
\[
\begin{split}
\|u_1(t)\|_{L^2}
&\le
t^{-\frac{1}{2}}
\|\vb{u}\|_{\mathcal Z_2},
\quad
\|\nabla u_1(t)\|_{L^2}
\le
t^{-1}
\|\vb{u}\|_{\mathcal Z_2},\\
\|u_2(t)\|_{L^2}
&\le
t^{-\frac{3}{2}}
\|\vb{u}\|_{\mathcal Z_2},
\quad
\|\nabla u_2(t)\|_{L^2}
\le
t^{-\frac{3}{2}}
\|\vb{u}\|_{\mathcal Z_2}
\end{split}
\]
for $t\ge1$. By Lemma \ref{lem:GN} (ii),
\[
\|u_1(t)\|_{L^4}
\lesssim
t^{-\frac{3}{4}}
\|\vb{u}\|_{\mathcal Z_2},
\quad
\|u_2(t)\|_{L^4}
\lesssim
t^{-\frac{3}{2}}
\|\vb{u}\|_{\mathcal Z_2}.
\]
In particular,
\[
\|\vb{u}(t)\|_{L^2}
\lesssim
t^{-\frac{1}{2}}
\|\vb{u}\|_{\mathcal Z_2},
\quad
\|\vb{u}(t)\|_{L^4}
\lesssim
t^{-\frac{3}{4}}
\|\vb{u}\|_{\mathcal Z_2}.
\]

For the horizontal nonlinearity
\[
F_1(\vb{u})
=
-\lambda(\vb{u}\cdot\nabla)u_1
-2u_2u_1
-|\vb{u}|^2u_1,
\]
By H\"older's inequality, we have
\[
\begin{split}
\|(\vb{u}(t)\cdot\nabla)u_1(t)\|_{L^1}
&\le
\|\vb{u}(t)\|_{L^2}
\|\nabla u_1(t)\|_{L^2}\lesssim
t^{-\frac{3}{2}}
\|\vb{u}\|_{\mathcal Z_2}^2,\\
\|u_2(t)u_1(t)\|_{L^1}
&\le
\|u_2(t)\|_{L^2}
\|u_1(t)\|_{L^2}\lesssim
t^{-2}
\|\vb{u}\|_{\mathcal Z_2}^2,\\
\||\vb{u}(t)|^2u_1(t)\|_{L^1}
&\le
\|\vb{u}(t)\|_{L^4}^2
\|u_1(t)\|_{L^2}\lesssim
t^{-2}
\|\vb{u}\|_{\mathcal Z_2}^3.
\end{split}
\]
Thus,
\begin{equation}\label{F1_Z2_L1}
\|F_1(\vb{u}(t))\|_{L^1}
\lesssim
(1+|\lambda|)
\left(
\|\vb{u}\|_{\mathcal Z_2}^2
+
\|\vb{u}\|_{\mathcal Z_2}^3
\right)
t^{-\frac{3}{2}}.
\end{equation}
Similarly,
\[
\begin{split}
\|(\vb{u}\cdot\nabla)u_1(t)\|_{L^{\frac{4}{3}}}
&\le
\|\vb{u}(t)\|_{L^4}
\|\nabla u_1(t)\|_{L^2}\lesssim
t^{-\frac{7}{4}}
\|\vb{u}\|_{\mathcal Z_2}^2,\\
\|u_2(t)u_1(t)\|_{L^{\frac{4}{3}}}
&\le
\|u_2(t)\|_{L^2}
\|u_1(t)\|_{L^4}\lesssim
t^{-\frac{9}{4}}
\|\vb{u}\|_{\mathcal Z_2}^2,\\
\||\vb{u}(t)|^2u_1(t)\|_{L^{\frac{4}{3}}}
&\le
\|\vb{u}(t)\|_{L^4}^2
\|u_1(t)\|_{L^4}\lesssim
t^{-\frac{9}{4}}
\|\vb{u}\|_{\mathcal Z_2}^3.
\end{split}
\]
Hence,
\begin{equation}\label{F1_Z2_L43}
\|F_1(\vb{u}(t))\|_{L^{\frac{4}{3}}}
\lesssim
(1+|\lambda|)
\left(
\|\vb{u}\|_{\mathcal Z_2}^2
+
\|\vb{u}\|_{\mathcal Z_2}^3
\right)
t^{-\frac{7}{4}}.
\end{equation}

For the vertical nonlinearity, we write
\[
F_2(\vb{u})
=
-u_1^2
-\lambda(\vb{u}\cdot\nabla)u_2
-3u_2^2
-|\vb{u}|^2u_2.
\]
The first term satisfies
\begin{equation}\label{u1sq_Z2}
\|u_1(t)^2\|_{L^2}
=
\|u_1(t)\|_{L^4}^2
\lesssim
t^{-\frac{3}{2}}
\|\vb{u}\|_{\mathcal Z_2}^2.
\end{equation}
For the remaining terms, we have
\[
\begin{split}
\|(\vb{u}(t)\cdot\nabla)u_2(t)\|_{L^1}
&\le
\|\vb{u}(t)\|_{L^2}
\|\nabla u_2(t)\|_{L^2}\lesssim
t^{-2}
\|\vb{u}\|_{\mathcal Z_2}^2,\\
\|u_2(t)^2\|_{L^1}
&\lesssim
t^{-3}
\|\vb{u}\|_{\mathcal Z_2}^2,\\
\||\vb{u}(t)|^2u_2(t)\|_{L^1}
&\le
\|\vb{u}(t)\|_{L^4}^2
\|u_2(t)\|_{L^2}\lesssim
t^{-3}
\|\vb{u}\|_{\mathcal Z_2}^3,
\end{split}
\]
and
\[
\begin{split}
\|(\vb{u}(t)\cdot\nabla)u_2(t)\|_{L^{\frac{4}{3}}}
&\le
\|\vb{u}(t)\|_{L^4}
\|\nabla u_2(t)\|_{L^2}\lesssim
t^{-\frac{9}{4}}
\|\vb{u}\|_{\mathcal Z_2}^2,\\
\|u_2(t)^2\|_{L^{\frac{4}{3}}}
&\le
\|u_2(t)\|_{L^2}
\|u_2(t)\|_{L^4}\lesssim
t^{-3}
\|\vb{u}\|_{\mathcal Z_2}^2,\\
\||\vb{u}(t)|^2u_2(t)\|_{L^{\frac{4}{3}}}
&\le
\|\vb{u}(t)\|_{L^4}^2
\|u_2(t)\|_{L^4}\lesssim
t^{-3}
\|\vb{u}\|_{\mathcal Z_2}^3.
\end{split}
\]
Therefore,
\begin{align}
\|F_2(\vb{u}(t))+u_1(t)^2\|_{L^1}
&\lesssim
(1+|\lambda|)
\left(
\|\vb{u}\|_{\mathcal Z_2}^2
+
\|\vb{u}\|_{\mathcal Z_2}^3
\right)
t^{-2},
\label{F2_Z2_L1}\\
\|F_2(\vb{u}(t))+u_1(t)^2\|_{L^{\frac{4}{3}}}
&\lesssim
(1+|\lambda|)
\left(
\|\vb{u}\|_{\mathcal Z_2}^2
+
\|\vb{u}\|_{\mathcal Z_2}^3
\right)
t^{-\frac{9}{4}}.
\label{F2_Z2_L43}
\end{align}

We now estimate the Duhamel terms. For the horizontal component, by combining 
\eqref{F1_Z2_L1}, Lemma \ref{lem:heat}, and
Lemma \ref{lem:time} (ii), we estimate 
\[
\begin{split}
\left\|
\int_1^t
e^{(t-\tau)\Delta}
F_1(\vb{u}(\tau))\,d\tau
\right\|_{L^2}
&\lesssim
(1+|\lambda|)
\left(
\|\vb{u}\|_{\mathcal Z_2}^2
+
\|\vb{u}\|_{\mathcal Z_2}^3
\right)
\int_1^t
(t-\tau)^{-\frac{1}{2}}
\tau^{-\frac{3}{2}}\,d\tau\\
&\lesssim
(1+|\lambda|)
\left(
\|\vb{u}\|_{\mathcal Z_2}^2
+
\|\vb{u}\|_{\mathcal Z_2}^3
\right)
t^{-\frac{1}{2}}
\end{split}
\]
for $t\ge2$.

For the gradient estimate, we split the time integral at
$\tau=t/2$. By \eqref{F1_Z2_L1},
\eqref{F1_Z2_L43}, and Lemma \ref{lem:heat}, we obtain
\[
\begin{aligned}
&\left\|
\nabla\int_1^t e^{(t-\tau)\Delta}
F_1(\vb{u}(\tau))\,d\tau
\right\|_{L^2}\\
&\quad\le
\int_1^{\frac{t}{2}}
\left\|\nabla e^{(t-\tau)\Delta}
F_1(\vb{u}(\tau))\right\|_{L^2}\,d\tau
+
\int_{\frac{t}{2}}^t
\left\|\nabla e^{(t-\tau)\Delta}
F_1(\vb{u}(\tau))\right\|_{L^2}\,d\tau\\
&\quad\lesssim
\int_1^{\frac{t}{2}}
(t-\tau)^{-1}
\|F_1(\vb{u}(\tau))\|_{L^1}\,d\tau
+
\int_{\frac{t}{2}}^t
(t-\tau)^{-\frac{3}{4}}
\|F_1(\vb{u}(\tau))\|_{L^{\frac{4}{3}}}\,d\tau\\
&\quad\lesssim
(1+|\lambda|)
\left(
\|\vb{u}\|_{\mathcal Z_2}^2
+
\|\vb{u}\|_{\mathcal Z_2}^3
\right)
\left\{
\int_1^{\frac{t}{2}}
(t-\tau)^{-1}\tau^{-\frac{3}{2}}\,d\tau
+
\int_{\frac{t}{2}}^t
(t-\tau)^{-\frac{3}{4}}\tau^{-\frac{7}{4}}\,d\tau
\right\}\\
&\quad\lesssim
(1+|\lambda|)
\left(
\|\vb{u}\|_{\mathcal Z_2}^2
+
\|\vb{u}\|_{\mathcal Z_2}^3
\right)
\left(t^{-1}+t^{-\frac{3}{2}}\right)\\
&\quad\lesssim
(1+|\lambda|)
\left(
\|\vb{u}\|_{\mathcal Z_2}^2
+
\|\vb{u}\|_{\mathcal Z_2}^3
\right)t^{-1}
\end{aligned}
\]
for $t\ge2$.

For the vertical component, using
\[
F_2(\vb{u})=-u_1^2+(F_2(\vb{u})+u_1^2),
\]
we obtain, by \eqref{u1sq_Z2},
\eqref{F2_Z2_L1}, Lemma \ref{lem:heat}, and
Lemma \ref{lem:time} (iii),
\[
\begin{split}
&\left\|
\int_1^t
e^{(t-\tau)(\Delta-2)}
F_2(\vb{u}(\tau))\,d\tau
\right\|_{L^2}\\
&\qquad\le
\int_1^t
e^{-2(t-\tau)}
\left\|
e^{(t-\tau)\Delta}u_1(\tau)^2
\right\|_{L^2}\,d\tau\\
&\qquad\qquad+
\int_1^t
e^{-2(t-\tau)}
\left\|
e^{(t-\tau)\Delta}
(F_2(\vb{u}(\tau))+u_1(\tau)^2)
\right\|_{L^2}\,d\tau\\
&\qquad\lesssim
\int_1^t
e^{-2(t-\tau)}
\|u_1(\tau)^2\|_{L^2}\,d\tau\\
&\qquad\qquad+
\int_1^t
e^{-2(t-\tau)}
(t-\tau)^{-\frac{1}{2}}
\|F_2(\vb{u}(\tau))+u_1(\tau)^2\|_{L^1}
\,d\tau\\
&\qquad\lesssim
\|\vb{u}\|_{\mathcal Z_2}^2
\int_1^t
e^{-2(t-\tau)}
\tau^{-\frac{3}{2}}\,d\tau\\
&\qquad\qquad+
(1+|\lambda|)
\left(
\|\vb{u}\|_{\mathcal Z_2}^2
+
\|\vb{u}\|_{\mathcal Z_2}^3
\right)
\int_1^t
e^{-2(t-\tau)}
(t-\tau)^{-\frac{1}{2}}
\tau^{-2}\,d\tau\\
&\qquad\lesssim
(1+|\lambda|)
\left(
\|\vb{u}\|_{\mathcal Z_2}^2
+
\|\vb{u}\|_{\mathcal Z_2}^3
\right)
t^{-\frac{3}{2}}.
\end{split}
\]
for $t\ge2$.
Similarly, by \eqref{u1sq_Z2},
\eqref{F2_Z2_L43}, Lemma \ref{lem:heat}, and
Lemma \ref{lem:time} (iii),
\[
\begin{split}
&\left\|
\nabla
\int_1^t
e^{(t-\tau)(\Delta-2)}
F_2(\vb{u}(\tau))\,d\tau
\right\|_{L^2}\\
&\qquad\le
\int_1^t
e^{-2(t-\tau)}
\left\|
\nabla e^{(t-\tau)\Delta}
u_1(\tau)^2
\right\|_{L^2}\,d\tau\\
&\qquad\qquad+
\int_1^t
e^{-2(t-\tau)}
\left\|
\nabla e^{(t-\tau)\Delta}
(F_2(\vb{u}(\tau))+u_1(\tau)^2)
\right\|_{L^2}\,d\tau\\
&\qquad\lesssim
\int_1^t
e^{-2(t-\tau)}
(t-\tau)^{-\frac{1}{2}}
\|u_1(\tau)^2\|_{L^2}\,d\tau\\
&\qquad\qquad+
\int_1^t
e^{-2(t-\tau)}
(t-\tau)^{-\frac{3}{4}}
\|F_2(\vb{u}(\tau))+u_1(\tau)^2\|_{L^{\frac{4}{3}}}
\,d\tau\\
&\qquad\lesssim
\|\vb{u}\|_{\mathcal Z_2}^2
\int_1^t
e^{-2(t-\tau)}
(t-\tau)^{-\frac{1}{2}}
\tau^{-\frac{3}{2}}\,d\tau\\
&\qquad\qquad+
(1+|\lambda|)
\left(
\|\vb{u}\|_{\mathcal Z_2}^2
+
\|\vb{u}\|_{\mathcal Z_2}^3
\right)
\int_1^t
e^{-2(t-\tau)}
(t-\tau)^{-\frac{3}{4}}
\tau^{-\frac{9}{4}}\,d\tau\\
&\qquad\lesssim
(1+|\lambda|)
\left(
\|\vb{u}\|_{\mathcal Z_2}^2
+
\|\vb{u}\|_{\mathcal Z_2}^3
\right)
t^{-\frac{3}{2}}.
\end{split}
\]
for $t\ge2$.

The corresponding estimates on $1\le t\le2$ follow directly from
\eqref{F1_Z2_L43}, \eqref{u1sq_Z2}, and
\eqref{F2_Z2_L43}, since the singularities at $\tau=t$ are
integrable. Combining these estimates with (i), we obtain
\[
\|\Phi_2(\vb{u})\|_{\mathcal Z_2}
\le
C
\left(
\|\vb{f}\|_{L^1}
+
\|\vb{f}\|_{H^1}
\right)
+
C(1+|\lambda|)
\left(
\|\vb{u}\|_{\mathcal Z_2}^2
+
\|\vb{u}\|_{\mathcal Z_2}^3
\right).
\]

Finally, using the standard factorizations for the differences of
the convective, quadratic, and cubic terms, and repeating the
preceding estimates, we obtain
\[
\|\Phi_2(\vb{u})-\Phi_2(\tilde{\vb{u}})\|_{\mathcal Z_2}
\le
C(1+|\lambda|)
\left(
M+M^2
\right)
\|\vb{u}-\tilde{\vb{u}}\|_{\mathcal Z_2},
\]
where $M
:=
\|\vb{u}\|_{\mathcal Z_2}
+
\|\tilde{\vb{u}}\|_{\mathcal Z_2}$.
The same estimates, together with the strong continuity of the
semigroups, show that the Duhamel terms belong to
$C([1,\infty);H^1)$. Thus, $\Phi_2$ maps $\mathcal Z_2$ into
itself.
\end{proof}

\subsection{Small data global existence in $d=2$}\label{sub:5.2}

In this subsection, we prove Theorem \ref{thm:SDGE_2d} (i).

\begin{proof}[Proof of Theorem \ref{thm:SDGE_2d} (i)]
We divide the proof into four steps.

\smallskip
\noindent
\emph{Step 1: Local solution up to $t=1$.} 
 By Proposition~\ref{prop:LWP_2d}, if
$\|\vb{\varphi}\|_{L^1\cap L^q}$ is sufficiently small, then
\eqref{P'} admits a unique mild solution $\vb{u}\in C([0,1];L^1\cap L^q)$ with $\vb{u}\in Y_1$ on $[0,1]$.
Moreover,
\begin{equation}\label{2d_at_one}
\|\vb{u}(1)\|_{L^1}
+
\|\vb{u}(1)\|_{H^1}
+
\|\nabla\vb{u}(1)\|_{L^q}
\le
C\|\vb{\varphi}\|_{L^1\cap L^q}.
\end{equation}

\smallskip
\noindent
\emph{Step 2: Large-time fixed-point argument.}
Set $\vb{f}:=\vb{u}(1)$.
For $R>0$, define
\[
\mathcal Z_{2,R}
:=
\left\{
\vb{u}\in\mathcal Z_2:
\|\vb{u}\|_{\mathcal Z_2}\le R
\right\}.
\]
Since $\mathcal Z_2$ is a Banach space, $\mathcal Z_{2,R}$ is a
complete metric space with respect to the metric induced by
$\|\cdot\|_{\mathcal Z_2}$.

Let $C>0$ be the constant in Lemma
\ref{lem:auxiliary_2d}. We choose $R>0$ sufficiently small so that
\[
C(1+|\lambda|)
\left(
2R+4R^2
\right)
\le
\frac{1}{2}.
\]
By \eqref{2d_at_one}, if
$\|\vb{\varphi}\|_{L^1\cap L^q}$ is sufficiently small, then
\[
C
\left(
\|\vb{f}\|_{L^1}
+
\|\vb{f}\|_{H^1}
\right)
+
C(1+|\lambda|)
\left(
R^2+R^3
\right)
\le R.
\]
Hence, Lemma \ref{lem:auxiliary_2d} gives $\Phi_2(\mathcal Z_{2,R})
\subset
\mathcal Z_{2,R}$.
Moreover, for
$\vb{u},\tilde{\vb{u}}\in\mathcal Z_{2,R}$,
\[
\|\Phi_2(\vb{u})
-
\Phi_2(\tilde{\vb{u}})\|_{\mathcal Z_2}
\le
\frac{1}{2}
\|\vb{u}-\tilde{\vb{u}}\|_{\mathcal Z_2}.
\]
Therefore, Banach's fixed point theorem yields a unique
$\vb{u}\in\mathcal Z_{2,R}$ satisfying
\[
\vb{u}(t)
=
\mathcal S(t-1)\vb{f}
+
\int_1^t
\mathcal S(t-\tau)
\vb{F}(\vb{u}(\tau))\,d\tau,
\quad t\ge1.
\]
Thus, this solution extends the local solution obtained in Step 1
to a global mild solution of \eqref{P'}.

Furthermore, by decreasing $R$ if necessary and using the estimate
in Lemma \ref{lem:auxiliary_2d}, we obtain
\[
\|\vb{u}\|_{\mathcal Z_2}
\lesssim
\|\vb{f}\|_{L^1}
+
\|\vb{f}\|_{H^1}
\lesssim
\|\vb{\varphi}\|_{L^1\cap L^q}.
\]

\smallskip
\noindent
\emph{Step 3: $L^1\cap L^q$ continuity and smoothing.}
It remains to verify the regularity stated in the theorem.
We first show that
\[
\vb{u}\in C([1,\infty);L^1).
\]
In a similar way to the estimates in the proof of Lemma
\ref{lem:auxiliary_2d}, we obtain
\[
\|F_1(\vb{u}(t))\|_{L^1}
\lesssim
(1+|\lambda|)
\left(
\|\vb{u}\|_{\mathcal Z_2}^2
+
\|\vb{u}\|_{\mathcal Z_2}^3
\right)
t^{-\frac{3}{2}},
\]
and
\[
\begin{split}
\|F_2(\vb{u}(t))\|_{L^1}
&\lesssim
\|u_1(t)\|_{L^2}^2+
(1+|\lambda|)
\left(
\|\vb{u}\|_{\mathcal Z_2}^2
+
\|\vb{u}\|_{\mathcal Z_2}^3
\right)t^{-2}\\
&\lesssim
\|\vb{u}\|_{\mathcal Z_2}^2t^{-1}
+
(1+|\lambda|)
\left(
\|\vb{u}\|_{\mathcal Z_2}^2
+
\|\vb{u}\|_{\mathcal Z_2}^3
\right)t^{-2}.
\end{split}
\]
Therefore,
\[
\sup_{t\ge1}\|\vb{u}(t)\|_{L^1}
\lesssim
\|\vb{f}\|_{L^1}
+
(1+|\lambda|)
\left(
\|\vb{u}\|_{\mathcal Z_2}^2
+
\|\vb{u}\|_{\mathcal Z_2}^3
\right).
\]
The same estimates, together with the strong continuity of the
semigroups on $L^1$, show that
$\vb{u}\in C([1,\infty);L^1)$.

On the other hand, $\vb{u}\in C([1,\infty);H^1)$
by the definition of $\mathcal Z_2$. Since
$H^1(\R^2)\hookrightarrow L^q(\R^2)$ for any finite $q\ge2$,
we also have $\vb{u}\in C([1,\infty);L^q)$.
Combining this with Step 1, we conclude that $\vb{u}\in
C([0,\infty);L^1\cap L^q)$ and $\vb{u}|_{[1,\infty)}\in\mathcal Z_2$. 

In addition, Proposition \ref{prop:LWP_2d} gives the smoothing on
$(0,1]$. For $t>1$, the Duhamel formula and standard parabolic
regularity imply $\vb{u}(t)\in L^\infty(\R^2;\R^2)$
and, by iteration,
$\vb{u}\in
C^\infty((0,\infty)\times\R^2;\R^2)$.

\smallskip
\noindent
\emph{Final step: Uniqueness.} 
Let $\vb{v}$ be another mild solution in this class with the same
initial data. By Proposition~\ref{prop:LWP_2d}, the two solutions
agree on $[0,1]$.
For $T\ge1$, let $D(T)$ denote the norm of $\vb{u}-\vb{v}$
in $\mathcal Z_2$ with the suprema restricted to $1\le t\le T$.
Since $\|\vb{u}\|_{\mathcal Z_2}\le R$, the difference estimate
in Lemma~\ref{lem:auxiliary_2d}~(ii), restricted to $[1,T]$, gives
\[
D(T)\le C(1+|\lambda|)
\bigl(2R+D(T)+(2R+D(T))^2\bigr)D(T).
\]
By the choice of $R$, the coefficient on the right is less than one
whenever $D(T)$ is sufficiently small.
Since $D(1)=0$ and $D$ is continuous by \eqref{Zsp_2},
we obtain $D(T)=0$ for any $T\ge1$.
This completes the proof of Theorem
\ref{thm:SDGE_2d} (i).
\end{proof}

\subsection{Decay estimates in $d=2$}\label{sub:5.3}

In this subsection, we prove Theorem \ref{thm:SDGE_2d} (ii).

\begin{proof}[Proof of Theorem \ref{thm:SDGE_2d} (ii)]
The proof is almost the same as that of Theorem \ref{thm:SDGE_3d} (ii). 

Let $\vb{u}=(u_1,u_2)$ be the global solution obtained in
Theorem~\ref{thm:SDGE_2d} (i).
By interpolation, it is enough to prove the endpoint estimates
\begin{equation}\label{endpoint_decay_2d}
\begin{split}
&
\sup_{t\ge1}\|u_1(t)\|_{L^1}
+
\sup_{t\ge1}t\|u_1(t)\|_{L^\infty}\\
&\quad+
\sup_{t\ge1}t\|u_2(t)\|_{L^1}
+
\sup_{t\ge1}t^2\|u_2(t)\|_{L^\infty}
<\infty.
\end{split}
\end{equation}
Indeed, for $r\in[1,\infty]$, interpolation gives
\[
\|u_1(t)\|_{L^r}
\lesssim
t^{-1+\frac{1}{r}},
\quad
\|u_2(t)\|_{L^r}
\lesssim
t^{-2+\frac{1}{r}}.
\]

As in Subsection \ref{sub:4.3}, we prove
\eqref{endpoint_decay_2d} together with the auxiliary gradient
estimates
\begin{equation}\label{aux_gradient_decay_2d}
\sup_{t\ge1}
t^{\frac{1}{2}}\|\nabla\vb{u}(t)\|_{L^1}
+
\sup_{t\ge1}
t^{\frac{3}{2}}\|\nabla\vb{u}(t)\|_{L^\infty}
<\infty.
\end{equation}
We will also obtain the stronger estimates for the vertical
component
\begin{equation}\label{vertical_gradient_decay_2d}
\sup_{t\ge1}
t\|\nabla u_2(t)\|_{L^1}
+
\sup_{t\ge1}
t^2\|\nabla u_2(t)\|_{L^\infty}
<\infty.
\end{equation}

The estimates on $1\le t<2$ follow from
Theorem \ref{thm:SDGE_2d} (i) and the estimates in its proof.
For $T\ge2$, set
\[
\begin{split}
D_2(T):=
\sup_{1\le t\le T}\bigg\{
&
\|u_1(t)\|_{L^1}
+
t\|u_1(t)\|_{L^\infty}
+
t\|u_2(t)\|_{L^1}
+
t^2\|u_2(t)\|_{L^\infty}\\
&\quad+
t^{\frac{1}{2}}\|\nabla\vb{u}(t)\|_{L^1}
+
t^{\frac{3}{2}}\|\nabla\vb{u}(t)\|_{L^\infty}
\bigg\}.
\end{split}
\]
For $1\le t\le T$, we have
\[
\|\vb{u}(t)\|_{L^\infty}
\lesssim
D_2(T)t^{-1},
\quad
\|\nabla\vb{u}(t)\|_{L^1}
\le
D_2(T)t^{-\frac{1}{2}},
\quad
\|\nabla\vb{u}(t)\|_{L^\infty}
\le
D_2(T)t^{-\frac{3}{2}}.
\]
Moreover,
\[
\|u_1(t)\|_{L^2}^2
\le
\|u_1(t)\|_{L^1}
\|u_1(t)\|_{L^\infty}
\lesssim
D_2(T)^2t^{-1},
\]
and
\[
\|u_2(t)\|_{L^2}^2
\le
\|u_2(t)\|_{L^1}
\|u_2(t)\|_{L^\infty}
\lesssim
D_2(T)^2t^{-3}.
\]

For the horizontal nonlinearity
\[
F_1(\vb{u})
=
-\lambda(\vb{u}\cdot\nabla)u_1
-2u_2u_1
-|\vb{u}|^2u_1,
\]
H\"older's inequality gives
\[
\begin{split}
\|F_1(\vb{u}(t))\|_{L^1}
&\lesssim
|\lambda|
\|\vb{u}(t)\|_{L^\infty}
\|\nabla u_1(t)\|_{L^1}\\
&\quad+
\|u_2(t)\|_{L^\infty}
\|u_1(t)\|_{L^1}
+
\|\vb{u}(t)\|_{L^\infty}^2
\|u_1(t)\|_{L^1}\\
&\lesssim
(1+|\lambda|)
\left(
D_2(T)^2+D_2(T)^3
\right)
t^{-\frac{3}{2}},
\end{split}
\]
and
\[
\begin{split}
\|F_1(\vb{u}(t))\|_{L^\infty}
&\lesssim
|\lambda|
\|\vb{u}(t)\|_{L^\infty}
\|\nabla u_1(t)\|_{L^\infty}\\
&\quad+
\|u_2(t)\|_{L^\infty}
\|u_1(t)\|_{L^\infty}
+
\|\vb{u}(t)\|_{L^\infty}^2
\|u_1(t)\|_{L^\infty}\\
&\lesssim
(1+|\lambda|)
\left(
D_2(T)^2+D_2(T)^3
\right)
t^{-\frac{5}{2}}.
\end{split}
\]

For the vertical nonlinearity, we write
\[
F_2(\vb{u})
=
-u_1^2
-\lambda(\vb{u}\cdot\nabla)u_2
-3u_2^2
-|\vb{u}|^2u_2.
\]
The first term is the leading one:
\[
\|u_1(t)^2\|_{L^1}
=
\|u_1(t)\|_{L^2}^2
\lesssim
D_2(T)^2t^{-1},
\quad
\|u_1(t)^2\|_{L^\infty}
\lesssim
D_2(T)^2t^{-2}.
\]
The remaining terms satisfy
\[
\begin{split}
\|(\vb{u}(t)\cdot\nabla)u_2(t)\|_{L^1}
&\lesssim
D_2(T)^2t^{-\frac{3}{2}},\\
\|u_2(t)^2\|_{L^1}
&\lesssim
D_2(T)^2t^{-3},\\
\||\vb{u}(t)|^2u_2(t)\|_{L^1}
&\lesssim
D_2(T)^3t^{-3},
\end{split}
\]
and
\[
\begin{split}
\|(\vb{u}(t)\cdot\nabla)u_2(t)\|_{L^\infty}
&\lesssim
D_2(T)^2t^{-\frac{5}{2}},\\
\|u_2(t)^2\|_{L^\infty}
+
\||\vb{u}(t)|^2u_2(t)\|_{L^\infty}
&\lesssim
\left(
D_2(T)^2+D_2(T)^3
\right)t^{-4}.
\end{split}
\]
Thus,
\begin{align}
\|F_2(\vb{u}(t))\|_{L^1}
&\lesssim
(1+|\lambda|)
\left(
D_2(T)^2+D_2(T)^3
\right)t^{-1},
\label{F2_endpoint_decay_2d}\\
\|F_2(\vb{u}(t))\|_{L^\infty}
&\lesssim
(1+|\lambda|)
\left(
D_2(T)^2+D_2(T)^3
\right)t^{-2}.
\label{F2_endpoint_decay_inf_2d}
\end{align}

We now use the formulas
\[
\begin{split}
u_1(t)
&=
e^{(t-1)\Delta}u_1(1)
+
\int_1^t
e^{(t-\tau)\Delta}
F_1(\vb{u}(\tau))\,d\tau,\\
u_2(t)
& =
e^{(t-1)(\Delta-2)}u_2(1)
+
\int_1^t
e^{(t-\tau)(\Delta-2)}
F_2(\vb{u}(\tau))\,d\tau.
\end{split}
\]
Applying Lemmas \ref{lem:heat} and \ref{lem:time}, and splitting
the horizontal Duhamel integral at $\tau=t/2$ for the
$L^\infty$ estimates, exactly as in the proof of
Theorem \ref{thm:SDGE_3d} (ii), we obtain, for $2\le t\le T$,
\[
\begin{split}
&
\|u_1(t)\|_{L^1}
+
t^{\frac{1}{2}}\|\nabla u_1(t)\|_{L^1}
+
t\|u_1(t)\|_{L^\infty}
+
t^{\frac{3}{2}}\|\nabla u_1(t)\|_{L^\infty}\\
&\quad\lesssim
\|\vb{\varphi}\|_{L^1\cap L^q}
+
(1+|\lambda|)
\left(
D_2(T)^2+D_2(T)^3
\right).
\end{split}
\]
For the vertical component, the exponential damping and
\eqref{F2_endpoint_decay_2d}--\eqref{F2_endpoint_decay_inf_2d}
give the stronger estimates
\[
\begin{split}
&
t\|u_2(t)\|_{L^1}
+
t\|\nabla u_2(t)\|_{L^1}
+
t^2\|u_2(t)\|_{L^\infty}
+
t^2\|\nabla u_2(t)\|_{L^\infty}\\
&\quad\lesssim
\|\vb{\varphi}\|_{L^1\cap L^q}
+
(1+|\lambda|)
\left(
D_2(T)^2+D_2(T)^3
\right).
\end{split}
\]
Consequently,
\[
D_2(T)
\le
C_0\|\vb{\varphi}\|_{L^1\cap L^q}
+
C_1(1+|\lambda|)
\left(
D_2(T)^2+D_2(T)^3
\right),
\]
where $C_0,C_1>0$ are independent of $T$.

Arguing exactly as in the final part of the proof of
Theorem \ref{thm:SDGE_3d} (ii), by the continuity of $D_2(T)$
and the smallness of $\|\vb{\varphi}\|_{L^1\cap L^q}$, we obtain
\[
\sup_{T>2}D_2(T)
\lesssim
\|\vb{\varphi}\|_{L^1\cap L^q}.
\]
Therefore, \eqref{endpoint_decay_2d} and
\eqref{aux_gradient_decay_2d} hold. Moreover, the stronger
vertical estimates above give \eqref{vertical_gradient_decay_2d}.

Finally, interpolation yields
\[
\sup_{t\ge1}
t^{1-\frac{1}{r}}
\|u_1(t)\|_{L^r}
+
\sup_{t\ge1}
t^{2-\frac{1}{r}}
\|u_2(t)\|_{L^r}
<\infty
\]
for any $r\in[1,\infty]$.
This proves Theorem \ref{thm:SDGE_2d} (ii).
\end{proof}

\subsection{Asymptotic profiles in $d=2$}\label{sub:5.4}

In this subsection, we prove Theorem \ref{thm:SDGE_2d} (iii). The proof is almost the same as that of the case $p=1$ of Theorem \ref{thm:SDGE_3d} (iii).

Recall that 
\[
\delta^*:=\delta^*(2,1,\lambda)
=
\begin{cases}
\frac{1}{2} & \text{if }\lambda\neq0,\\
1 & \text{if }\lambda=0. 
\end{cases}
\]

We first justify the modified initial data and the profile.

\begin{lem}\label{lem:modified_initial_2d}
Let $\vb{u}=(u_1,u_2)$ be the global solution obtained in
Theorem \ref{thm:SDGE_2d} (i). Then, for any
$r\in[1,\infty]$,
\begin{equation}\label{F1_refined_decay_2d}
\|F_1(\vb{u}(t))\|_{L^r}
\lesssim
t^{-\alpha(1,r)-1-\delta^*},
\quad t\ge1.
\end{equation}
Moreover,
\[
\int_0^\infty
\|F_1(\vb{u}(\tau))\|_{L^1}\,d\tau
+
\int_0^\infty
\|F_1(\vb{u}(\tau))\|_{L^2}\,d\tau
<\infty.
\]
Hence,
\[
\psi_1
:=
\varphi_1
+
\int_0^\infty
F_1(\vb{u}(\tau))\,d\tau
\]
is well defined in $L^1\cap L^2$.
Furthermore, letting
\[
z_1(t):=e^{t\Delta}\psi_1,
\]
for any $t>0$ and any $r\in[1,\infty]$, the integral
\[
z_2(t)
:=
-\int_0^t
e^{-2(t-\tau)}
e^{(t-\tau)\Delta}
|z_1(\tau)|^2\,d\tau
\]
converges absolutely in $L^r$.
\end{lem}

\begin{proof}
By Theorem \ref{thm:SDGE_2d} (ii), we have
\[
\|\vb{u}(t)\|_{L^\infty}
\lesssim
t^{-1},
\quad
\|u_2(t)\|_{L^\infty}
\lesssim
t^{-2}
\]
for $t\ge1$. Moreover, interpolation of
\eqref{aux_gradient_decay_2d} gives
\[
\|\nabla u_1(t)\|_{L^r}
\lesssim
t^{-\alpha(1,r)-\frac{1}{2}},
\quad
r\in[1,\infty].
\]
Hence,
\[
\begin{split}
\|(\vb{u}(t)\cdot\nabla)u_1(t)\|_{L^r}
&\lesssim
\|\vb{u}(t)\|_{L^\infty}
\|\nabla u_1(t)\|_{L^r}\lesssim
t^{-\alpha(1,r)-\frac{3}{2}},\\
\|u_2(t)u_1(t)\|_{L^r}
&\le
\|u_2(t)\|_{L^\infty}
\|u_1(t)\|_{L^r}\lesssim
t^{-\alpha(1,r)-2},\\
\||\vb{u}(t)|^2u_1(t)\|_{L^r}
&\le
\|\vb{u}(t)\|_{L^\infty}^2
\|u_1(t)\|_{L^r}\lesssim
t^{-\alpha(1,r)-2}.
\end{split}
\]
Then, 
if $\lambda\neq0$, we can take $\delta^*=1/2$, while if $\lambda=0$,
the convective term is absent and we can take $\delta^*=1$. Therefore,
\eqref{F1_refined_decay_2d} is proved.

In particular,
\[
\int_1^\infty
\|F_1(\vb{u}(\tau))\|_{L^1}\,d\tau
+
\int_1^\infty
\|F_1(\vb{u}(\tau))\|_{L^2}\,d\tau
<\infty.
\]
It remains to consider $0<\tau<1$.
By Proposition \ref{prop:LWP_2d},
\[
\sup_{0\le\tau\le1}
\|\vb{u}(\tau)\|_{L^1\cap L^q}
<\infty,
\]
and
\[
\|\nabla\vb{u}(\tau)\|_{L^q}
\lesssim
\tau^{-\frac{1}{2}},
\quad
\|\vb{u}(\tau)\|_{L^\infty}
\lesssim
\tau^{-\frac{1}{q}}.
\]
In particular, interpolation gives
\[
\sup_{0\le\tau\le1}
\|\vb{u}(\tau)\|_{L^2}
<\infty.
\]

Let $q'=q/(q-1)$. Then
\begin{align*}
\|(\vb{u}(\tau)\cdot\nabla)u_1(\tau)\|_{L^1}
&\le
\|\vb{u}(\tau)\|_{L^{q'}}
\|\nabla u_1(\tau)\|_{L^q}\\
&\le
\|\vb{u}(\tau)\|_{L^1}^{\frac{q-2}{q-1}}
\|\vb{u}(\tau)\|_{L^q}^{\frac{1}{q-1}}
\|\nabla u_1(\tau)\|_{L^q}\\
&\lesssim
\tau^{-\frac{1}{2}},\\
\|u_2(\tau)u_1(\tau)\|_{L^1}
&\le
\|u_2(\tau)\|_{L^2}
\|u_1(\tau)\|_{L^2}\\
&\lesssim 1,\\
\||\vb{u}(\tau)|^2u_1(\tau)\|_{L^1}
&\le
\|\vb{u}(\tau)\|_{L^\infty}
\|\vb{u}(\tau)\|_{L^2}^2\\
&\lesssim
\tau^{-\frac{1}{q}}.
\end{align*}
Thus,
\[
\int_0^1
\|F_1(\vb{u}(\tau))\|_{L^1}\,d\tau
<\infty.
\]

Next, choose $a>2$ so that
\[
\frac{1}{2}=\frac{1}{a}+\frac{1}{q}.
\]
 Then, interpolation between $L^2$ and $L^\infty$ yields
\[
\|\vb{u}(\tau)\|_{L^a}
\le
\|\vb{u}(\tau)\|_{L^2}^{\frac{2}{a}}
\|\vb{u}(\tau)\|_{L^\infty}^{1-\frac{2}{a}} \lesssim
\|\vb{u}\|_{Y_1}\,
\tau^{-\frac{1}{q}\left(1-\frac{2}{a}\right)}
\lesssim
\tau^{-\frac{2}{q^2}}.
\]
Therefore,
\[
\begin{split}
\|(\vb{u}(\tau)\cdot\nabla)u_1(\tau)\|_{L^2}
\le
\|\vb{u}(\tau)\|_{L^a}
\|\nabla u_1(\tau)\|_{L^q}\lesssim
\tau^{-\frac{2}{q^2}}
\tau^{-\frac{1}{2}}=
\tau^{-\frac{1}{2}-\frac{2}{q^2}}.
\end{split}
\]
Since $q>2$,
\[
\frac{1}{2}+\frac{2}{q^2}<1.
\]
Furthermore,
\[
\|u_2(\tau)u_1(\tau)\|_{L^2}
\lesssim
\|\vb{u}(\tau)\|_{L^\infty}
\|\vb{u}(\tau)\|_{L^2}
\lesssim
\tau^{-\frac{1}{q}},
\]
and
\[
\||\vb{u}(\tau)|^2u_1(\tau)\|_{L^2}
\lesssim
\|\vb{u}(\tau)\|_{L^\infty}^2
\|\vb{u}(\tau)\|_{L^2}
\lesssim
\tau^{-\frac{2}{q}}.
\]
Since $q>2$, all these singularities are integrable on $(0,1)$.
Hence,
\[
\int_0^1
\|F_1(\vb{u}(\tau))\|_{L^2}\,d\tau
<\infty.
\]
Since $\varphi_1\in L^1\cap L^2$ by interpolation between
$L^1$ and $L^q$, we conclude that
$\psi_1\in L^1\cap L^2$.

Finally, since $\psi_1\in L^2$, the argument in the proof of
Lemma \ref{lem:profile_welldefined}, with $p=1$, applies without
change and shows that the integral defining $z_2(t)$ converges
absolutely in $L^r$ for any $t>0$ and $r\in[1,\infty]$.
\end{proof}
\begin{proof}[Proof of Theorem \ref{thm:SDGE_2d} (iii)]
By Lemma \ref{lem:modified_initial_2d}, the modified initial data
$\psi_1$ and the profile $\vb{z}=(z_1,z_2)$ are well defined.
The remainder of the proof is the same as that of
Theorem \ref{thm:SDGE_3d} (iii), with $(d,p)=(2,1)$. 
\end{proof}

\section{Additional results}

In this section, we present two additional results on the
long-time behavior of global solutions.
The first concerns alternative asymptotic profiles for
the horizontal component, while the second addresses
the sharpness of the decay estimates in
Theorems \ref{thm:SDGE_3d} and \ref{thm:SDGE_2d}.

\begin{prop}[Alternative horizontal asymptotic profiles]
\label{prop:alternative_horizontal_profile}
Let $\vb{u}$ be the global solution in
Theorem \ref{thm:SDGE_3d} or in Theorem \ref{thm:SDGE_2d}.

\begin{enumerate}[\rm (i)]
\item Suppose that $d\ge 3$ and 
$p>1$. Then there exists $q\in(1,p)$ such that
\[
\int_0^\infty
\|\vb{F}_h(\vb{u}(\tau))\|_{L^q}\,d\tau
<\infty.
\]
In particular, $\vb{\psi}_h-\vb{\varphi}_h\in L^q$.
Then, for any $r\in[p,\infty]$,
\[
\|\vb{u}_h(t)-e^{t\Delta}\vb{\varphi}_h\|_{L^r}
\lesssim 
t^{-\alpha(p,r)-\delta^*}\ell^*(t)
+
t^{-\alpha(p,r)-\gamma},
\quad t\ge1,
\]
where 
\[
\gamma
:=
\frac{d}{2}
\left(
\frac{1}{q}-\frac{1}{p}
\right)>0.
\]

\item Suppose that $d\ge 2$ and 
$p=1$. 
Then, for any $r\in[1,\infty]$,
\[
\lim_{t\to\infty}
t^{\frac{d}{2}(1-\frac{1}{r})}
\|\vb{u}_h(t)-\vb{M}G_t\|_{L^r}
=0,
\]
where $\vb{M}$ is defined by 
\[
\vb{M}:=
\int_{\R^d}\vb{\psi}_h(x)\,dx.
\]
\end{enumerate}
\end{prop}

\begin{proof}
We first prove (i). Let $p>1$. We choose $q\in(1,p)$
sufficiently close to $p$. In particular, we may assume that
$2q\ge p$. We first show that
\[
\int_0^\infty
\|\vb{F}_h(\vb{u}(\tau))\|_{L^q}\,d\tau
<\infty.
\]

By Theorem \ref{thm:SDGE_3d} (ii) and the gradient
estimates obtained in its proof, we estimate 
\[
\begin{split}
\|(\vb{u}\cdot\nabla)\vb{u}_h(t)\|_{L^q}
&\le
\|\vb{u}(t)\|_{L^{2q}}
\|\nabla\vb{u}_h(t)\|_{L^{2q}}\lesssim
t^{-2\alpha(p,2q)-\frac{1}{2}},
\\
\|u_d(t)\vb{u}_h(t)\|_{L^q}
&\le
\|u_d(t)\|_{L^{2q}}
\|\vb{u}_h(t)\|_{L^{2q}}\lesssim
t^{-\beta(p,2q)-\alpha(p,2q)},
\\
\||\vb{u}(t)|^2\vb{u}_h(t)\|_{L^q}
&\lesssim
\|\vb{u}(t)\|_{L^{3q}}^3\lesssim
t^{-3\alpha(p,3q)}
\end{split}
\]
for $t\ge1$. 
Since
\[
2\alpha(p,2q)+\frac{1}{2}
=
d\left(\frac{1}{p}-\frac{1}{2q}\right)+\frac{1}{2}
\]
and
\[
\beta(p,2q)+\alpha(p,2q)
=
3\alpha(p,3q)
=
\frac{3d}{2p}-\frac{d}{2q},
\]
and these exponents are strictly larger than $1$ when $q<p$
is sufficiently close to $p$, we obtain
\[
\int_1^\infty
\|\vb{F}_h(\vb{u}(\tau))\|_{L^q}\,d\tau
<\infty.
\]

It remains to consider $0<t<1$.
Choose $a,b\in[p,\infty]$ so that
\[
\frac{1}{q}=\frac{1}{a}+\frac{1}{p_2},
\quad
\frac{1}{q}=\frac{2}{d}+\frac{1}{b}.
\]
By taking $q$ sufficiently close to $p$, such $a$ and $b$ can be
chosen with $a,b\ge p$. By interpolation between $L^p$ and
$L^\infty$,
\[
\|\vb{u}(t)\|_{L^s}
\lesssim
t^{-\frac{1}{2}(1-\frac{p}{s})},
\quad
p\le s\le\infty.
\]
Hence,
\[
\begin{split}
\|(\vb{u}(t)\cdot\nabla)\vb{u}_h(t)\|_{L^q}
&\lesssim
t^{-\frac{7}{12}
-\frac{1}{2}(1-\frac{p}{a})},\\
\|u_d(t)\vb{u}_h(t)\|_{L^q}
&\lesssim
t^{-1+\frac{p}{2q}},\\
\||\vb{u}(t)|^2\vb{u}_h(t)\|_{L^q}
&\lesssim
t^{-\frac{1}{2}(1-\frac{p}{b})}.
\end{split}
\]
When $q<p$ is sufficiently close to $p$, all the exponents on the
right-hand side are strictly less than $1$. Therefore,
\[
\int_0^1
\|\vb{F}_h(\vb{u}(\tau))\|_{L^q}\,d\tau
<\infty.
\]
Thus,
\[
\vb{\psi}_h-\vb{\varphi}_h
=
\int_0^\infty
\vb{F}_h(\vb{u}(\tau))\,d\tau
\in L^q.
\]
By Lemma \ref{lem:heat},
\[
\|e^{t\Delta}
(\vb{\psi}_h-\vb{\varphi}_h)\|_{L^r}
\lesssim
t^{-\alpha(q,r)}
\|\vb{\psi}_h-\vb{\varphi}_h\|_{L^q}
=
t^{-\alpha(p,r)-\gamma}
\|\vb{\psi}_h-\vb{\varphi}_h\|_{L^q}.
\]
Since
\[
\vb{u}_h(t)-e^{t\Delta}\vb{\varphi}_h
=
\{\vb{u}_h(t)-\vb{z}_h(t)\}
+
e^{t\Delta}
(\vb{\psi}_h-\vb{\varphi}_h),
\]
Theorem \ref{thm:SDGE_3d} (iii) gives
\[
\|\vb{u}_h(t)-e^{t\Delta}\vb{\varphi}_h\|_{L^r}
\lesssim
t^{-\alpha(p,r)-\delta^*}\ell^*(t)+
t^{-\alpha(p,r)-\gamma}.
\]
Thus, (i) is proved.

We next prove (ii). 
We consider only the case $d\ge 3$, since the case $d=2$ is similar. 
Let $p=1$. By
Lemma \ref{lem:modified_initial}, $\vb{\psi}_h\in L^1$.
Then 
\[
e^{t\Delta}\vb{\psi}_h-\vb{M}G_t
=
\int_{\R^d}
\vb{\psi}_h(y)
\{G_t(\cdot-y)-G_t\}\,dy,
\]
and
\[
t^{\frac{d}{2}(1-\frac{1}{r})}
\|G_t(\cdot-y)-G_t\|_{L^r}
=
\|G_1(\cdot-\frac{y}{\sqrt{t}})-G_1\|_{L^r}
\rightarrow0
\]
as $t\to \infty$ for any $y\in\R^d$. 
Hence, it follows from the dominated
convergence theorem that 
\[
\lim_{t\to\infty}
t^{\frac{d}{2}(1-\frac{1}{r})}
\|e^{t\Delta}\vb{\psi}_h-\vb{M}G_t\|_{L^r}
=0.
\]

On the other hand, Theorem \ref{thm:SDGE_3d} (iii) gives
\[
t^{\frac{d}{2}(1-\frac{1}{r})}
\|\vb{u}_h(t)-\vb{z}_h(t)\|_{L^r}
\rightarrow0
\]
as $t\to \infty$. 
Since $\vb{z}_h(t)=e^{t\Delta}\vb{\psi}_h$, we conclude that
\[
\lim_{t\to\infty}
t^{\frac{d}{2}(1-\frac{1}{r})}
\|\vb{u}_h(t)-\vb{M}G_t\|_{L^r}
=0.
\]
Thus, (ii) is proved. The proof is complete.
\end{proof}

\begin{prop}
\label{prop:sharp_decay}
The following statements hold.

\begin{enumerate}[\rm (i)]
\item
Suppose that $d\ge3$, $\lambda\in\R$, and $1<p\le d/2$.
Then there exists an initial data satisfying the assumptions of
Theorem \ref{thm:SDGE_3d} such that the corresponding
global solution satisfies
\[
\sup_{t\ge1}
t^{\alpha(p,r)+\sigma}\|\vb{u}_h(t)\|_{L^r}
=\infty,
\quad
\sup_{t\ge1}
t^{\beta(p,r)+\sigma}\|u_d(t)\|_{L^r}
=\infty
\]
for any $r\in[p,\infty]$ and any $\sigma>0$.

\item
Suppose that $d\ge 2$ and $p=1$. 
Let $\vb{u}$ be the global solution in
Theorem \ref{thm:SDGE_3d} with $p=1$, or in
Theorem \ref{thm:SDGE_2d}.
Suppose that $\vb{M}\not =0$.
Then, for any $r\in[1,\infty]$,
\[
 \|\vb{u}_h(t)\|_{L^r} \sim t^{-\alpha(1,r)},
\quad 
\|u_d(t)\|_{L^r}
\sim t^{-\beta(1,r)}
\]
for sufficiently large $t\ge 1$.
\end{enumerate}
\end{prop}

\begin{proof}
The upper bounds have already been proved in Theorems \ref{thm:SDGE_3d} and \ref{thm:SDGE_2d}, and all we have to do is to prove the lower bounds. 

By 
Jensen's inequality and the semigroup property, we have 
\[
e^{\tau\Delta}|\vb{z}_h(t-\tau)|^2
\ge
|e^{\tau\Delta}\vb{z}_h(t-\tau)|^2
=
|\vb{z}_h(t)|^2,
\quad 0\le \tau<t.
\]
Therefore,
\[
-z_d(t)
=
\int_0^t e^{-2\tau}e^{\tau\Delta}
|\vb{z}_h(t-\tau)|^2\,d\tau
\ge
\frac{1-e^{-2t}}{2}|\vb{z}_h(t)|^2.
\]
It follows that
\[
\|z_d(t)\|_{L^r}
\ge
\frac{1-e^{-2t}}{2}
\|\vb{z}_h(t)\|_{L^{2r}}^2.
\]
Combining these estimates with the reverse triangle
inequality and the asymptotic-profile estimates in
Theorems \ref{thm:SDGE_3d} and \ref{thm:SDGE_2d}, we obtain
\begin{equation}\label{eq:sharp_profile_lower_bounds}
\begin{aligned}
\|\vb{u}_h(t)\|_{L^r}
&\ge
\|\vb{z}_h(t)\|_{L^r}
-Ct^{-\alpha(p,r)-\delta^*}\ell^*(t),\\
\|u_d(t)\|_{L^r}
&\ge
\frac{1-e^{-2t}}{2}\|\vb{z}_h(t)\|_{L^{2r}}^2
-Ct^{-\beta(p,r)-\delta^*}\ell^*(t)
\end{aligned}
\end{equation}
for $t\ge1$, where $p=1$ in the two-dimensional case.

First, we prove (i).
Fix $b>1/p$ and a unit vector $\vb{a}\in\R^{d-1}$.
Set
\[
f(x):=
(1+|x|^2)^{-\frac{d}{2p}}
[\log(e+|x|^2)]^{-b},
\quad
\vb{\varphi}_h:=\varepsilon\vb{a}f,
\quad
\varphi_d:=0.
\]
Since $b>1/p$ and $p>1$, we have $f\in L^p\cap L^d$.
By interpolation, $f\in L^{d/2}$ as well.
Thus, for sufficiently small $\varepsilon>0$,
these data satisfy the assumptions of
Theorem \ref{thm:SDGE_3d}.

For $t\ge2$ and $|x|\le\sqrt{t}$, restricting the
heat convolution to $\sqrt{t}\le|y|\le2\sqrt{t}$ gives
\[
\begin{split}
e^{t\Delta}f(x)
\ge
\int_{\sqrt{t}\le|y|\le2\sqrt{t}}
G_t(x-y)f(y)\,dy
\gtrsim
t^{-\frac{d}{2p}}[\log(2+t)]^{-b}.
\end{split}
\]
Taking the $L^r$ norm over $|x|\le\sqrt{t}$, we obtain
\begin{equation}\label{eq:sharp_linear_lower_bound}
\|e^{t\Delta}\vb{\varphi}_h\|_{L^r}
\gtrsim
t^{-\alpha(p,r)}[\log(2+t)]^{-b}
\end{equation}
for any $r\in[p,\infty]$.

By Proposition \ref{prop:alternative_horizontal_profile} (i),
there exists $q\in(1,p)$ such that
$\vb{\psi}_h-\vb{\varphi}_h\in L^q$.
Hence, the heat semigroup estimate yields
\[
\|\vb{z}_h(t)-e^{t\Delta}\vb{\varphi}_h\|_{L^r}
\lesssim
t^{-\alpha(p,r)-\gamma},
\quad
\gamma:=\frac{d}{2}\left(\frac{1}{q}-\frac{1}{p}\right)>0.
\]
Combining this with \eqref{eq:sharp_linear_lower_bound}
and the reverse triangle inequality, we obtain
\[
\|\vb{z}_h(t)\|_{L^r}
\gtrsim
t^{-\alpha(p,r)}[\log(2+t)]^{-b}
\]
for $t\ge 1$.
Using this estimate with $r$ and $2r$ in
\eqref{eq:sharp_profile_lower_bounds}, and noting that
the remainders decay faster than these lower bounds,
we conclude that
\[
\|\vb{u}_h(t)\|_{L^r}
\gtrsim
t^{-\alpha(p,r)}[\log(2+t)]^{-b},
\]
\[
\|u_d(t)\|_{L^r}
\gtrsim
t^{-\beta(p,r)}[\log(2+t)]^{-2b}
\]
for $t \ge 1$.
Since $t^\sigma[\log(2+t)]^{-b}\to \infty$ and $t^\sigma[\log(2+t)]^{-2b}\to \infty$
for any $\sigma>0$, these lower bounds prove (i).

Next, we prove (ii). Now, $\vb{\psi}_h\in L^1$. 
By Proposition \ref{prop:alternative_horizontal_profile} (ii), 
we have 
\[
t^{\alpha(1,r)}
\|\vb{z}_h(t)-\vb{M}G_t\|_{L^r}
\to 0
\]
for any $r\in[1,\infty]$.
Since $\vb{M}\neq0$ and
$\|G_t\|_{L^r}=t^{-\alpha(1,r)}\|G_1\|_{L^r}$,
we obtain
\[
\|\vb{z}_h(t)\|_{L^r}
\gtrsim t^{-\alpha(1,r)}
\]
for sufficiently large $t\ge 1$.
Applying this with $r$ and $2r$, and noting $2\alpha(1,2r)=\beta(1,r)$ and $t^{-\delta^*}\ell^*(t) \to 0$, we deduce from 
the estimates in \eqref{eq:sharp_profile_lower_bounds}
that 
\[
\|\vb{u}_h(t)\|_{L^r}\gtrsim t^{-\alpha(1,r)},
\quad
\|u_d(t)\|_{L^r}\gtrsim t^{-\beta(1,r)}
\]
for sufficiently large $t\ge 1$.
This proves (ii).
\end{proof}

\section{Numerical experiments}\label{sec:7}

In this section, we solve \eqref{P} numerically for $d=2$ to illustrate Theorem \ref{thm:SDGE_2d} and to explore the behavior of solutions outside its scope.
We discretize \eqref{P} on the periodic box $[0,L)^2$ with grid spacing $1$ by second-order central differences (the five-point Laplacian for $\Delta$) and the explicit Euler scheme with time step $0.05$; we take $L=512$ for the snapshots and $L=1024$ for the time evolution of the norms.
A minimal Python implementation of this scheme, which also produces movies of the solutions, is available at \url{https://github.com/adachi24/malthusian-toner-tu-relaxation}.
We choose initial data of the form
\[
\varphi_1 (x) = \varphi_2 (x) = \varphi_0 (x - x_c) \quad \text{for} \quad x\in[0,L)^2,
\]
with $x_c$ the center of the box.
Specifically, we consider two types of $\varphi_0$: the Gaussian data
\[
\varphi_0(x)=h\,e^{-\frac{|x|^2}{2\sigma^2}} \quad (h=0.5, \ \sigma=5),
\]
and the power-law data
\[
\varphi_0(x)=h\Big(1+\frac{|x|^2}{\sigma^2}\Big)^{-\frac{a}{2}} \quad (h=10^{-3}, \ \sigma=5, \ a\in\{0.5,3\}).
\]

\begin{figure}[t]
\centering
\includegraphics[width=\textwidth]{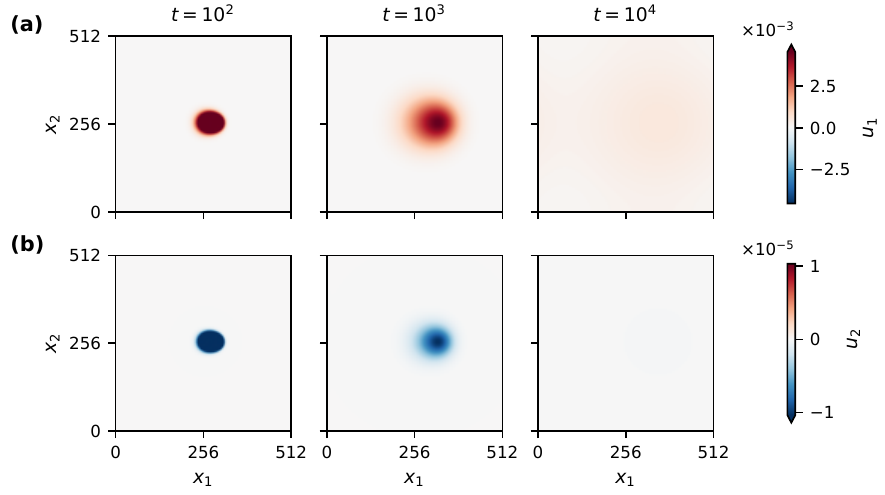}
\caption{Snapshots of (a) $u_1$ and (b) $u_2$ for the Gaussian initial data with $\lambda=10$ and $L=512$ at $t=10^2,10^3,10^4$. The color range of each row is symmetric and fixed by the maximum of $|u_i|$ at $t=10^3$, so the center at $t=10^2$ is saturated (arrows on the color bars).}
\label{fig:snap_gaussian}
\end{figure}

\begin{figure}[t]
\centering
\includegraphics[width=\textwidth]{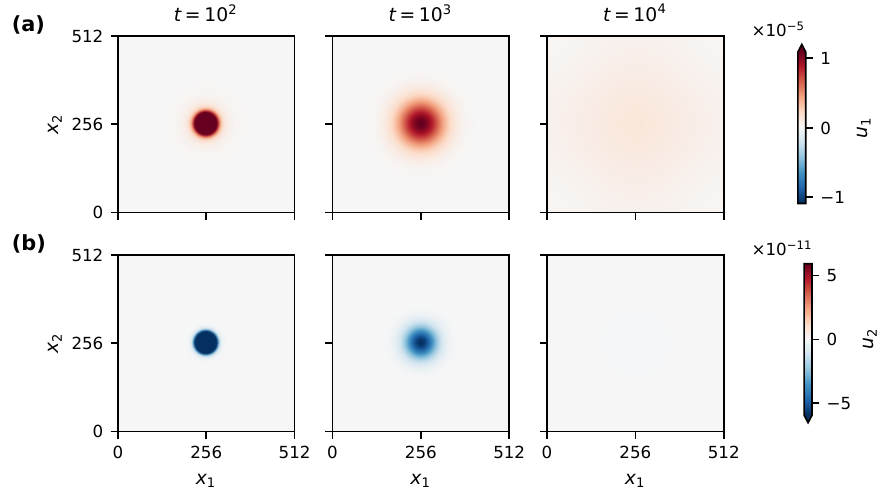}
\caption{Same as Figure \ref{fig:snap_gaussian} for the power-law initial data with $a=3$.}
\label{fig:snap_a3}
\end{figure}

\begin{figure}[t]
\centering
\includegraphics[width=\textwidth]{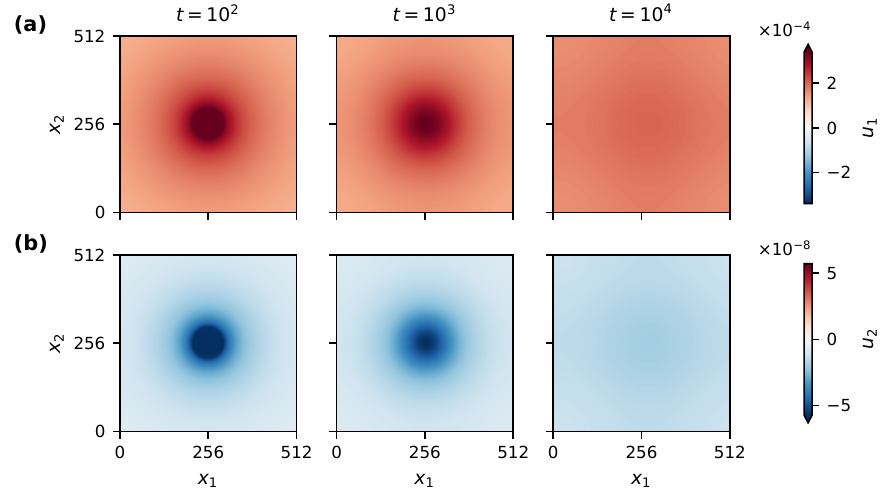}
\caption{Same as Figure \ref{fig:snap_gaussian} for the power-law initial data with $a=0.5$.}
\label{fig:snap_a05}
\end{figure}

The Gaussian data and the power-law data with $a=3$ belong to the class $(L^1\cap L^q)(\R^2)$ of Theorem \ref{thm:SDGE_2d} (the smallness condition on the data is not verified), whereas the power-law data with $a=0.5$ decay like $|x|^{-1/2}$ and belong to neither $L^1(\R^2)$ nor $L^2(\R^2)$, i.e., outside the class of Theorem \ref{thm:SDGE_2d}.
We take $\lambda\in\{0,10\}$; in the Galilean frame \eqref{galilean}, $\lambda$ enters only through the nonlinear convection term.
All norms below are discrete $L^r$ norms on the grid.
Given that the diffusion length $\sqrt{4t}$ reaches $L/2$ at $t\approx L^2/16\approx6.6\times10^4$ for $L=1024$, we compare the numerical results with the theory only for $t\le6\times10^4$.

\subsection{Relaxation of localized perturbations}\label{sub:6.1}

Figures \ref{fig:snap_gaussian}--\ref{fig:snap_a05} show snapshots of $u_1$ (rows (a)) and $u_2$ (rows (b)) for $\lambda=10$.
For the Gaussian data (Figure \ref{fig:snap_gaussian}), $u_1$ keeps its positive sign and spreads diffusively, like the heat-flow profile $z_1$ in Theorem \ref{thm:SDGE_2d} (iii).
In contrast, $u_2$ is initially positive but becomes negative already at $t=10^2$ (wherever it is not numerically zero) and remains negative afterward; this is consistent with $z_2\le0$, which follows from \eqref{profile_formula}.
The slow drift in the $+x_1$ direction observed in Figure \ref{fig:snap_gaussian} is caused by the convection term $-\lambda(\vb{u}\cdot\nabla)\vb{u}$.
For the power-law data with $a=3$ (Figure \ref{fig:snap_a3}), $u_1$ and $u_2$ behave similarly to the Gaussian case; the drift is invisible because of the small amplitude of the perturbation.

Physically, $u_1$ may be regarded as the Nambu--Goldstone mode of the broken rotational symmetry~\cite{Chaikin1995,toner1998flocks,marchetti2013hydrodynamics}, i.e., a local rotation of the ordered direction, which has no mass term and hence relaxes slowly as in the heat equation.
On the other hand, $u_2$ corresponds to the amplitude mode of $|\vb{v}|$, which is gapped by the term $+2u_2$ in \eqref{P}; hence $u_2$ forgets its own initial value exponentially fast and is then slaved to $u_1$ (Remark~\ref{rem:anisotropic}).
The anisotropic decay in Theorem \ref{thm:SDGE_2d} may be viewed as an expression of this separation of time scales.

For the power-law data with $a=0.5$ (Figure \ref{fig:snap_a05}), the behavior is different.
The broad positive background of $u_1$, supplied by the slowly decaying tail of the data, persists up to $t=10^4$, and $u_2$ is negative on the whole box at all three times, with a similarly broad profile.
The height of the central peak of $u_1$ decreases only slowly, and no relaxation of the background toward $\vb{v}_S=\vb{e}_2$ is observed.

\begin{figure}[t]
\centering
\includegraphics[width=\textwidth]{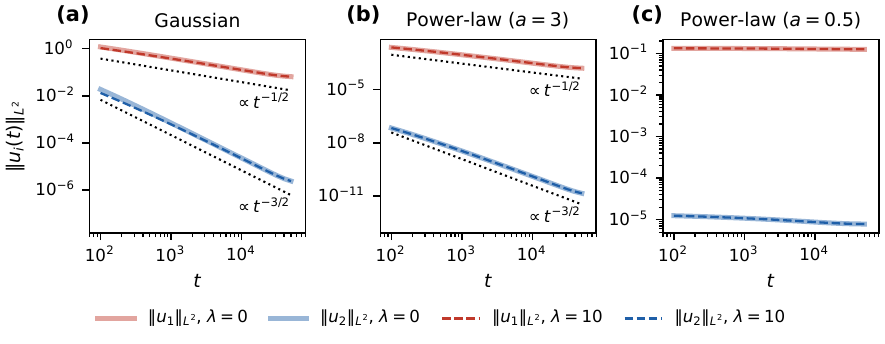}
\caption{Time evolution of $\|u_1(t)\|_{L^2}$ (red) and $\|u_2(t)\|_{L^2}$ (blue) for ${L=1024}$, with $\lambda=0$ (solid) and $\lambda=10$ (dashed): (a) Gaussian initial data; power-law initial data with (b) $a=3$ and (c) $a=0.5$. The dotted lines in (a) and (b) indicate the power laws $t^{-1/2}$ and $t^{-3/2}$ of \eqref{ATDE_2d}.}
\label{fig:norms}
\end{figure}

\begin{figure}[t]
\centering
\includegraphics[width=\textwidth]{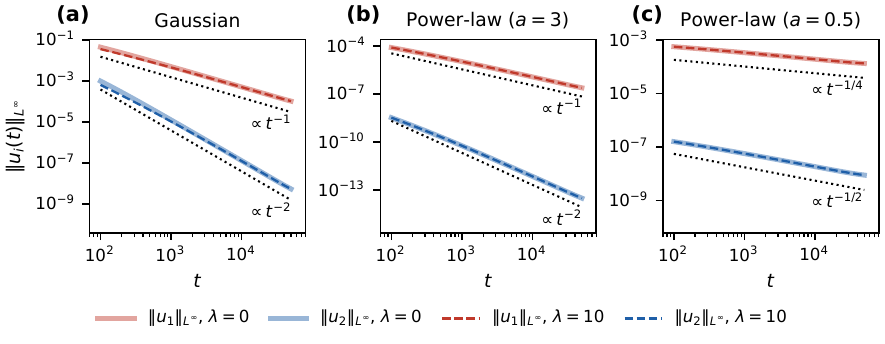}
\caption{Same as Figure \ref{fig:norms} for the $L^\infty$ norms. The dotted lines indicate the power laws $t^{-1}$ and $t^{-2}$ of \eqref{ATDE_2d} in (a) and (b), and the estimated rates $t^{-1/4}$ and $t^{-1/2}$ in (c).}
\label{fig:norms_linf}
\end{figure}

\subsection{Time decay of norms}\label{sub:6.2}

Figures~\ref{fig:norms} and \ref{fig:norms_linf} show $\|u_i(t)\|_{L^2}$ and $\|u_i(t)\|_{L^\infty}$ ($i=1,2$), respectively, for $L=1024$.
Table \ref{tab:exponents} lists the exponents obtained by least-squares fits on a log-log scale over $t\in[10^3,6\times10^4]$.
Table \ref{tab:exponents} shows good agreement between the fitted exponents and the theoretical values: for the Gaussian data, the difference between the fitted exponents and $1-1/r$ or $2-1/r$ in \eqref{ATDE_2d} is less than $0.06$; for the power-law data with $a=3$, the difference is less than $0.08$.
In addition, the dependence of the fitted exponents on $\lambda$ is weak, in agreement with Theorem \ref{thm:SDGE_2d}, in which $\lambda$ enters the convergence rate $\delta^*$ in \eqref{ATDE_2d_profile} but not the decay rates in \eqref{ATDE_2d}.

For the power-law data with $a=0.5$, in contrast, neither $\|u_1(t)\|_{L^2}$ nor $\|u_2(t)\|_{L^2}$ decays appreciably within the time window (fitted exponents $0.012$ and $0.089$; Figure \ref{fig:norms}(c)), and the $L^\infty$ norms decay only slowly, with fitted exponents $0.241$ and $0.482$, which suggest the decay rates $t^{-1/4}$ and $t^{-1/2}$ for $u_1$ and $u_2$, respectively (Figure \ref{fig:norms_linf}(c)).
A proof of these estimated rates would require an extension of Theorem \ref{thm:SDGE_2d} to initial data decaying like $|x|^{-1/2}$, which belong to neither $L^1(\R^2)$ nor $L^2(\R^2)$.

\begin{table}[t]
\centering
\caption{Absolute values of the fitted decay exponents, compared with the rates in \eqref{ATDE_2d}.}
\label{tab:exponents}
\begin{tabular}{lccccc}
\hline
 & & \multicolumn{2}{c}{Gaussian} & \multicolumn{2}{c}{Power-law ($a=3$)} \\
 & Theory & $\lambda=0$ & $\lambda=10$ & $\lambda=0$ & $\lambda=10$ \\
\hline
$\|u_1(t)\|_{L^2}$ & $1/2$ & $0.481$ & $0.470$ & $0.461$ & $0.461$ \\
$\|u_2(t)\|_{L^2}$ & $3/2$ & $1.477$ & $1.445$ & $1.431$ & $1.431$ \\
$\|u_2(t)\|_{L^1}$ & $1$ & $0.962$ & $0.941$ & $0.923$ & $0.923$ \\
$\|u_1(t)\|_{L^\infty}$ & $1$ & $0.995$ & $0.975$ & $0.969$ & $0.969$ \\
$\|u_2(t)\|_{L^\infty}$ & $2$ & $1.990$ & $1.950$ & $1.938$ & $1.938$ \\
\hline
\end{tabular}
\end{table}

\section*{Acknowledgements}
GPT Sol and Astra were used to assist with manuscript preparation, literature searches, and the verification of mathematical arguments. Claude Opus and Fable were used to improve the code and the readability of the manuscript. The authors take full responsibility for the content of this paper.

\section*{Statements and Declarations}

\noindent\textbf{Funding.}
This work was supported by JSPS KAKENHI Grant Numbers JP24K21316, JP26K17014, JP26K00052, JP26K17111, JP25K24910, and JP23K03174.

\medskip
\noindent\textbf{Data Availability.}
The numerical data underlying the figures and table in Section~\ref{sec:7}
can be reproduced using the parameters given there and the code available at
\url{https://github.com/adachi24/malthusian-toner-tu-relaxation}.

\medskip
\noindent\textbf{Competing Interests.}
The authors declare that they have no competing interests.


\bibliographystyle{amsplain}
\bibliography{ref_MTT}

\end{document}